\documentclass[11pt]{article}
\usepackage{amsmath,amssymb,amsthm,mathtools}
\usepackage[margin=1.0in]{geometry}
\usepackage{booktabs,longtable,array}
\usepackage{cite}
\usepackage[colorlinks=true,linkcolor=blue,citecolor=blue,urlcolor=blue]{hyperref}

\newtheorem{theorem}{Theorem}[section]
\newtheorem{proposition}[theorem]{Proposition}
\newtheorem{lemma}[theorem]{Lemma}
\newtheorem{corollary}[theorem]{Corollary}
\theoremstyle{definition}
\newtheorem{definition}[theorem]{Definition}
\theoremstyle{remark}
\newtheorem{remark}[theorem]{Remark}

\newcommand{\R}{\mathbb{R}}
\newcommand{\C}{\mathbb{C}}
\newcommand{\eps}{\varepsilon}
\newcommand{\A}{\mathcal{A}}
\newcommand{\Sc}{\mathcal{S}}
\newcommand{\Ll}{\mathcal{L}}
\newcommand{\Kk}{\mathcal{K}}
\newcommand{\Nn}{\mathcal{N}}

\newcommand{\Hs}{\mathcal{H}}
\newcommand{\dd}{\,\mathrm{d}}
\newcommand{\avg}[1]{\langle #1\rangle}
\newcommand{\pairK}[2]{\langle #1,#2\rangle_K}
\newcommand{\ipV}[2]{(#1,#2)_V}
\newcommand{\norm}[1]{\lVert #1\rVert}
\newcommand{\opn}[1]{\lVert #1\rVert_{*}}
\newcommand{\optd}[1]{\lVert #1\rVert_{*,\mathrm{td}}}
\newcommand{\F}{\mathcal F}
\newcommand{\dmax}{d^{\max}_K}
\newcommand{\sa}{\tilde\sigma_a}
\newcommand{\Res}{\mathrm{Res}}
\newcommand{\Hol}{\mathsf H}
\newcommand{\fl}{\eta_{\rm fl}}
\newcommand{\ex}{\tau_{\rm ex}}
\newcommand{\fint}{\mathop{\,\rlap{--}\!\!\int}\nolimits}

\title{Instability estimates for kinetic inverse problems}
\author{Guillaume Bal\thanks{Departments of Statistics and Mathematics and CCAM, University of Chicago, Chicago, IL 60637, USA; guillaumebal@uchicago.edu. Corresponding author.}}
\date{\today}

\begin{document}
\emergencystretch=3em
\maketitle

\begin{abstract}
We obtain instability estimates for the reconstruction of absorption and scattering coefficients in kinetic equations from boundary measurements. Stability estimates are based on lower bounds and on the explicit inversion of a component of the measurements. Instability estimates, by contrast, only require upper bounds, namely compression estimates, in the sense of approximation numbers, for the information propagated through an optically thick layer. We derive such upper bounds for general collision operators, of integral type as well as of diffusion type in the velocity variable. The resulting estimates hold uniformly in the small parameters of the problem. For kinetic and fractional Fokker--Planck operators, they show that no H\"older stability estimate holds. We also show that they are sharp, in the order of the relevant physical scale, in two settings where matching stability estimates are available: the diffusive regime of radiative transfer and highly forward-peaked scattering. We extend several results to time-harmonic and time-dependent measurements, the latter being the most general boundary data, and show that isotropic sources and angularly averaged measurements make the scattering coefficient logarithmically unstable at every fixed optical thickness.
\end{abstract}

\begin{NoHyper}{\renewcommand{\thefootnote}{}}\end{NoHyper}

\section{Introduction}\label{sec:intro}

Kinetic equations model the propagation of particles that are absorbed and scattered by an underlying medium: photons in optical tomography and in radiative transfer, neutrons, charged particles in radiotherapy. Inverse problems for such equations aim to reconstruct the absorption and scattering properties of the medium from measurements of the outgoing particle density, given the incoming one. When the full angularly resolved density is measured, the measurements are encoded by the albedo operator $\A$, which maps incoming boundary conditions to outgoing ones. Its time-dependent version $\A^{\rm td}$, which maps incoming conditions resolved in time, position and direction to the corresponding outgoing ones, is the most complete boundary measurement: stationary, time-harmonic, band-limited, time-gated and angularly averaged measurements are all obtained from it by pre- and postprocessing.

The stability of this reconstruction depends strongly on the optical properties of the medium. In optically thin media, a fraction of the particles propagates ballistically from the source to the detector. The singular part of the Schwartz kernel of $\A$ associated with these particles determines line integrals of the absorption, and hence the absorption, in a stable manner \cite{CS96,CS99,Wan99,BJ08,Bal09}. Single scattering then determines the scattering kernel \cite{CS99,BJ08,BJ10}. These results hold for time-dependent and time-harmonic data \cite{BJ10,BJLM11,BM12}, for angularly averaged measurements with angularly resolved sources \cite{Lan08} or time-resolved data \cite{BJ09}, and, for velocity-dependent coefficients, modulo a natural gauge \cite{ST09,MST10}. Stability in weaker Wasserstein-type metrics is obtained in \cite{BJ18}. In optically thick media the ballistic and singly scattered contributions become exponentially small. In the diffusive regime, where the mean free path $\eps$ is small compared with the size of the domain (a small Knudsen number), the transport solution is approximated by the solution of a diffusion equation \cite{BLP79}, whose inverse problem is severely ill-posed. It was shown in \cite{LLU19} that the reconstruction of the total attenuation, and hence of the absorption or of the scattering coefficient when the other one is known, remains H\"older stable, but with constants that deteriorate like $e^{C/\eps}$. Related results on the deterioration of stability in the diffusion limit, for linearized and Bayesian formulations, are in \cite{CLW18a,CLW18b,LNW22}.

The above stability estimates all rely on the explicit inversion of a part of the measurements that is separated from the rest by its singular structure, or on an explicit asymptotic model. Some kinetic models of physical interest have no such structure. When scattering is strongly forward-peaked, as in biological tissues or for charged particles, the scattering operator is often replaced by a Fokker--Planck operator, i.e., a Laplacian in the angular variable \cite{Pom92}, or by a fractional Laplacian, which arises as the limit of Henyey--Greenstein kernels \cite{HG41,BP21}. These operators have no ballistic component, and we are not aware of H\"older stability estimates for the corresponding inverse problems.

Instability estimates address the converse question: they show that coefficients that differ by a prescribed amount may generate nearly identical measurements. Following \cite{Man01,DCR03}, which showed that logarithmic stability estimates such as those of \cite{Ale88} are optimal, such estimates are obtained by a counting argument. The a priori class of coefficients contains exponentially many well-separated elements, whereas the forward map factors through a set of small entropy, so that two of these elements must produce close measurements. Compression properties of the forward map were identified in \cite{KRS21} as the central ingredient of this argument, and used to derive instability estimates for a large class of elliptic and parabolic problems. See also \cite{RS18,BCR25,KW22,BLOS26,Isae11,Isae13}. For radiative transfer near the diffusion limit, instability for angularly averaged measurements was shown in \cite{ZZ19}. Recently, the work \cite{DFRV26} combined the framework of \cite{KRS21} with quantitative estimates for the diffusion approximation obtained by maximum principle arguments \cite{DV26}. For constant scattering, isotropic incoming data and measurements of the outgoing current, in dimension $n\ge3$ and in general strictly convex geometries, it is shown there that the reconstruction of the absorption is at best logarithmically stable for measurement errors above a threshold that is polynomial in the Knudsen number, and at best of power type below this threshold.

The main observation of this paper is that the compression properties needed in \cite{KRS21} are {upper} bounds on solutions of the kinetic equation, which can be obtained under much weaker assumptions than the lower bounds underlying stability estimates. They require neither the identification of a limiting model nor any singular decomposition. Instability estimates therefore hold in settings where stability is not known, and their derivation exposes the physical mechanism responsible for the ill-posedness. We derive the required upper bounds from three structural properties of the collision operator. For collision operators with a spectral gap, an energy (Caccioppoli) inequality shows that the non-equilibrium part of interior solutions is small, and the first moment of the equation bounds the gradient of the equilibrium part in $H^{-1}$, which controls its oscillations. For collision operators that are elliptic in the angular variable, the dissipation controls high angular frequencies, and an averaging inequality converts this control into spatial compactness. For integral operators with kernels bounded below, a regeneration argument combined with velocity averaging provides compactness at the scale of the regeneration length. In each case, iterating the estimate on nested domains yields compression estimates, i.e., bounds on approximation numbers that decay exponentially in the rank, down to a \emph{floor} given by the amplitude of the information that crosses the layer surrounding the unknown coefficients without being mixed by the collision operator.

These results apply to the reconstruction of the absorption, of the scattering coefficient, of both jointly, and of collision kernels, for general and possibly rough media. They hold uniformly in the Knudsen number in the diffusive regime, and the logarithmic regime extends down to measurement errors exponentially small in the inverse Knudsen number. For kinetic and fractional Fokker--Planck operators the floor vanishes, and we obtain logarithmic instability at all levels of measurement error. In particular no H\"older stability estimate can hold, whatever the optical thickness of the medium. For forward-peaked integral kernels converging to such operators, for instance Henyey--Greenstein kernels with anisotropy factor converging to one, the floor is determined by the total scattering rate $\Sigma_0$. Combined with the stability provided by the ballistic part of the albedo operator, this shows that the transition between power-law stability and logarithmic instability occurs at a level of measurement error of order $e^{-c\Sigma_0}$, an instance of increasing stability \cite{KUW21}. When the angular diffusion coefficient is small, particles form pencil beams. The inverse problem then becomes stable for features larger than the beam width, while finer features remain exponentially unstable. The instability results extend to time-harmonic data on frequency bands and to band-limited time-resolved data, to gauge equivalence classes, and to small-data measurements for nonlinear kinetic equations, such as radiative transfer with two-photon absorption, for which uniqueness and stability results are obtained in \cite{LUY21,LY24,SZ22}. With isotropic sources and angularly averaged measurements, the scattering coefficient is logarithmically unstable at every fixed optical thickness, even in optically thin media. This quantifies the severe ill-posedness of the linearized problem obtained in \cite{BLM08}.

Errors are measured in the $\mathcal L(L^1,L^1)$ norm of \cite{BJ08,LLU19}, and hence in the weaker Wasserstein-type metrics of \cite{BJ18}, whenever the background has an interior smoothing property. This is the case for integral operators with kernels bounded below, for the Fokker--Planck operator with constant coefficient, and for constant isotropic scattering, including angularly averaged measurements. Otherwise, and in particular for fractional angular operators and rough angular diffusion coefficients, they are measured in $\mathcal L(L^2,L^2)$. We quantify the deterioration of stability through the optimal H\"older constants.

A sharp instability estimate requires a matching stability estimate. We identify two settings where both are available, and where our estimates are sharp in the order of the relevant physical scale: the diffusive regime of radiative transfer and highly forward-peaked scattering. For constant isotropic scattering, an exact analysis of the integral equation satisfied by the angular average of the solution shows that the logarithmic regime and the exponential deterioration of the H\"older constants persist, in $\mathcal L(L^1,L^1)$ norms, for time-harmonic data on frequency bands, for band-limited time-resolved data, and for the time-dependent albedo operator with unlimited temporal bandwidth. This analysis gives the control of high temporal frequencies required for unlimited bandwidth, which we do not obtain from the general compression estimates, and it also provides the floors with explicit rates. No choice of sources and detectors can therefore remove the instability.

Section~\ref{sec:setting} introduces the notation and the hypotheses, states the main results, and compares them with the available stability estimates. Section~\ref{sec:mechanism} presents the factorization of the measurement operator and the instability mechanism. Section~\ref{sec:compression} derives the compression estimates. The main results are proved in section~\ref{sec:proofs} for general collision operators, including the stability above the beam width for pencil beams, in section~\ref{sec:const} for constant isotropic scattering, including time-dependent measurements with unlimited bandwidth, and in section~\ref{sec:av} for isotropic sources and angularly averaged measurements. The generic approximation results on which the compression estimates rest may be of independent interest: the iteration on nested domains (Lemma~\ref{lem:nested}), the averaging inequality at fixed spatial frequency (Lemma~\ref{lem:sfa}), the harmonic, Taylor and Gevrey widths (Lemmas~\ref{lem:harmw}, \ref{lem:taylorw} and \ref{lem:gevreyw}), and the uniform mean-value inequality for $-\Delta+\mathsf y$ with complex $\mathsf y$ (Lemma~\ref{lem:mv}). Appendix~\ref{app:routine} contains the proofs on collision operators, medium constants, regeneration, interior smoothing and the Feynman--Kac representation, Appendix~\ref{app:symbol} the symbol analysis for constant isotropic scattering and for the subcritical scattering of section~\ref{sec:av}, and Appendix~\ref{app:notation} the notation.

\section{Notation, hypotheses and main results}\label{sec:setting}

\subsection{Kinetic equations}
Let $\Omega\subset\R^n$, $n\ge2$, be a bounded, strongly convex domain with $C^2$ boundary and outward unit normal $\nu$. Let $R=\operatorname{diam}\Omega$ and $d(x):=\operatorname{dist}(x,\partial \Omega)$. Velocities belong to the unit sphere $V=S^{n-1}$, equipped with the normalized measure $\dd v$. We write $\avg f=\int_Vf\dd v$, $\Pi^\perp f=f-\avg f$, and $\ipV fg=\int_Vf\bar g\dd v$. The incoming and outgoing boundaries are $\Gamma_\pm=\{(x,v)\in\partial \Omega\times V:\pm\nu(x)\cdot v>0\}$, equipped with the measure $\dd\xi=|\nu\cdot v|\dd S(x)\dd v$. We consider the stationary kinetic equation
\begin{equation}\label{eq:kin}
Tu:=v\cdot\nabla_xu+\sigma_a(x)u+\Ll_xu=0\ \text{ in }\Omega\times V,\qquad u=g\ \text{ on }\Gamma_-,
\end{equation}
where $\sigma_a\ge0$ is the absorption coefficient and $\Ll_x$ is a collision operator acting on the velocity variable. The albedo operator is $\A g=u|_{\Gamma_+}$. The adjoint problem is $T^*w=-v\cdot\nabla_xw+\sigma_aw+\Ll_x^*w=0$, with $w=h$ on $\Gamma_+$. Coefficients and boundary data are real-valued.

We assume throughout that the inflow problems for $T$ and $T^*$ are well posed in $L^p$ for $p\in\{1,2,\infty\}$, with positivity-preserving solution operators, and that Green's identity and the energy identity
\begin{equation}\label{eq:green}
\begin{gathered}
\int_{\Omega\times V}\big((Tu)w-u\,T^*w\big)=\int_{\Gamma_+}uw\dd\xi-\int_{\Gamma_-}uw\dd\xi,\\ \int_{\Omega\times V}(Tu)u=\frac12\int_{\partial \Omega\times V}(\nu\cdot v)u^2\dd S\dd v+\int\sigma_au^2+\int_\Omega\ipV{\Ll_xu}u\dd x
\end{gathered}
\end{equation}
hold. These properties are classical for integral collision operators \cite{DL93,CS99,BJ08} and for kinetic Fokker--Planck operators \cite{Mis10}.

\begin{definition}[medium constants]\label{def:medium}
For $p\in\{1,2,\infty\}$, $G_0$ is the largest of the norms $L^p(\Gamma_\mp,\dd\xi)\to L^p(\Omega\times V)$ of the solution operators of $T$ and $T^*$ with boundary data, and $G$ is the largest of their $L^p\to L^p$ norms with volume sources and vanishing boundary data. When the exponent matters, we write $G_p$ and $G_{0,p}$.
\end{definition}

These constants quantify the absence of trapping, and are bounded in Lemma~\ref{lem:Gbound} below.

Collisions mix velocities in three ways, which define three classes of collision operators: by regenerating the velocity at a rate bounded below (C1); by relaxing the non-equilibrium part $\Pi^\perp u$ at a rate $\lambda$, which is the structure of the diffusion approximation (C2); and by damping angular oscillations of degree $l$ at a rate $\mathsf Dl^{2s}$, saturated at the collision rate $\Sigma_0$, which is the structure of forward-peaked collisions (C3).

\begin{definition}[collision classes]\label{def:classes}
\emph{(C1) Kernels bounded below.} $\Ll_xu(v)=\Sigma(x,v)u(v)-\int_Vk(x,v',v)u(v')\dd v'$, where the measurable kernel $k$, which describes scattering from $v'$ to $v$, satisfies $0<k_0\le k\le k_1$, and where the total rate $\Sigma\le\Sigma_1$ dominates both marginals of $k$, i.e., $\Sigma(x,v)\ge\int_Vk(x,v,v'')\dd v''$ and $\Sigma(x,v)\ge\int_Vk(x,v',v)\dd v'$. We call $\ell=k_0^{-1}$ the regeneration length and set $H_\Ll:=L^2(V)$.

\emph{(C2) Spectral gap.} $\Ll_x$ is a closed operator on $L^2(V)$, measurable in $x$, with form domain $H_\Ll\subset L^2(V)$ and $\norm\cdot_{H_\Ll}\ge\norm\cdot_{L^2(V)}$. It satisfies $\Ll_x1=\Ll_x^*1=0$ and, for constants $\lambda,\Lambda,\Lambda_v>0$,
\begin{gather*}
\operatorname{Re}\ipV{\Ll_xf}f\ge\lambda\norm{\Pi^\perp f}^2_{H_\Ll},\qquad |\ipV{\Ll_xf}g|\le\Lambda\norm{\Pi^\perp f}_{H_\Ll}\norm{\Pi^\perp g}_{H_\Ll},\\ \norm{\Ll_xv_j}_{L^2(V)}+\norm{\Ll_x^*v_j}_{L^2(V)}\le\Lambda_v ,
\end{gather*}
where $v_j$ denotes the $j$-th coordinate function.

\emph{(C3) Angular ellipticity.} $\Ll_x$ is measurable in $x$, satisfies $\Ll_x1=\Ll_x^*1=0$ and $\norm{\Ll_xv_j}+\norm{\Ll_x^*v_j}\le C_\Ll\mathsf D$ in $L^2(V)$, and its form is sectorial, $|\operatorname{Im}\ipV{\Ll_xf}f|\le C_\Ll\operatorname{Re}\ipV{\Ll_xf}f$, and comparable to that of a fractional Laplacian truncated at $\Sigma_0$:
\[
c_\Ll\big(\min\{\mathsf D(-\Delta_{S^{n-1}})^s,\Sigma_0\}f,f\big)_V\le\operatorname{Re}\ipV{\Ll_xf}f\le C_\Ll\mathsf D\big((-\Delta_{S^{n-1}})^sf,f\big)_V ,
\]
for an order $s\in(0,1]$, an angular diffusion coefficient $\mathsf D>0$, constants $0<c_\Ll\le C_\Ll$ and a cutoff $\Sigma_0\in(0,\infty]$. We set $H_\Ll=H^s(V)$ if $\Sigma_0=\infty$, and $H_\Ll=L^2(V)$ otherwise.
\end{definition}

An operator may belong to several classes. Operators in (C3) satisfy the first and third conditions of (C2) with $\lambda\simeq\min\{\mathsf D,\Sigma_0\}$ and $\Lambda_v\simeq\mathsf D$, and all of (C2), with $\lambda\simeq\Lambda\simeq\Lambda_v\simeq\mathsf D$, when $\Sigma_0=\infty$. The classes differ in the smallest length at which collisions mix, namely $\ell$, $\lambda^{-1}$ and $\Sigma_0^{-1}$, which determines the floors below. For forward-peaked scattering, $\Sigma_0^{-1}\ll\mathsf D^{-1}$. Only (C1) allows non-conservative scattering. None of the classes requires symmetry.

\begin{definition}[diffusive scaling]\label{def:diffusive}
In the diffusive scaling, $\Ll_x=\eps^{-1}\sigma_s(x)\Ll_1$ and $\sigma_a=\eps\sa$, where $\Ll_1$ belongs to (C2) with constants of order one, and $\underline\sigma_s\le\sigma_s\le\overline\sigma_s$ for constants $0<\underline\sigma_s\le\overline\sigma_s$.
\end{definition}

The constants of (C2) for $\Ll_x$ are then of order $\eps^{-1}$. In the next lemma, $\angle(v,v')$ denotes the angle between $v$ and $v'$. The lemma is proved in Appendix~\ref{app:examples}, and Lemma~\ref{lem:Gbound}, which bounds the medium constants, in Appendix~\ref{app:Gbound}.

\begin{lemma}\label{lem:examples}
(i) \emph{Integral operators.} If $k\ge k_0$ is doubly stochastic, i.e., $\int k\dd v=\int k\dd v'=1$, then $I-\Kk_k$, where $\Kk_kf(v)=\int_Vk(v',v)f(v')\dd v'$, belongs to (C1), and to (C2) with $\lambda=k_0$, $H_\Ll=L^2(V)$, $\Lambda\le2$ and $\Lambda_v\le4$. In particular, isotropic scattering belongs to these classes, and so do the Henyey--Greenstein kernels $(1-\mathsf g^2)/|v-\mathsf gv'|^n$, $\mathsf g\in(0,1)$, with $k_0\simeq1-\mathsf g$.

(ii) \emph{Angular diffusions.} The diffusions $-\nabla_v\cdot(A(x,v)\nabla_v)$ on $S^{n-1}$, with $A$ symmetric, $c\mathsf D\le A\le C\mathsf D$, measurable in $x$ and with Lipschitz constant in $v$ at most $C\mathsf D$, belong to (C2) and to (C3) with $s=1$ and $\Sigma_0=\infty$. So do the fractional diffusions $\mathsf D(x)(-\Delta_{S^{n-1}})^s$, $s\in(0,1)$, with this $s$, for measurable $\mathsf D(x)\in[c\mathsf D,C\mathsf D]$.

(iii) \emph{Forward-peaked kernels.} Let $s\in(0,1)$, $\phi:=\angle(v,v')$ and $\phi_0\in[0,\pi/4]$. Let $k(x,v',v)=k(x,v,v')$ satisfy $c\mathsf D\phi^{-(n-1)-2s}\mathbf1_{\phi>\phi_0}\le k\le C\mathsf D\phi^{-(n-1)-2s}$, with truncated first moments $|\int_{\phi>\eta}k(v'-v)\dd v'|\le C\mathsf D$ for all $\eta>0$. Then the operator with form $\frac12\iint k|f(v)-f(v')|^2\dd v\dd v'$, which is the integral operator with total rate $\Sigma=\int k\dd v'$ when $k$ is integrable, belongs to (C3) with $\Sigma_0\simeq\mathsf D\phi_0^{-2s}$, and $\Sigma_0=\infty$ if $\phi_0=0$. In particular, truncated power laws and their perturbations by symmetric factors bounded above and below and Lipschitz in $v'$ belong to (C3), and so do the Henyey--Greenstein operators $\sigma_s(I-\Kk_{\mathsf g})$, with $s=\frac12$, $\mathsf D=\sigma_s(1-\mathsf g)$ and $\Sigma_0=\sigma_s$. Kernels $\Sigma\phi_0^{1-n}\phi_{\rm pr}(\phi/\phi_0)$, with $\phi_{\rm pr}\ge0$ compactly supported and positive near $0$, belong to (C3) with $s=1$, $\mathsf D\simeq\Sigma\phi_0^2$ and $\Sigma_0\simeq\Sigma$.

All constants are independent of $\mathsf g$ and $\phi_0$.
\end{lemma}

The medium constants of the backgrounds used below are bounded as follows.

\begin{lemma}\label{lem:Gbound}
(i) Assume that $\Ll_x1=\Ll_x^*1=0$ and that the first and third conditions of (C2) hold. Then, with a constant $C_\Omega$ depending only on $\Omega$,
\[
G_2\le C_\Omega\Big(1+\norm{\sigma_a}_\infty+\frac{(1+\Lambda_v+\norm{\sigma_a}_\infty)^2}\lambda\Big),\qquad G_{0,2}\le C_\Omega\Big(1+\norm{\sigma_a}_\infty^{1/2}+\frac{1+\Lambda_v+\norm{\sigma_a}_\infty}{\lambda^{1/2}}\Big),
\]
and $G_{0,\infty}\le1$. (ii) Assume that $\Ll_x1=\Ll_x^*1=0$ and $\Ll_xv_j=\Ll_x^*v_j=\mu_1v_j$ for $j=1,\dots,n$, with an $x$-independent $\mu_1>0$. Then $G\le C(R+\mu_1R^2)$ and $G_0\le C$ for $p\in\{1,2,\infty\}$, with $C$ depending only on $n$ and on the convexity of $\Omega$. (iii) Assume (C1) and $G_2<\infty$. Then $G_1+G_\infty+G_{0,1}\le C_\ell(\ell+G_2)$, where $C_\ell$ depends polynomially on $R/\ell$, $k_1\ell$ and $\Sigma_1\ell$.
\end{lemma}

In the diffusive scaling, part (i) gives $G_2\lesssim\eps^{-1}$ and $G_{0,2}\lesssim\eps^{-1/2}$ for arbitrary bounded measurable coefficients, and parts (i) and (iii) give $G+G_0\le C\eps^{-C}$ in all three norms under (C1) and (C2). Part (ii) gives $G\lesssim\eps^{-1}$ and $G_0\lesssim1$ when $\sigma_s$ is constant and $\Ll_1$ is rotation invariant. Under (C3), part (i) gives bounds that remain bounded as $\Sigma_0\to\infty$.

\subsection{Unknown coefficients and measurements}\label{sec:measurements}
The unknown coefficients are supported in a compact set $K\subset \Omega$ with nonempty interior. We set $d_K:=\operatorname{dist}(K,\partial \Omega)$ and $\dmax:=\sup\{d(x):x\in\operatorname{int}K\}$, the largest distance to $\partial\Omega$ of interior points of $K$, and fix a closed ball $K_*\subset\operatorname{int}K$ with $d_{K_*}\ge\frac12\dmax$.

\begin{definition}[perturbations and a priori class]\label{def:apriori}
A perturbation of $T$ is an operator $B$ acting as $Bu(x,v)$, with $B=0$ for $x\notin K$, of one of three types: an absorption perturbation $B=b(x)$, a perturbation $B=b(x)\Ll^{(1)}_x$ of the collision coefficient, where $\Ll_x=\sigma(x)\Ll^{(1)}_x$ with a unit collision operator $\Ll^{(1)}_x$ ($\Ll_1$ in the diffusive scaling), or a perturbation $B=\Ll'_x-\Ll_x$ of the collision kernel whose kernel $k'-k$ has vanishing marginals, $\int(k'-k)\dd v=\int(k'-k)\dd v'=0$. The a priori class $\Sc$ is the set of functions $f\in C^m$ of the $\bar n$ relevant variables, supported in $K$, with $\norm f_{C^m}\le M$, and $\Sc_+:=\{f\in\Sc:\ f\ge0\}$ is its nonnegative part, where $\bar n=n$ for coefficients depending on $x$ and $\bar n=3n-2$ for kernels $k(x,v',v)$.
\end{definition}

The condition on the marginals ensures that conservative collision operators remain conservative. The perturbations constructed below are supported in $K_*$, which is why the floors are expressed in terms of $\dmax$. We write $\delta:=\norm{p_1-p_2}_\infty$ for the distance between two coefficients.

Measurement errors are quantified by the operator norm $\opn B$ of $\mathcal L(L^1(\Gamma_-,\dd\xi),L^1(\Gamma_+,\dd\xi))$ used in \cite{BJ08,LLU19}, and by the $\mathcal L(L^2,L^2)$ norm $\norm B_2$ with the same measures. The Kantorovich--Rubinstein metric
\[
\norm B_W=\sup\Big\{\Big|\int_{\Gamma_+}(Bg)h\dd\xi\Big|:\ \norm g_{L^1}\le1,\ \norm h_\infty+\operatorname{Lip}(h)\le1\Big\},
\]
in which stability is established in \cite{BJ18}, satisfies $\norm B_W\le\opn B$. Instability estimates in $\opn\cdot$ therefore also hold in $\norm\cdot_W$. Moreover, any measurement of the form $\mathcal M\A\mathcal E$, where $\mathcal E$ and $\mathcal M$ are bounded preprocessing and postprocessing operators (angular averaging, isotropic sources, partial data, detector blur), satisfies $\norm{\mathcal M(\A_1-\A_2)\mathcal E}\le\norm{\mathcal M}\norm{\mathcal E}\norm{\A_1-\A_2}$, and inherits the instability of $\A$.

Time-dependent measurements are described by the time-dependent albedo operator $\A^{\rm td}:L^1(\R\times\Gamma_-)\to L^1(\R\times\Gamma_+)$, which maps $g$ to $u|_{\R\times\Gamma_+}$, where $u$ solves the causal problem $\eps\partial_tu+Tu=0$ with $u=g$ on $\R\times\Gamma_-$. Here $\eps$ is the time scale of the kinetic equation: $\eps=1$ unless the diffusive scaling is used, in which particles have speed $\eps^{-1}$. Its operator norm is denoted by $\optd\cdot$. For $\omega\in\C$, the time-harmonic albedo operator $\A^\omega$ is defined by \eqref{eq:kin} with $\sigma_a$ replaced by $\sigma_a-i\eps\omega$, so that $\A=\A^0$, and $\A^\omega$ is the Fourier transform in time of $\A^{\rm td}$ when the latter decays in time. For a Schwartz function $\varphi$ on $\R$, the band-limited (detector-filtered) measurement is $\A_\varphi=\varphi*_t\A^{\rm td}$. All these measurements, and their processed versions, are thus obtained from $\A^{\rm td}$.

\begin{definition}[stability modulus and H\"older constants]\label{def:stability}
A stability modulus is a nondecreasing function $\varpi$ such that $\norm{p_1-p_2}_\infty\le\varpi(\norm{\A[p_1]-\A[p_2]})$ for all $p_1,p_2$ in the a priori class. For $\alpha\in(0,1]$ and a given norm on the measurements, the optimal H\"older constant is
\[
\Hol_\alpha:=\sup\Big\{\frac{\norm{p_1-p_2}_\infty}{\norm{\A[p_1]-\A[p_2]}^\alpha}:\ p_1\ne p_2\in\Sc\Big\}\in(0,\infty],
\]
the smallest constant in a H\"older stability estimate with exponent $\alpha$.
\end{definition}

The instability estimates below are lower bounds for any stability modulus and for $\Hol_\alpha$. Since $\norm{p_1-p_2}_\infty\le2M$, we have $\Hol_\alpha\le\Hol_{\alpha_0}^{\alpha/\alpha_0}(2M)^{1-\alpha/\alpha_0}$ for $\alpha\le\alpha_0$, so that lower bounds on $\Hol_\alpha$ transfer to larger exponents, and H\"older stability estimates to smaller ones. For integral collision operators, the ballistic part of the albedo operator determines line integrals of the absorption (Proposition~\ref{prop:chord}). We denote by $\alpha_X=\alpha_X(n,m)\in(0,1)$ the resulting H\"older exponent, which is that of the X-ray transform on $\Sc$.

Throughout, $c$ and $C$ denote positive constants that may change from line to line. They depend on $n$, $m$, $M$, $\Omega$, $K$ and on the constants of the collision classes, but not on $\eps$, $\Sigma_0^{-1}$, $\delta$, or the level $\tau$ of measurement error. Their dependence on $\mathsf D$ is indicated when it occurs.

\subsection{The stationary albedo operator}\label{sec:mainstat}
Theorem~\ref{thm:iso} is proved in section~\ref{sec:const}, Theorem~\ref{thm:pbstab} in section~\ref{sec:pencil}, and the other results of this subsection in section~\ref{sec:proofs}. Our first result concerns the diffusive regime of radiative transfer.

\begin{theorem}[diffusive regime]\label{thm:diff}
Consider the diffusive scaling of Definition~\ref{def:diffusive}, let the unknown be the absorption $\sa$, the scattering coefficient $\sigma_s$, both jointly, or the collision kernel, and let $\gamma:=\bar n/(m(2n+3))$.

\emph{Instability in $\norm\cdot_2$.} There exist $\eps_1,\delta_0>0$ such that, for all $\eps\le\eps_1$ and $\delta\le\delta_0$, there are coefficients $p_1,p_2$ in the a priori class with $\norm{p_1-p_2}_\infty=\delta$ and
\begin{equation}\label{eq:diff}
\norm{\A[p_1]-\A[p_2]}_2\le C_G\,\delta\big(e^{-c\delta^{-\gamma}}+e^{-c\dmax/\eps}\big),
\end{equation}
where $C_G=C\eps$ when $G_{0,2}\le C$, and $C_G=C$ in general.

\emph{Consequences.} Every stability modulus satisfies $\varpi(\tau)\ge c(\log1/\tau)^{-1/\gamma}$ for $Ce^{-c\dmax/\eps}\le\tau\le\tau_0$, and $\log\Hol_\alpha\ge c\alpha\dmax/\eps-C\log(1/\eps)$ for every $\alpha\in(0,1]$.

\emph{Instability in $\opn\cdot$.} When $\Ll_1$ belongs to (C1), the estimate \eqref{eq:diff} holds in $\opn\cdot$ for all these unknowns, with $C_G$ replaced by $C\eps^{-p_0}$ for some $p_0\ge0$. The bound on $\Hol_\alpha$ then holds as stated. The bound on $\varpi$ holds for $Ce^{-c\dmax/\eps}\le\tau\le\eps^C$, and up to $\tau_0$ for the absorption when moreover $G\le C\eps^{-1}$ and $G_0\le C$ for $p\in\{1,\infty\}$. When $\Ll_1=-\Delta_{S^{n-1}}$ and $\sigma_s$ is constant, these statements, including the bound on $\varpi$ up to $\tau_0$, hold in $\opn\cdot$ for the absorption.
\end{theorem}

\begin{remark}[two regimes]\label{rem:diff}
The estimate \eqref{eq:diff} holds uniformly in $\eps$, and its proof requires neither regularity of the background coefficients nor a diffusion limit. Its right-hand side is the sum of two terms, which dominate in turn as $\delta$ decreases and correspond to two regimes of the measurement error $\tau$. The first term, $e^{-c\delta^{-\gamma}}$, is the one obtained for elliptic equations: measurements with error $\tau\ge Ce^{-c\dmax/\eps}$ do not distinguish coefficients at distance $\delta\simeq(\log1/\tau)^{-1/\gamma}$, so that any reconstruction is at best logarithmically stable, as for the diffusion equation. The second term, $e^{-c\dmax/\eps}$, is the floor. It is the amplitude of the particles that cross the layer of thickness of order $\dmax$ between the perturbation and $\partial\Omega$ with few collisions, which is exponentially small since the mean free path is of order $\eps$, and which the diffusion approximation neglects. For errors $\tau<Ce^{-c\dmax/\eps}$, the estimate no longer prevents stable reconstructions, but it shows that the H\"older constants grow exponentially in $\dmax/\eps$.

The matching stability estimate is \cite[Thm.~1.2]{LLU19}, obtained in a convex domain of $\R^n$, $n\in\{2,3\}$, for velocities in an open set of speeds $v_{\min}<|v|<v_{\max}$ and nonnegative coefficients bounded in $H^{3/2+r'}$, $r'>0$. With $\mathsf{Kn}:=\eps$, it bounds the total attenuation: $\norm{\Delta(\mathsf{Kn}\,\sigma_a+\mathsf{Kn}^{-1}\sigma_s)}_\infty\le C\mathsf{Kn}^{-1+\alpha_0}(e^{C/\mathsf{Kn}}\opn{\Delta\A})^{\alpha_0}$ for some $\alpha_0\in(0,1)$, with $C$ of order $\sigma_s\operatorname{diam}(\Omega)/v_{\min}$, hence H\"older stability for either coefficient when the other one is known. Its proof, a ballistic bound as in Proposition~\ref{prop:chord} followed by the stability of the X-ray transform, applies to velocities on the unit sphere, and our class $\Sc_+$ is contained in its class when $m>3/2+r'$. Together with Theorem~\ref{thm:diff} for $\Ll_1$ in (C1), it yields $\log(1/\tau_{\rm tr})\simeq\eps^{-1}$ for the transition level $\tau_{\rm tr}$ and $\log\Hol_{\alpha_0}\simeq\alpha_0/\eps$ for both unknowns, with constants $c\dmax$ and $C$ that are not matched. Corollary~\ref{cor:bracket} makes the constants explicit for constant isotropic scattering. The polynomial deterioration obtained in \cite{CLW18a} concerns linearized problems with smooth perturbations, and does not contradict the exponential one.

The factor $\eps^{-p_0}$ in the $\opn\cdot$ estimate enters the bound on $\Hol_\alpha$ only through the term $C\log(1/\eps)$. It restricts the bound on $\varpi$ to $\tau\le\eps^C$, since only then is $\log(\eps^{-p_0}/\tau)$ comparable to $\log(1/\tau)$. This restriction disappears for the absorption when $G\le C\eps^{-1}$ and $G_0\le C$. The forward map is then Lipschitz with constant $C\eps$ in $\opn\cdot$, so that pairs of coefficients at distance $\delta_0$ have measurements at distance at most $C\eps\delta_0$, and $\varpi(\tau)\ge\delta_0$ for $\tau\ge C\eps\delta_0$.
\end{remark}

For constant isotropic scattering, the interior structure of solutions can be computed exactly, which gives the floor with an explicit rate. Theorem~\ref{thm:diff} with $\Ll_1=I-\avg\cdot$ already gives the order $\eps^{-1}$ of the rate, but with a small unspecified constant inherited from the iteration of Lemma~\ref{lem:nested}. Let $\Ll=\Sigma(I-\avg\cdot)$ with $\Sigma=\sigma_s/\eps$ and a constant $\sigma_s>0$, let the background absorption vanish, and let the unknown absorption be $\sigma_a=\eps\sa$ with $\sa\in\Sc_+$. Let $\gamma_{\rm st}:=n/(m(2n-1))$.

\begin{theorem}[constant isotropic scattering]\label{thm:iso}
Let $\kappa\in(0,\sigma_s\dmax)$. For all $\eps\in(0,1]$ and $\delta\le\delta_0$ there are $\tilde\sigma_{a,1},\tilde\sigma_{a,2}\in\Sc_+$ with $\norm{\tilde\sigma_{a,1}-\tilde\sigma_{a,2}}_\infty=\delta$ and
\[
\opn{\A[\tilde\sigma_{a,1}]-\A[\tilde\sigma_{a,2}]}\le C\eps\delta\big(e^{-c\delta^{-\gamma_{\rm st}}}+e^{-\kappa/\eps}\big).
\]
The constants depend on $\kappa$.
\end{theorem}

\begin{remark}[rates]\label{rem:rates}
The rate $\sigma_s\dmax$ is the decay of the largest non-diffusive contributions that reach the deepest admissible point. These are particles that arrive uncollided from the boundary and leave diffusively, with weight $e^{-\sigma_s\dmax/\eps}$. The ballistic part, which gives the upper bounds of Corollary~\ref{cor:bracket}, has the larger rate $\sigma_s|\mathcal C|\ge2\sigma_sd(x)$ along a chord $\mathcal C$ through $x$.
\end{remark}

\begin{remark}[comparison with \cite{DFRV26}]\label{rem:dfrv}
The work \cite{DFRV26} uses the outgoing current $\Lambda_{\rm cur}f=\eps^{-1}\int_{S^{n-1}}v\cdot\nu\,u\dd v$ for isotropic data $f$, measured in $\mathcal L(H^{s_{\rm c}}(\partial\Omega),H^{-s_{\rm c}}(\partial\Omega))$ for a large Sobolev order $s_{\rm c}$, absorptions bounded in $H^{\gamma_{\rm c}}$ with $\gamma_{\rm c}>\lfloor n/2\rfloor+3$, $L^2$ distances, and a boundary of class $C^{5+\lfloor n/2\rfloor,1}$. Both \cite[Thm.~1.1]{DFRV26} and the present results give lower bounds of the form $\varpi(\tau)\gtrsim\min\{(\log1/\tau)^{-a},(\tau/\fl)^{\alpha}\}$, up to logarithmic factors, where $\fl$ is the level below which the instability becomes of power type. In \cite{DFRV26}, $\fl=\eps^{1/8}$, set by the error of the diffusion approximation, and $\alpha=8\gamma_{\rm c}/(s_{\rm c}-s_1)$ with $s_1=92+\lfloor n/2\rfloor$. Since $\Lambda_{\rm cur}=\mathcal M\A\mathcal E$, where $\mathcal E:H^{s_{\rm c}}(\partial\Omega)\to L^2(\Gamma_-,\dd\xi)$ and $\mathcal M:L^2(\Gamma_+,\dd\xi)\to H^{-s_{\rm c}}(\partial\Omega)$ are bounded, and since the pairs of Lemma~\ref{lem:capacity}(i) are also separated in $L^2$, Theorem~\ref{thm:diff} with $\Ll_1=I-\avg\cdot$, in $\norm\cdot_2$, together with Corollary~\ref{cor:smoothing} for $s_E=s_{\rm c}/(n-1)$, gives this form with $\fl=e^{-c\dmax/\eps}$ and $\alpha=\alpha_E=2m(n-1)/(2m(n-1)+s_{\rm c}n)$, up to powers of $\eps$. The logarithmic regime thus extends from errors of order $\eps^{1/8}$ down to errors of order $e^{-c\dmax/\eps}$. Below these levels, the exponents are not directly comparable, since the a priori classes differ. For equal exponents, the second bound would exceed the first by the factor $(\eps^{1/8}e^{c\dmax/\eps})^\alpha$, exponential in $\eps^{-1}$. The remainder estimates of \cite[Thm.~1.2]{DFRV26}, which describe the diffusion approximation up to the boundary, have no counterpart here.
\end{remark}

Theorem~\ref{thm:diff} uses the structure of the diffusive regime: a conservative collision operator with a spectral gap, and an absorption of order $\eps$. This is the regime in which small mean free paths and informative measurements coexist: when the mean free path is small and the absorption is of order one, the albedo operator is exponentially insensitive to coefficients away from $\partial\Omega$, and instability is uninformative. Theorem~\ref{thm:general} applies to a larger class of collision operators, including non-conservative kernels, but its constants depend polynomially on $R/\ell$. It is therefore informative for optical thicknesses $R/\ell$ of moderate size, where it complements Theorem~\ref{thm:diff}.

\begin{theorem}[general media]\label{thm:general}
Let $\Ll_x$ belong to (C1), with otherwise arbitrary bounded measurable coefficients, and let the unknown be the absorption or the scattering coefficient. There are $N_0\le C(R/\ell)^n$ and $\delta_0\ge C^{-1}$ such that, for $\delta\le\delta_0$, there are coefficients $p_1,p_2$ with $\norm{p_1-p_2}_\infty=\delta$ and
\[
\opn{\A[p_1]-\A[p_2]}\le C\delta\Big(\exp\big(-c\,\delta^{-\frac n{3m}}N_0^{-\frac23}\big)+e^{-c\dmax/\ell}\Big),
\]
where $C$ depends polynomially on $G_0$, $G/\ell$, $k_1\ell$, $\Sigma_1\ell$ and $R/\ell$.

In particular $\log\Hol_\alpha\ge c\alpha\dmax/\ell-C'$, where $C'$ depends logarithmically on the same quantities.
\end{theorem}

When the collision operator is a diffusion in the angular variable, there is no ballistic component, and the floor disappears. This is the case for the anisotropic and fractional angular diffusions with rough dependence on $x$ of Lemma~\ref{lem:examples}(ii). Let
\begin{equation}\label{eq:gammas}
\beta_s:=\Big(1+n+\frac{n(2+s)-1}{2s}\Big)^{-1},\qquad \gamma_s:=\frac nm\,\frac{\beta_s}{2+\beta_s}.
\end{equation}

\begin{theorem}[angular diffusion]\label{thm:angular}
Let $\Ll_x$ belong to (C3) with $\Sigma_0=\infty$, and let the unknown be the absorption or the collision coefficient. Then for every $\delta\le\delta_0$ there are coefficients with $\norm{p_1-p_2}_\infty=\delta$ and
\[
\norm{\A[p_1]-\A[p_2]}_2\le C\delta e^{-c_{\mathsf D}\delta^{-\gamma_s}} ,
\]
where $c_{\mathsf D}>0$ depends polynomially on $\mathsf D$. For $\Ll_x=\mathsf D(-\Delta_{S^{n-1}})$ with constant $\mathsf D$, the same estimate holds in $\opn\cdot$, with $C$ depending on $\mathsf D$.

In particular $\Hol_\alpha=\infty$ for every $\alpha\in(0,1]$.
\end{theorem}

\begin{remark}[small diffusion]\label{rem:angular}
No H\"older stability estimate holds on $C^m$ classes, for any optical thickness. The constant $c_{\mathsf D}$ vanishes as $\mathsf D\to0$: Theorem~\ref{thm:pbstab} below shows that features larger than the beam width are then stably reconstructed. The instability of Theorem~\ref{thm:angular} therefore concerns, for small $\mathsf D$, features smaller than the beam width.
\end{remark}

For integral kernels that converge to an angular diffusion, the floor is determined by the total scattering rate. Examples are the forward-peaked kernels of Lemma~\ref{lem:examples}(iii) with $\mathsf D$ fixed, $\phi_0\to0$ and $k\le C\mathsf D\phi_0^{-(n-1)-2s}$, such as Henyey--Greenstein kernels with $\mathsf g\to1$, and the kernels of width $\phi_0$ with $\Sigma\phi_0^2$ fixed and $\Sigma\to\infty$. When these kernels are rotation invariant and independent of $x$, their medium constants are bounded uniformly by Lemma~\ref{lem:Gbound}(ii). In this setting a stability estimate is available, and we obtain a two-sided result.

\begin{theorem}[highly forward-peaked scattering]\label{thm:peaked}
Let $(\Ll_{\Sigma_0})_{\Sigma_0\ge1}$ be a family of integral operators in (C3) with constants $s,\mathsf D,c_\Ll,C_\Ll$ independent of $\Sigma_0$, total scattering rates $c\Sigma_0\le\Sigma\le C\Sigma_0$, and kernels bounded by $C\Sigma_0^C$. Let the unknown be the absorption.

(i) \emph{Instability.} Every stability modulus for $\norm\cdot_2$ satisfies $\varpi(\tau)\ge c(\log1/\tau)^{-1/\gamma_s}$ for $Ce^{-c\Sigma_0\dmax}\le\tau\le\tau_0$. If moreover the medium constants satisfy $G,G_0\le C\Sigma_0^C$ for $p\in\{1,\infty\}$, every stability modulus for $\opn\cdot$ satisfies the same bound for $Ce^{-c\Sigma_0\dmax}\le\tau\le\Sigma_0^{-C}$.

(ii) \emph{Stability.} $\norm{\sigma_{a,1}-\sigma_{a,2}}_\infty\le C\tau^{\alpha_X/2}$ whenever $\tau=\opn{\A_1-\A_2}\le e^{-C\Sigma_0R}$.

(iii) \emph{H\"older constants.} Under the assumption of (i) for $\opn\cdot$, the H\"older constants for $\opn\cdot$ satisfy $\log\Hol_\alpha\ge c\alpha\Sigma_0\dmax-C\log\Sigma_0$ for $\alpha\in(0,1]$, and $\log\Hol_\alpha\le C\alpha\Sigma_0R+C$ for $\alpha\in(0,\alpha_X]$.
\end{theorem}

The transition between power-law stability and logarithmic instability thus occurs at a level of measurement error $\tau_{\rm tr}$ with $\log(1/\tau_{\rm tr})\simeq\Sigma_0$. For Henyey--Greenstein kernels, $\Sigma_0=\mathsf D/(1-\mathsf g)$. The restriction $\tau\le\Sigma_0^{-C}$ in (i) comes from the smoothing constant of these kernels, which grows polynomially with $\Sigma_0$ (Proposition~\ref{prop:transfer}). With the absorption known and medium constants bounded uniformly over the a priori class, (i), restricted to $\tau\le\Sigma_0^{-C}$ in both norms, and the lower bound in (iii) also hold for $\sigma_s(x)$ in $\Ll_{\Sigma_0}=\sigma_s(x)\Ll^{(1)}_{\Sigma_0}$, since \eqref{eq:fact} only loses powers of $\Sigma_0$. When $\Ll^{(1)}_{\Sigma_0}$ is independent of $x$ with constant total rate, Proposition~\ref{prop:chord} also gives (ii) and the upper bound in (iii).

The next result concerns small angular diffusion, for which particles form pencil beams \cite{BL96,BP20,BP21}. Let $\Ll=\mathsf D(-\Delta_{S^{n-1}})^s$ with constant $\mathsf D\le R^{-1}$. Over a path length $t$, particles are deflected by an angle of order $(\mathsf Dt)^{1/(2s)}$, and beams spread transversally by
\[
W_t:=(\mathsf Dt^{1+2s})^{1/(2s)} .
\]
We set $W_{\mathsf D}:=W_R$, and define the resolution $W_{\rm res}:=W_{\mathsf D}(\log(R/W_{\mathsf D}))^{1/2}$ when $s=1$, and $W_{\rm res}=R(W_{\mathsf D}/R)^{2s/(1+2s)}$ when $s<1$.

\begin{theorem}[stability above the beam width]\label{thm:pbstab}
Let $\sigma_{a,j}:=\sigma_{a,0}+p_j\ge0$, $j=1,2$, with $p_j\in\Sc$ and a nonnegative background $\sigma_{a,0}$ with Lipschitz constant at most $M$. Then for every chord $\mathcal C$ of $\Omega$,
\[
\Big|\int_{\mathcal C}(\sigma_{a,1}-\sigma_{a,2})\Big|\le C\big(\opn{\A_1-\A_2}+W_{\rm res}\big),\qquad \norm{\sigma_{a,1}-\sigma_{a,2}}_\infty\le C\big(\opn{\A_1-\A_2}+W_{\rm res}\big)^{\alpha_X} .
\]
\end{theorem}

Theorem~\ref{thm:pbstab} shows that features larger than the beam width are reconstructed as in X-ray tomography, while Theorem~\ref{thm:angular} shows that finer features cannot be.

\subsection{Time-resolved measurements}\label{sec:maintime}
Errors in $\A$, $\A^\omega$ and $\A_\varphi$ are bounded by errors in $\A^{\rm td}$: in $L^2$ norms by Plancherel's identity (section~\ref{sec:proofbl}), and in $\mathcal L(L^1,L^1)$ norms for constant isotropic scattering by Proposition~\ref{prop:hierarchy}. Instability for $\A^{\rm td}$ is therefore the strongest statement. Theorem~\ref{thm:bl} is proved in section~\ref{sec:proofbl}, Theorem~\ref{thm:isobl} in section~\ref{sec:tharm}, Theorem~\ref{thm:td} in section~\ref{sec:tdunl}, and Corollary~\ref{cor:bracket} in section~\ref{sec:upper}.

The same counting applies to time-harmonic data on frequency bands and to band-limited time-resolved data, for general collision operators. Let $\norm\cdot_{2,{\rm td}}$ denote the operator norm from $L^2(\R\times\Gamma_-)$ to $L^2(\R\times\Gamma_+)$. In the settings of Theorems~\ref{thm:diff} and \ref{thm:angular}, and of Theorem~\ref{thm:peaked}(i) in $\norm\cdot_2$, the compression exponents $\beta$ are $1/(n+1)$, $\beta_s$ and $\beta_s$, the floors $\fl$ are $e^{-c\dmax/\eps}$, $0$ and $e^{-c\Sigma_0\dmax}$, and the prefactors are $C_G$, $C$ and $C$. In the diffusive scaling, the condition $\eps\omega_{\rm b}\le c_{\rm b}$ below holds for $\eps\le\eps_1(\omega_{\rm b})$. In the settings of Theorems~\ref{thm:angular} and \ref{thm:peaked}, where $\eps=1$, it restricts the band to $\omega_{\rm b}\le c_{\rm b}$.

\begin{theorem}[time-harmonic and band-limited data]\label{thm:bl}
Consider the settings of Theorems~\ref{thm:diff} and \ref{thm:angular}, and of Theorem~\ref{thm:peaked}(i) in $\norm\cdot_2$, with the corresponding $\beta$, $\fl$ and prefactors. Let $\omega_{\rm b}>0$ and assume $\eps\omega_{\rm b}\le c_{\rm b}$, where $c_{\rm b}>0$ depends only on $\Omega$. Let $\gamma'=\frac{\bar n}m\frac\beta{2+2\beta}$. Then for $\delta\le\delta_0$ there are coefficients with $\norm{p_1-p_2}_\infty=\delta$ and
\[
\sup_{|\omega|\le\omega_{\rm b}}\norm{\A^\omega[p_1]-\A^\omega[p_2]}_2+\norm{\A_\varphi[p_1]-\A_\varphi[p_2]}_{2,{\rm td}}\le C_G\,\delta\big(e^{-c\delta^{-\gamma'}}+\log(e/\delta)\fl\big)
\]
for every $\varphi$ with $\hat\varphi$ bounded and supported in $[-\omega_{\rm b},\omega_{\rm b}]$, with constants depending on $\omega_{\rm b}$ and $\sup|\hat\varphi|$. The consequences for $\varpi$ and $\Hol_\alpha$ stated in these theorems hold with $\gamma$ replaced by $\gamma'$.
\end{theorem}

For constant isotropic scattering, with the notation of Theorem~\ref{thm:iso}, these estimates hold in the norms $\opn\cdot$ and $\optd\cdot$ of the available stability estimates, with the explicit rate $\kappa$, a better exponent, and two derivatives in $\omega$. They also extend to unlimited bandwidth, which requires the control of temporal frequencies comparable to the collision rate and which we obtain only in this setting. Let
\[
\gamma_{\rm bl}:=\frac n{m(2n+2)},\qquad \gamma_{\rm td}:=\frac n{m(2n+4)} .
\]

\begin{theorem}[constant isotropic scattering, bands and band-limited data]\label{thm:isobl}
Let $\kappa\in(0,\sigma_s\dmax)$. For every $\omega_{\rm b}\ge0$ there is $\eps_0(\omega_{\rm b})>0$ such that, for $\eps\le\eps_0(\omega_{\rm b})$ and $\delta\le\delta_0$, there are $\tilde\sigma_{a,1},\tilde\sigma_{a,2}\in\Sc_+$ with $\norm{\tilde\sigma_{a,1}-\tilde\sigma_{a,2}}_\infty=\delta$ and
\[
\max_{k\le2}\ \sup_{|\omega|\le\omega_{\rm b}}\ \big\|\partial_\omega^k\big(\A^\omega[\tilde\sigma_{a,1}]-\A^\omega[\tilde\sigma_{a,2}]\big)\big\|_*+\optd{\A_\varphi[\tilde\sigma_{a,1}]-\A_\varphi[\tilde\sigma_{a,2}]}\le C\eps\delta\big(e^{-c\delta^{-\gamma_{\rm bl}}}+e^{-\kappa/\eps}\big),
\]
for every $\varphi$ with $\operatorname{supp}\hat\varphi\subset[-\omega_{\rm b},\omega_{\rm b}]$.

The constants depend on $\kappa$, $\omega_{\rm b}$ and $\varphi$.
\end{theorem}

Data with unlimited bandwidth require control of the high temporal frequencies of interior solutions, which section~\ref{sec:compression} does not provide. We obtain it for constant isotropic scattering, where interior densities are Gevrey of order two in time (Theorem~\ref{thm:st}).

\begin{theorem}[time-dependent data with unlimited bandwidth]\label{thm:td}
There is $\varsigma_n\in(0,1)$, depending only on $n$, such that for every $\kappa<\varsigma_n\sigma_s\dmax$ the following holds.

(i) \emph{Exponentially small perturbations.} For $\eps\le\eps_0$ there are $\tilde\sigma_{a,1}\ne\tilde\sigma_{a,2}\in\Sc_+$ with $\norm{\tilde\sigma_{a,1}-\tilde\sigma_{a,2}}_\infty=e^{-\kappa/\eps}$ and $\optd{\A^{\rm td}[\tilde\sigma_{a,1}]-\A^{\rm td}[\tilde\sigma_{a,2}]}\le C\eps e^{-2\kappa/\eps}$.

(ii) \emph{Logarithmic regime.} For $\delta\in[C'\eps^{1/\gamma_{\rm td}},\delta_0]$ there are pairs with $\norm{\tilde\sigma_{a,1}-\tilde\sigma_{a,2}}_\infty=\delta$ and $\optd{\A^{\rm td}[\tilde\sigma_{a,1}]-\A^{\rm td}[\tilde\sigma_{a,2}]}\le C\eps\delta(e^{-c\delta^{-\gamma_{\rm td}}}+e^{-\kappa/\eps})$.

Thus every stability modulus for $\A^{\rm td}$ satisfies $\varpi(\tau)\ge c(\log1/\tau)^{-1/\gamma_{\rm td}}$ for $e^{-C''/\eps}\le\tau\le\tau_0$.
\end{theorem}

With the ballistic upper bounds of section~\ref{sec:const}, they constrain the H\"older constants.

\begin{corollary}[H\"older constants]\label{cor:bracket}
Let $\A_\star$ be $\A$, $\A^\omega$ with $\omega\in\R$, $\A_\varphi$ with $\operatorname{supp}\hat\varphi\subset[-\omega_{\rm b},\omega_{\rm b}]$ and $\hat\varphi(0)\ne0$, or $\A^{\rm td}$, and let $\Hol_\alpha(\A_\star)$ be the corresponding optimal H\"older constants on $\Sc_+$. There are $\kappa_\star>0$ and $C$ such that, for $\eps\le\eps_0$, the lower bound below holds for $\alpha\in(0,1]$ and the upper bound for $\alpha\in(0,\alpha_X]$:
\[
\frac{\alpha\kappa_\star}\eps-C\log\frac1\eps\le\log\Hol_\alpha(\A_\star)\le\frac{\alpha\sigma_sR}\eps+C\log\frac1\eps .
\]

One may take any $\kappa_\star<\sigma_s\dmax$ for the first three measurements (with $|\omega|\le\omega_{\rm b}$ and $\eps\le\eps_0(\omega_{\rm b})$ for $\A^\omega$ and $\A_\varphi$), and some $\kappa_\star>0$ independent of $\eps$ for $\A^{\rm td}$.
\end{corollary}

\begin{remark}[time resolution]\label{rem:timeres}
Time resolution does not remove the instability: band-limited measurements behave as stationary ones. With unlimited bandwidth, temporal frequencies of the order of the collision rate $\sigma_s/\eps^2$ require the complex tube of Lemma~\ref{lem:st-symbol}(ii), whose width limits the rate to $\varsigma_n\sigma_s\dmax$, and the bandwidth needed at a given accuracy grows like $\delta^{-2\gamma_{\rm td}}$, which reduces the exponent to $\gamma_{\rm td}$.
\end{remark}

\subsection{Isotropic sources and angularly averaged measurements}\label{sec:mainav}
In optical tomography, sources are often isotropic and detectors average over directions. For the scattering coefficient, such measurements are logarithmically unstable at every fixed optical thickness, including in optically thin media, where the albedo operator determines the scattering coefficient stably in dimension $n\ge3$ \cite{CS99,BJ08}. We consider
\[
Tu=v\cdot\nabla u+\sigma_tu-\sigma_s(x)\avg u ,
\]
with a known constant total attenuation $\sigma_t>0$ and an unknown scattering coefficient $\sigma_s=\sigma_{s,0}+p$, where $\sigma_{s,0}\in[0,\sigma_t)$ is constant and $p\in\Sc_+$. The absorption $\sigma_t-\sigma_s$ is nonnegative for $\delta\le\delta_0<\sigma_t-\sigma_{s,0}$. Let $\mathcal Ef(x,v)=f(x)$ be the isotropic extension of $f\in L^1(\partial\Omega)$, let $\mathcal Mu(x)=\int_{\nu\cdot v>0}(\nu\cdot v)u(x,v)\dd v$ be the outgoing current, and let $\A_{\rm av}[\sigma_s]=\mathcal M\A[\sigma_s]\mathcal E$, an operator on $L^1(\partial\Omega)$. The result is proved in section~\ref{sec:av}.

\begin{theorem}[averaged measurements]\label{thm:av}
For every $\gamma<n/(m(2n+1))$ there is $\delta_0>0$ such that, for $\delta\le\delta_0$, there are scattering coefficients $\sigma_{s,1},\sigma_{s,2}$ as above with $\norm{\sigma_{s,1}-\sigma_{s,2}}_\infty=\delta$ and
\[
\norm{\A_{\rm av}[\sigma_{s,1}]-\A_{\rm av}[\sigma_{s,2}]}_{L^1(\partial\Omega)\to L^1(\partial\Omega)}\le C\delta e^{-c\delta^{-\gamma}} .
\]
Consequently every stability modulus satisfies $\varpi(\tau)\ge c(\log1/\tau)^{-1/\gamma}$ for $\tau\le\tau_0$, and $\Hol_\alpha=\infty$ for every $\alpha\in(0,1]$. For time-harmonic averaged measurements $\A^\omega_{\rm av}=\mathcal M\A^\omega\mathcal E$ on a band $|\omega|\le\omega_{\rm b}$, the same holds for $\sup_{|\omega|\le\omega_{\rm b}}\norm{\Delta\A^\omega_{\rm av}}$, with $n/(m(2n+1))$ replaced by $n/(m(2n+2))$. The constants depend on $n,m,M,\Omega,K,\sigma_t,\sigma_{s,0}$, $\gamma$, and $\omega_{\rm b}$.
\end{theorem}

\begin{remark}[averaged measurements]\label{rem:av}
There is no floor, for any optical thickness, because averaging in the sources and the detectors removes the ballistic and singly scattered singularities that carry the information on $\sigma_s$: for isotropic sources, the angular averages of interior solutions are Gevrey regular (Proposition~\ref{prop:avgevrey}). Theorem~\ref{thm:av} concerns the scattering coefficient at known total attenuation. The reconstruction of \cite{BLM08} recovers its low frequencies, under smallness of the coefficients, with an error amplified exponentially in the frequency cutoff. Theorem~\ref{thm:av} shows that this logarithmic behavior cannot be improved, also for bounded modulation frequencies, while the stability of the low frequencies improves for large modulation frequencies \cite{BM12}. For the absorption, the uncollided part of $\A_{\rm av}$ still carries a weighted X-ray transform, which is why we only consider the scattering coefficient.
\end{remark}

\subsection{Gauge classes and nonlinear problems}\label{sec:mainext}
The results of this subsection are proved in section~\ref{sec:proofs}. The instability results extend to velocity-dependent coefficients, for which only gauge equivalence classes are determined \cite{ST09}. A gauge transformation is given by $\phi>0$ with $\phi=1$ on $\partial \Omega$, and acts by $\phi\cdot(\sigma_a,k)=(\sigma_a-v\cdot\nabla\log\phi,\ \phi(v)k(v',v)\phi(v')^{-1})$. It leaves $\A$ invariant. Let $\delta_{\mathcal G}(p_1,p_2):=\inf_\phi\norm{\sigma_{a,1}-(\phi\cdot p_2)_{\sigma_a}}_\infty$, where $(\cdot)_{\sigma_a}$ denotes the absorption component. In the diffusive scaling, $\delta_{\mathcal G}$ is computed on $\sa$.

\begin{theorem}[gauge classes]\label{thm:gauge}
Theorems~\ref{thm:diff}, \ref{thm:general} and \ref{thm:angular}, and Theorem~\ref{thm:peaked}(i), hold for any class of possibly velocity-dependent coefficients containing the perturbations considered there, with the unknown absorption, $\norm{p_1-p_2}_\infty$ replaced by $\delta_{\mathcal G}(p_1,p_2)\ge c\delta$, and $n$ replaced by $n-1$ in the numerators of the exponents $\gamma$, $\gamma_s$ and $n/(3m)$.
\end{theorem}

Nonlinear kinetic models arise for instance in two-photon absorption, where the absorption depends on the local intensity: the term $\sigma_a u$ in \eqref{eq:kin} is replaced by $(\sigma_a+\sigma_b\avg u)u$, and $\sigma_b$ is the unknown \cite{RZ21,SZ22}. Uniqueness of $\sigma_b$ from the albedo operator restricted to small incoming data is shown in \cite{SZ22}, under a smallness condition on the scattering kernel. The instability of such problems is inherited from the lowest-order dependence on the unknown. For boundary maps $\A^{\rm nl}$, $\A'^{\rm nl}$ defined for $\norm g\le r_{\rm nl}$ and $r\le r_{\rm nl}$, let $\norm{\A^{\rm nl}-\A'^{\rm nl}}_r=\sup_{\norm g\le r}\norm{\A^{\rm nl}(g)-\A'^{\rm nl}(g)}$.

\begin{theorem}[nonlinear problems]\label{thm:nonlinear}
Let $\A^{\rm nl}_p(g)=\sum_{k\ge1}\A^{(k)}_p[g^{\otimes k}]$ for $\norm g\le r_{\rm nl}$ be an analytic boundary map, with $\norm{\A^{(k)}_p}\le Cr_{\rm nl}^{-k}$ and $\norm{\A^{(k)}_p-\A^{(k)}_{p'}}\le Cr_{\rm nl}^{-k}\norm{p-p'}_\infty$, and with $\A^{(k)}_p$ independent of $p$ for $k<j_0$. Assume that $\A^{(j_0)}_p-\A^{(j_0)}_{p'}$ factors through $j_0$ copies of a linear interior trace $P$ and one copy of $Q$, with a bounded multilinear middle form that is Lipschitz in $p$. Assume also that $P,Q$ satisfy the compression estimate \eqref{eq:widths} below with exponent $\beta$ and floor $\fl$. Then for $r\le r_{\rm nl}/2$ there are coefficients with $\norm{p_1-p_2}_\infty=\delta$ and
\[
r^{-j_0}\norm{\A^{\rm nl}_{p_1}-\A^{\rm nl}_{p_2}}_r\le C\delta\big(e^{-c\delta^{-\gamma_{j_0}}}+\fl+r/r_{\rm nl}\big),\qquad \gamma_{j_0}=\frac{\bar n}m\frac\beta{j_0+1+\beta} .
\]
\end{theorem}

For two-photon absorption with constant isotropic scattering in the diffusive scaling, with nonlinear absorption $\eps\sigma_b\avg uu$, the smallness radius $r_{\rm nl}$ can be chosen independently of $\eps$, and the reconstruction of $\sigma_b$ corresponds to $j_0=2$. Theorem~\ref{thm:nonlinear} then shows that this reconstruction is at best logarithmically stable, uniformly in $\eps$ (Corollary~\ref{cor:twophoton} in section~\ref{sec:const}).

\subsection{Summary and sharpness}\label{sec:sharp}
Table~\ref{tab:summary} summarizes the main results, grouped as in sections~\ref{sec:mainstat}--\ref{sec:mainav}. The exponents $\gamma$ in $\delta$ follow from the counting argument, and we do not claim that they are optimal. The floors and the transition levels are sharp in the order of the relevant physical scale wherever the last column lists a matching stability estimate: in the diffusive regime (Remark~\ref{rem:diff}), for constant isotropic scattering (Corollary~\ref{cor:bracket}) and for highly forward-peaked scattering (Theorem~\ref{thm:peaked}). In the other settings, rough media and angular diffusions, the instability estimates bound what any stability estimate can achieve.

\begin{table}[ht]
\centering\footnotesize
\begin{tabular*}{\textwidth}{@{\extracolsep{\fill}}>{\raggedright\arraybackslash}p{0.18\textwidth}llll@{}}
\toprule
Setting & Norm & Exponent & Floor & Matching stability\\
\midrule
Diffusive, (C2) & $\norm\cdot_2$; $\opn\cdot$ under (C1) & $\bar n/(m(2n+3))$ & $e^{-c\dmax/\eps}$ & H\"older, constant $e^{C/\eps}$ \cite{LLU19}\\
Constant isotropic & $\opn\cdot$ & $\gamma_{\rm st}$ & $e^{-\kappa/\eps}$ & H\"older, constant $e^{\sigma_sR/\eps}$\\
General media, (C1) & $\opn\cdot$ & $n/(3m)$ & $e^{-c\dmax/\ell}$ & ballistic, not matched\\
Angular diffusion & $\norm\cdot_2$; $\opn\cdot$ for $\mathsf D(-\Delta)$ & $\gamma_s$ & none & none\\
Forward-peaked & $\norm\cdot_2$, $\opn\cdot$ & $\gamma_s$ & $e^{-c\Sigma_0\dmax}$ & H\"older for $\tau\le e^{-C\Sigma_0R}$\\
\midrule
Bands, band-limited & $\norm\cdot_2$, $\norm\cdot_{2,{\rm td}}$ & $\gamma'$ & as stationary & as stationary\\
Isotropic, $\A^\omega$, $\A^{\rm td}$ & $\opn\cdot$, $\optd\cdot$ & $\gamma_{\rm bl}$, $\gamma_{\rm td}$ & $e^{-\kappa/\eps}$ & H\"older, constant $e^{\sigma_sR/\eps}$\\
\midrule
Averaged data & $\mathcal L(L^1(\partial\Omega))$ & any $\gamma<n/(m(2n+1))$ & none & none\\
\bottomrule
\end{tabular*}
\caption{Main results. Angular diffusion refers to (C3) with $\Sigma_0=\infty$ and averaged data to the scattering coefficient. The exponent is the instability exponent $\gamma$ of $\delta$, with $\gamma'$ as in Theorem~\ref{thm:bl}.}
\label{tab:summary}
\end{table}

\section{Factorization and instability mechanism}\label{sec:mechanism}

\subsection{Factorization of the measurements}
Let $u_g$ and $w_h$ denote the solutions of \eqref{eq:kin} and of its adjoint for the background operator $T$, with boundary data $g$ on $\Gamma_-$ and $h$ on $\Gamma_+$. We define the interior traces $Pg=u_g|_{K\times V}$ and $Qh=w_h|_{K\times V}$, which do not depend on the unknown coefficients, and their non-equilibrium parts $P^\perp:=\Pi^\perp P$ and $Q^\perp:=\Pi^\perp Q$. We write $\pairK uw=\int_{K\times V}uw$. For a perturbation $B$ supported in $K$ we write $T_B:=T+B$, $\A_B$ for the corresponding albedo operator, and $B^\top$ for the transpose of $B$ with respect to $\pairK\cdot\cdot$. Functions on $K\times V$ are extended by zero to $\Omega\times V$, and functions on $\Omega\times V$ are restricted to $K\times V$ when paired by $\pairK\cdot\cdot$.

\begin{proposition}\label{prop:fact}
Let $B$ be bounded on $L^p(K\times V)$ and on its dual, and let $G_B$ bound the norms of $T_B^{-1}$ on $L^p$ and of $(T_B^*)^{-1}$ on $L^{p'}$ with vanishing boundary data. Then
\begin{equation}\label{eq:fact}
\int_{\Gamma_+}((\A_B-\A)g)h\dd\xi=\pairK{Pg}{\Nn_BQh},\qquad \Nn_B=-B^\top+B^\top(T_B^*)^{-1}B^\top ,
\end{equation}
i.e., $\A_B-\A=Q^\top\Nn_B^\top P$. The traces $P$ and $Q$ carry all the dependence on the background, and only their compression is needed.
Moreover $\norm{\Nn_B}\le\norm B(1+G_B\norm B)$ and, with $S_j:=(T^*_{B_j})^{-1}$,
\begin{equation}\label{eq:Nlip}
\Nn_{B_1}-\Nn_{B_2}=-(I-B_1^\top S_1)(B_1-B_2)^\top(I-S_2B_2^\top),\quad \norm{\Nn_{B_1}-\Nn_{B_2}}\le\prod_{j=1,2}(1+G_{B_j}\norm{B_j})\,\norm{B_1-B_2}.
\end{equation}
If $2G\norm{B_j}\le1$, then $G_{B_j}\le2G$, so that $\norm{\Nn_{B_j}}\le2\norm{B_j}$, and the Lipschitz constant in \eqref{eq:Nlip} is at most $4$ when this holds for $j=1,2$.
If instead $B$ annihilates functions independent of $v$, has range orthogonal to them in $L^2(V)$, satisfies $|\ipV{B\varphi}\psi|\le\Lambda_B\norm{\Pi^\perp\varphi}_{H_\Ll}\norm{\Pi^\perp\psi}_{H_\Ll}$, and $\Ll+B$ satisfies (C2) with constant $\lambda$, then
\begin{equation}\label{eq:factperp}
\int_{\Gamma_+}((\A_B-\A)g)h\dd\xi=-\pairK{BP^\perp g}{Q^\perp h}+\pairK{\Pi^\perp T_B^{-1}BP^\perp g}{B^\top Q^\perp h} .
\end{equation}
The right-hand side of \eqref{eq:factperp} is a bilinear form on $L^2(K;H_\Ll)$ of norm at most $\Lambda_B(1+\Lambda_B/\lambda)$, and the difference of these forms for $B_1$ and $B_2$ is bounded by $C(1+\Lambda_B/\lambda)^2\Lambda_{B_1-B_2}$, with $\Lambda_B=\max\{\Lambda_{B_1},\Lambda_{B_2}\}$.
\end{proposition}

\begin{proof}
Let $u_B$ solve $T_Bu_B=0$ with $u_B=g$ on $\Gamma_-$. Green's identity \eqref{eq:green} for $T$, applied to $(u_B,w_h)$ and to $(u_g,w_h)$, gives $\int_{\Gamma_+}((\A_B-\A)g)h\dd\xi=-\pairK{Bu_B}{w_h}$, since $Tu_B=-Bu_B$. Since $u_B=u_g-T_B^{-1}Bu_g$, this equals $-\pairK{Bu_g}{w_h}+\pairK{BT_B^{-1}Bu_g}{w_h}$. Green's identity for $T_B$ with vanishing boundary data gives $\pairK{BT_B^{-1}Bu_g}{w_h}=\pairK{Bu_g}{(T_B^*)^{-1}B^\top w_h}$, which yields \eqref{eq:fact}, as in \cite{KRS21}. The identity \eqref{eq:Nlip} is verified by expanding its right-hand side and using the resolvent identity $S_1-S_2=S_1(B_2-B_1)^\top S_2$. The bounds follow from $\norm{S_j}\le G_{B_j}$ and $\norm{I-B_j^\top S_j}\le1+G_{B_j}\norm{B_j}$. When $2G\norm B\le1$, the Neumann series for $T_B^{-1}=T^{-1}(I+BT^{-1})^{-1}$ gives $G_B\le2G$.

When $B$ annihilates functions independent of $v$ and has range orthogonal to them, $\pairK{Bu}w=\pairK{B\Pi^\perp u}{\Pi^\perp w}$, so that only the non-equilibrium parts of $u_g$, $w_h$ and $T_B^{-1}Bu_g$ contribute. This gives \eqref{eq:factperp}. Let $z=T_B^{-1}f$ with vanishing incoming data and $\avg f=0$. The energy identity in \eqref{eq:green}, written for $T_B$, and (C2) give
\[
\lambda\norm{\Pi^\perp z}_{L^2(\Omega;H_\Ll)}^2\le\int zT_Bz=\int\Pi^\perp z\,f,
\]
since the boundary term $\frac12\int_{\Gamma_+}z^2\dd\xi$ is nonnegative. Hence $\norm{\Pi^\perp z}_{L^2(\Omega;H_\Ll)}\le\lambda^{-1}\norm f_{L^2(\Omega;H_\Ll^*)}$. With $f=BP^\perp g$, for which $\norm f_{L^2(K;H_\Ll^*)}\le\Lambda_B\norm{P^\perp g}_{L^2(K;H_\Ll)}$, this yields the bound. For the difference, $T_{B_1}^{-1}B_1-T_{B_2}^{-1}B_2=T_{B_1}^{-1}(B_1-B_2)(I-\Pi^\perp T_{B_2}^{-1}B_2)$, since $B_1-B_2$ also annihilates functions independent of $v$, and the same estimate applies.
\end{proof}

In the diffusive scaling, $B=\eps b$ for the absorption, so that $\norm{\Nn_B}=O(\eps\delta)$ when $G\lesssim\eps^{-1}$. For the scattering coefficient, $B=\eps^{-1}b\Ll_1$, so that $\Lambda_B$ and $\lambda$ are of order $\eps^{-1}\delta$ and $\eps^{-1}$, and the bilinear form in \eqref{eq:factperp} is of order $\eps^{-1}\delta$. This large factor is compensated by the smallness of the non-equilibrium traces, which are of order $\eps G_0$ (Lemma~\ref{lem:cacc} below).

\subsection{Compression implies instability}\label{sec:compimpl}
For a bounded operator $A$ between Banach spaces, we denote by $a_N(A)$ its $N$-th approximation number, i.e., the distance in operator norm from $A$ to the operators of rank less than $N$ \cite{Pie87}. By a compression estimate we mean an upper bound on approximation numbers, such as \eqref{eq:widths} below, with exponent $\beta$ and floor $\fl$. The results of this subsection are variants of \cite[Thm.~5.14]{KRS21} and \cite[Thm.~4.4]{DFRV26}, which build on \cite{Man01}, and their proofs follow these works. We include them because we need floors that do not decay with the rank, operator norms between Banach spaces such as $\mathcal L(L^1,L^1)$, and prefactors linear in the size of the perturbation, with constants tracked in small parameters such as $\eps$.

\begin{lemma}\label{lem:capacity}
Let $\delta\le\delta_1$. (i) There is a family $\Sc_\delta$ of nonnegative functions of $x$ supported in $K_*$, belonging to the a priori class, with $\norm p_\infty\le\delta$, with $\norm{p-p'}_\infty=\delta$ and $\norm{p-p'}_{L^2}\ge c\delta$ for $p\ne p'$, and with $\log|\Sc_\delta|\ge c\delta^{-n/m}$. (ii) There is a family of kernel perturbations supported in $K_*\times V\times V$, with vanishing marginals and the same properties except nonnegativity, with $\log|\Sc_\delta|\ge c\delta^{-(3n-2)/m}$. (iii) There is a family of nonnegative functions of $x$ supported in $K_*$, with $\log|\Sc_\delta|\ge c\delta^{-(n-1)/m}$, such that every pair $p\ne p'$ admits a chord $\mathcal C$ with $|\int_{\mathcal C}(p-p')|\ge c\delta$.
\end{lemma}

\begin{proof}
For (i), take $N\simeq\varrho^{-n}$ disjoint bumps $\delta\varphi((x-x_j)/\varrho)$ in $K_*$ with $\varrho\simeq(\delta/M)^{1/m}$ and $0\le\varphi\le\varphi(0)=1$, and their sums with coefficients in a set $W\subset\{0,1\}^N$ of cardinality at least $2^{N/8}$ whose elements differ in at least $N/8$ entries. Such a set exists by the Varshamov--Gilbert bound \cite[Lemma~2.9]{Tsy09}. See also \cite{KT59,Man01} for such packings. Two distinct sums then differ in at least $N/8$ bumps, so that their $L^2$ distance is at least $c\delta(N\varrho^n)^{1/2}\ge c\delta$. For (ii), replace the bumps by $\delta\varphi((x-x_j)/\varrho)\psi_j(v')\psi'_j(v)$, where $\psi_j,\psi'_j$ are bumps of width $\varrho$ on $V$ with vanishing mean, so that both marginals vanish. For (iii), use bumps $\delta\varphi(((x_1,x_3,\dots,x_n)-y_j)/\varrho)\chi(x_2)$ elongated in the direction $\mathsf e_2$, centred on an $(n-1)$-dimensional grid. The chord parallel to $\mathsf e_2$ through $y_j$ then meets only the $j$-th bump.
\end{proof}

The following theorem turns compression of the interior traces into instability.

\begin{theorem}\label{thm:abstract}
Let the measurements be given by \eqref{eq:fact} or \eqref{eq:factperp}, with a middle form that vanishes for the background coefficient and is Lipschitz in the unknown with constant at most $C_\Nn$. Assume that $P$ and $Q$, as operators into Banach spaces on which the middle form is bounded, satisfy, for some $\fl\le1$,
\begin{equation}\label{eq:widths}
a_N(P)+a_N(Q)\le C_P\big(e^{-cN^\beta}+\fl\big) .
\end{equation}
Then for $\delta\le\delta_0$ there are $p_1\ne p_2$ in $\Sc_\delta$ with
\[
\norm{\A[p_1]-\A[p_2]}\le CC_\Nn C_P^2\,\delta\big(e^{-c'\delta^{-\gamma}}+\fl\big),\qquad \gamma=\frac{\bar n}m\,\frac\beta{2+\beta},
\]
in $\mathcal L(L^p(\Gamma_-,\dd\xi),L^p(\Gamma_+,\dd\xi))$ when $P$ is defined on $L^p(\Gamma_-,\dd\xi)$ and $Q$ on $L^{p'}(\Gamma_+,\dd\xi)$, $1/p+1/p'=1$. Consequently every stability modulus satisfies $\varpi(\tau)\ge c(\log(C_\Nn C_P^2/\tau))^{-1/\gamma}$ for $CC_\Nn C_P^2\fl\le\tau\le C_\Nn C_P^2\tau_0$, and, for $\alpha\in(0,1]$,
\begin{equation}\label{eq:holder}
\Hol_\alpha\ge c\,\delta_\eta^{1-\alpha}\big(C_\Nn C_P^2\fl\big)^{-\alpha},\qquad \delta_\eta=\min\big\{\delta_0,(c'/\log(1/\fl))^{1/\gamma}\big\}.
\end{equation}
\end{theorem}

The exponent results from a balance: up to the error $e^{-cN^\beta}$, the measurements are determined by $N^2$ coefficients, each of which requires about $N^\beta$ binary digits, and $N^{2+\beta}$ must be smaller than the capacity $\delta^{-\bar n/m}$ of the packing. The same count gives the exponents $\frac{\bar n}m\frac\beta{2+2\beta}$ for frequency bands, with $N^\beta$ interpolation nodes, and $\frac{\bar n}m\frac\beta{j_0+1+\beta}$ for $(j_0+1)$-linear forms.

\begin{proof}
Let $P_N$ and $Q_N$ have rank less than $N$, with $\norm{P-P_N}\le2a_N(P)$ and $\norm{Q-Q_N}\le2a_N(Q)$. By \eqref{eq:widths} with $N=1$, the operators $P$, $Q$, $P_N$ and $Q_N$ are bounded by $6C_P$. Choose bases $(\mathsf b_i)$ and $(\mathsf b^*_j)$ of the ranges of $P_N$ and $Q_N$, with $\norm{\mathsf b_i}=\norm{\mathsf b^*_j}=1$, whose coefficient functionals $\mathsf c_i$ and $\mathsf c^*_j$ have norm at most one: orthonormal bases in Hilbert spaces, and Auerbach bases in general \cite{LT77}. Then $P_Ng=\sum_i\mathsf c_i(P_Ng)\mathsf b_i$ and $Q_Nh=\sum_j\mathsf c^*_j(Q_Nh)\mathsf b^*_j$, so that
\[
\int_{\Gamma_+}((\A[p]-\A)g)h\dd\xi=\sum_{i,j\le N}\mathsf c_i(P_Ng)\,\mathsf c^*_j(Q_Nh)\,\mathsf n_{ij}(p)+\mathrm{Er}_N(p)(g,h),
\]
where $\mathsf n_{ij}(p)$ is the middle form evaluated at $(\mathsf b_i,\mathsf b^*_j)$, so that $|\mathsf n_{ij}(p)|\le C_\Nn\delta$ since $\norm p_\infty\le\delta$, and where the defect $\mathrm{Er}_N(p)$, obtained by replacing $P_N,Q_N$ by $P,Q$, satisfies $\norm{\mathrm{Er}_N(p)}\le CC_\Nn C_P^2\delta(e^{-cN^\beta}+\fl)$.

Cover the cube $[-C_\Nn\delta,C_\Nn\delta]^{N^2}$ containing the matrices $(\mathsf n_{ij}(p))$ by cells of side $C_\Nn\delta e^{-cN^\beta}/N^2$. When $N^\beta\ge\log N$, their number is at most $\exp(CN^{2+\beta})$, which is smaller than $|\Sc_\delta|$ for $N^{2+\beta}=c'\delta^{-\bar n/m}$ with $c'$ small. This choice gives $N^\beta\ge\log N$ for $\delta\le\delta_0$. Two elements $p_1\ne p_2$ of $\Sc_\delta$ then have coefficient matrices in the same cell. Since $|\mathsf c_i(P_Ng)\mathsf c^*_j(Q_Nh)|\le36C_P^2\norm g\norm h$, their measurements differ by at most $CC_\Nn C_P^2\delta(e^{-cN^\beta}+\fl)$, which is the claimed bound since $N^\beta=c''\delta^{-\gamma}$.

For the bound on $\varpi$, choose $\delta$ such that $CC_\Nn C_P^2\delta e^{-c'\delta^{-\gamma}}=\tau/2$. The pair has data difference at most $\tau$ and distance $\delta\ge c(\log(C_\Nn C_P^2/\tau))^{-1/\gamma}$. For \eqref{eq:holder}, take $\delta=\delta_\eta$, for which $e^{-c'\delta^{-\gamma}}\le\fl$. The pair satisfies $\delta\le\Hol_\alpha(2CC_\Nn C_P^2\delta\fl)^\alpha$.
\end{proof}

When the measurements are weaker than the albedo operator, the floor itself can be compressed. In \cite[Thm.~4.4]{DFRV26}, such a floor, given by the error of the diffusion approximation, decays polynomially in the rank. Let $\mathcal E:X\to L^2(\Gamma_-,\dd\xi)$ and $\mathcal M:L^2(\Gamma_+,\dd\xi)\to Y$ be bounded operators between Hilbert spaces, and consider the derived measurements $\mathcal M\A[p]\mathcal E$. The exponent $s_E$ below measures the smoothing of $\mathcal E$ and $\mathcal M$: for isotropic sources in $H^{s}(\partial\Omega)$ and outgoing currents measured in $H^{-s}(\partial\Omega)$, $s_E=s/(n-1)$, by the approximation numbers of Sobolev embeddings on the $(n-1)$-dimensional boundary \cite{ET96}. The value $s_E=0$ corresponds to no smoothing, and finitely many sources and detectors to $s_E=\infty$.

\begin{corollary}[measurements with smoothing]\label{cor:smoothing}
Under the assumptions of Theorem~\ref{thm:abstract}, with $P,Q$ considered as operators into Hilbert spaces, assume moreover that $a_N(\mathcal E)+a_N(\mathcal M^*)\le C_EN^{-s_E}$ for some $s_E>0$, and that $\fl\le e^{-1}$. Then for $\delta\le\delta_0$ there are $p_1\ne p_2$ in $\Sc_\delta$ with
\[
\norm{\mathcal M(\A[p_1]-\A[p_2])\mathcal E}_{X\to Y}\le CC_\Nn C_P^2C_E^2\,\delta\Big(e^{-c'\delta^{-\gamma}}+\fl\big(\delta^{\bar n/m}\mathsf L_\delta\big)^{s_E/2}\Big),\qquad \mathsf L_\delta=\log\frac e{\fl\delta}.
\]
Consequently, with $\delta_\eta$ as in \eqref{eq:holder} and $\mathsf L_\tau=\log(e/(\fl\tau))$, every stability modulus satisfies $\varpi(\tau)\ge c\min\big\{\delta_\eta,\big(\tau/(\fl\mathsf L_\tau^{s_E/2})\big)^{2m/(2m+s_E\bar n)}\big\}$ for $\tau\le c\,\fl$.
\end{corollary}

\begin{proof}
The measurements are $\pairK{P\mathcal Ef}{\Nn\,Q\mathcal M^*h}$, and approximation numbers are multiplicative \cite{Pie87}, so that
\[
a_{2N-1}(P\mathcal E)\le a_N(P)a_N(\mathcal E)\le CC_PC_E(e^{-cN^\beta}+\fl N^{-s_E}),
\]
and similarly for $Q\mathcal M^*$. We may assume that $\log(1/\fl)\le\delta^{-\gamma}$: otherwise $\fl\le e^{-\delta^{-\gamma}}$, and the bound follows from Theorem~\ref{thm:abstract} and $\norm{\mathcal E}+\norm{\mathcal M}\le2C_E$. We repeat the proof of Theorem~\ref{thm:abstract} with cells of side $C_\Nn\delta(e^{-cN^\beta}+\fl N^{-s_E})/N^2$ and $N=c(\delta^{-\bar n/m}/\mathsf L_\delta)^{1/2}$. The logarithm of the number of cells is at most $CN^2\mathsf L_\delta<c\delta^{-\bar n/m}$, and $N^\beta\ge c\delta^{-\gamma}$ since $\mathsf L_\delta\le C\delta^{-\gamma}$, which gives the bound. For $\varpi$, when $\delta\le c\delta_\eta$ with $c$ small, $e^{-c'\delta^{-\gamma}}\le\fl\,\delta^{C}$, so that the second term dominates. Inverting it, with $\mathsf L_\delta\le C\mathsf L_\tau$ since $\tau\le C\delta$, gives the bound, and larger values of $\tau$ follow by monotonicity.
\end{proof}

With Theorem~\ref{thm:abstract} for $\tau\ge C\fl$, the corollary gives $\varpi(\tau)\ge c\min\{(\log1/\tau)^{-1/\gamma},(\tau/\fl)^{\alpha_E}\}$ for $\tau\le\tau_0$, up to logarithmic factors, with $\alpha_E=2m/(2m+s_E\bar n)$. Below the floor, the instability is therefore of power type: no H\"older estimate with exponent larger than $\alpha_E$ holds for smoothed measurements, whereas for integral collision operators the albedo operator itself is H\"older stable below the floor through its ballistic part (Proposition~\ref{prop:chord}).

\section{Compression of interior traces}\label{sec:compression}

All compression results follow from one iteration lemma and from a one-step estimate, which we derive in three ways according to the structure of the collision operator. For an open set $U\subset \Omega$, let
\[
S_U:=\{u\in L^2(U\times V):\ Tu=0\ \text{in }U,\ \Pi^\perp u\in L^2_{\rm loc}(U;H_\Ll)\},
\]
where $H_\Ll$ is the space of Definition~\ref{def:classes}. Then $S_U$ is a closed subspace of $L^2(U\times V)$: when $H_\Ll\ne L^2(V)$, Lemma~\ref{lem:cacc} below bounds the norm of $\Pi^\perp u$ in $L^2_{\rm loc}(U;H_\Ll)$ by $\norm u_{L^2(U\times V)}$. For open sets $U'\subset U$, we call $r=\operatorname{dist}(U',\partial U)$ the \emph{gap} between $U'$ and $U$, and we denote by $\Res_{U\to U'}:S_U\to S_{U'}$ the restriction map. The approximation numbers of section~\ref{sec:compimpl} are, in this section, those of operators between these Hilbert spaces.

\subsection{Iteration on nested domains}
The following lemma turns a weak estimate across each of many thin layers into exponential compression across the layer of width $d_*$ surrounding $K$, as for elliptic equations with rough coefficients \cite{BH03,KRS21}. The one-step estimate states that, at a distance $r$ inside $U$, solutions are captured up to a factor $e^{-1}$ by $N_1(r)$ degrees of freedom. Splitting the layer into $J$ sublayers of width $d_*/J$, each sublayer gains a factor $e^{-1}$ at the cost of $N_1(d_*/J)\simeq(J/d_*)^{\mathsf a}$ degrees of freedom, so that $N\simeq J^{1+\mathsf a}$ degrees of freedom yield an error $e^{-J}=e^{-cN^{1/(1+\mathsf a)}}$. Balancing the number of sublayers against their width thus gives the exponent $\beta=1/(1+\mathsf a)$. For kinetic equations, the one-step estimate only holds above a scale $r_{\min}$ of the order of the length over which collisions mix velocities: at smaller scales, particles propagate without being mixed and carry the oscillations of the boundary data. The number of sublayers is then at most $d_*/r_{\min}$, and the error saturates at the floor $e^{-d_*/r_{\min}}$, which is, up to constants in the exponent, the amplitude of the particles that cross the layer without being mixed. Since $Pg=u_g|_{K\times V}$ and $K\subset U_*$, the interior traces factor through the restriction $\Res$ of the lemma.

\begin{lemma}\label{lem:nested}
Assume that, for all $U'\subset U\subset \Omega$ with gap $r\ge r_{\min}$, one has $a_{N_1(r)}(\Res_{U\to U'})\le e^{-1}$ with $N_1(r)\le C_{\mathsf a}r^{-\mathsf a}$. Let $d_*=\frac25d_K$, $U_0:=\{\operatorname{dist}(\cdot,K)<2d_*\}$ and $U_*=\{\operatorname{dist}(\cdot,K)<d_*\}$. Then the restriction $\Res:S_{U_0}\to S_{U_*}$ satisfies
\[
a_N(\Res)\le e\exp\Big(-\big(Nd_*^{\,\mathsf a}/C_{\mathsf a}\big)^{\frac1{1+\mathsf a}}\Big)\ \text{ for }N\le N_{\max},\qquad a_N(\Res)\le e^{1-d_*/r_{\min}}\ \text{ for }N\ge N_{\max},
\]
where $N_{\max}=C_{\mathsf a}d_*^{-\mathsf a}(d_*/r_{\min})^{1+\mathsf a}$.
\end{lemma}

\begin{proof}
We concatenate restrictions on nested domains, as in the proof of \cite[Thm.~5.7]{KRS21}. For $J\ge1$, let $U_k:=\{\operatorname{dist}(\cdot,K)<d_*(2-k/J)\}$, $0\le k\le J$, so that consecutive gaps are at least $d_*/J$. Since the restriction of a solution is a solution, an approximant of $\Res_{U_{k-1}\to U_k}$ in $L^2$ may be composed with the orthogonal projection onto $S_{U_k}$ without increasing the error. Approximation numbers of compositions satisfy $a_{j+j'-1}(A_1'A_2')\le a_j(A_1')a_{j'}(A_2')$ \cite{Pie87}. Hence $a_{J(N_1-1)+1}(\Res)\le e^{-J}$ whenever $d_*/J\ge r_{\min}$, where $U_J=U_*$. Given $N\le N_{\max}$, we take for $J$ the integer part of $(Nd_*^{\mathsf a}/C_{\mathsf a})^{1/(1+\mathsf a)}$, for which $J(N_1(d_*/J)-1)+1\le JC_{\mathsf a}(J/d_*)^{\mathsf a}\le N$. If $J=0$, the bound follows from $\norm\Res\le1$. For $N\ge N_{\max}$ we take $J=\lfloor d_*/r_{\min}\rfloor$.
\end{proof}

By Propositions~\ref{prop:stepgap} and \ref{prop:stepang}, $r_{\min}$ is of the order of the mean free path $\lambda^{-1}$ for collision operators with a spectral gap, and of the inverse cutoff $\Sigma_0^{-1}$ for angular diffusions. It vanishes for non-integrable angular operators, for which there is no floor. All gaps in the proof are at most $d_*<R$.

\subsection{Operators with a spectral gap}
The non-equilibrium part of interior solutions is controlled by an energy estimate.

\begin{lemma}\label{lem:cacc}
Assume (C2), let $u\in S_U$, and let $U'\subset U$ have gap $r$. Then $u^\perp=\Pi^\perp u$ satisfies
\[
\norm{u^\perp}_{L^2(U';H_\Ll)}\le\frac6{\lambda r}\norm u_{L^2(U\times V)},\qquad \int_{U'}\ipV{\Ll_xu}u\dd x\le\frac2r\norm u^2_{L^2(U\times V)} .
\]
The second estimate also holds under (C3).
\end{lemma}

\begin{proof}
Let $\chi\in C_c^\infty(U)$ equal $1$ on $U'$, with $0\le\chi\le1$ and $|\nabla\chi|\le2/r$. We multiply $Tu=0$ by $\chi^2u$, integrate over $U\times V$, and integrate the transport term by parts in $x$, which is justified by a regularization in $x$:
\[
\int\chi^2\ipV{\Ll_xu}u\dd x+\int\chi^2\sigma_au^2=\int\chi\nabla\chi\cdot\avg{vu^2}\dd x .
\]
Write $u=\rho+u^\perp$ with $\rho=\avg u$. Since $\avg v=0$, the right-hand side equals $\int\chi\nabla\chi\cdot\avg{v(2\rho u^\perp+(u^\perp)^2)}$, which is bounded by $\frac2r\norm{\chi u^\perp}(2\norm\rho+\norm{u^\perp})\le\frac6r\norm{\chi u^\perp}\norm u$. The coercivity in (C2) bounds the left-hand side from below by $\lambda\norm{\chi u^\perp}^2_{L^2(U;H_\Ll)}$, which gives the first estimate. The right-hand side is also bounded by $\frac2r\int\chi\avg{u^2}\le\frac2r\norm u^2$, which gives the second estimate, since only $\operatorname{Re}\ipV{\Ll_xu}u\ge0$ is used.
\end{proof}

The equilibrium part $\rho=\avg u$ is controlled through the first moment of the equation. Multiplying $Tu=0$ by $v$ and averaging, and using $\avg{v\otimes v}=\frac1nI$ and $\avg{v\Ll u}=\avg{(\Ll^*v)u^\perp}$, we obtain
\begin{equation}\label{eq:moment}
\frac1n\nabla\rho=-\nabla\cdot\avg{v\otimes v\,u^\perp}-\avg{(\Ll^*v)u^\perp}-\sigma_a\avg{vu^\perp} .
\end{equation}

\begin{lemma}\label{lem:necas}
Assume (C2) and let $u\in S_U$. For every cube $\square\subset U$ of side $\varrho$, with $\rho_\square$ the average of $\rho$ over $\square$,
\[
\norm{\rho-\rho_\square}_{L^2(\square)}\le C_n\big(1+\varrho(\Lambda_v+\norm{\sigma_a}_\infty)\big)\norm{u^\perp}_{L^2(\square\times V)} .
\]
\end{lemma}

\begin{proof}
By the Ne\v{c}as inequality \cite{Nec67}, $\norm{\rho-\rho_\square}_{L^2(\square)}\le C\norm{\nabla\rho}_{H^{-1}(\square)}$, where $H^{-1}(\square)$ is the dual of $H^1_0(\square)$ normed by $\norm{\nabla\cdot}_{L^2}$, with a constant independent of $\varrho$. The first term on the right of \eqref{eq:moment} is bounded in $H^{-1}(\square)$ by $\norm{u^\perp}_{L^2}$. The other terms are bounded in $L^2(\square)$ by $(\Lambda_v+\norm{\sigma_a}_\infty)\norm{u^\perp}$, hence in $H^{-1}(\square)$ by $C\varrho$ times that quantity, by Poincar\'e's inequality in $H^1_0(\square)$.
\end{proof}

Lemmas~\ref{lem:cacc} and \ref{lem:necas} combine into the one-step estimate under (C2).

\begin{proposition}\label{prop:stepgap}
Assume (C2), and let $\Theta_\Ll:=(\Lambda_v+\norm{\sigma_a}_\infty)/\lambda$. If the gap satisfies $r\ge C/\lambda$, then $a_{N_1}(\Res_{U\to U'})\le e^{-1}$ with $N_1\le C|\Omega|(\Theta_\Ll/r)^n$.
\end{proposition}

\begin{proof}
Cover $U'$ by cubes $\square$ of side $\varrho\le r/(4\sqrt n)$ of a grid, contained in $U''=\{\operatorname{dist}(\cdot,\partial U)>r/2\}$, and set $\mathsf A_1u=\sum_\square\rho_\square\mathbf1_\square$, an operator of rank at most $C|\Omega|\varrho^{-n}$. By Lemmas~\ref{lem:cacc} and \ref{lem:necas}, applied with gap $r/2$,
\[
\norm{u-\mathsf A_1u}_{L^2(U'\times V)}\le\norm{u^\perp}_{L^2(U''\times V)}+\Big(\sum_\square\norm{\rho-\rho_\square}^2_{L^2(\square)}\Big)^{1/2}\le C\Big(\frac1{\lambda r}+\frac{\varrho\Theta_\Ll}r\Big)\norm u_{L^2(U\times V)} .
\]
Testing the coercivity in (C2) with $f=v_j$ gives $\lambda/n\le\ipV{\Ll_xv_j}{v_j}\le\Lambda_v/\sqrt n$, so that $\Theta_\Ll\ge n^{-1/2}$. With $\varrho=cr/\Theta_\Ll$, which satisfies $\varrho\le r/(4\sqrt n)$ for $c\le1/(4n)$, and $r\ge C/\lambda$, the error is at most $e^{-1}\norm u$, and $\mathsf A_1$ has rank at most $C|\Omega|(\Theta_\Ll/(cr))^n$. Composed with the orthogonal projection onto $S_{U'}$ as in the proof of Lemma~\ref{lem:nested}, it gives the bound on $a_{N_1}(\Res_{U\to U'})$.
\end{proof}

No regularity of the coefficients and no limiting operator is used. Proposition~\ref{prop:stepgap} is the kinetic analogue of the Caccioppoli-based estimates of the widths of solutions of elliptic equations with bounded measurable coefficients \cite{BL11,BH03}. In the diffusive scaling, $\lambda\simeq\Lambda_v\simeq\eps^{-1}$, hence $\Theta_\Ll=O(1)$ and $r_{\min}\simeq\eps$.

\subsection{Operators elliptic in the angular variable}
Let $\mathbb Y_{\le l_*}\subset L^2(V)$ be the span of spherical harmonics of degree at most $l_*$, and let $\Pi_{\le l_*}$, $\Pi_{>l_*}$ be the corresponding orthogonal projections. The following lemma replaces the hypoelliptic averaging estimates of \cite{Bou02,Ale12}. It does not involve the coefficients.

\begin{lemma}\label{lem:sfa}
For $f\in L^2(V)$, $\zeta\in\R^n\setminus\{0\}$, $l_*\ge1$ and $s\in(0,1]$,
\[
\norm f_{L^2(V)}\le2\norm{\Pi_{>l_*}f}+C\frac{l_*^{1+s}}{|\zeta|}\norm{(v\cdot\zeta)f}_{H^s(V)^*} .
\]
\end{lemma}

\begin{proof}
Let $\hat\zeta=\zeta/|\zeta|$, let $\chi_0\in C^\infty(\R)$ vanish on $[-\iota,\iota]$ and equal $1$ outside $[-2\iota,2\iota]$, with $|\chi_0'|\le2/\iota$, and set $\psi_\zeta(v):=\chi_0(v\cdot\hat\zeta)/(v\cdot\hat\zeta)$. For $\psi\in\mathbb Y_{\le l_*}$ with $\norm\psi=1$,
\[
\ipV f\psi=\ipV f{(1-\chi_0(v\cdot\hat\zeta))\psi}+|\zeta|^{-1}\ipV{(v\cdot\zeta)f}{\psi_\zeta\psi} .
\]
We claim that $\int_{\{|v\cdot\hat\zeta|<2\iota\}}|\psi|^2\dd v\le C_n\iota l_*$ for $\iota\le\frac18$, so that $\norm{(1-\chi_0)\psi}\le\frac12$ for $\iota=c/l_*$. Write $v=t\hat\zeta+(1-t^2)^{1/2}\omega$, with $t\in(-1,1)$ and $\omega\in S^{n-2}$ orthogonal to $\hat\zeta$, so that $\dd v=c_n(1-t^2)^{(n-3)/2}\dd t\dd\omega$. Since $\psi$ is the restriction to $V$ of a polynomial of degree at most $l_*$, $\psi(t\hat\zeta\pm(1-t^2)^{1/2}\omega)=A_\omega(t)\pm(1-t^2)^{1/2}B_\omega(t)$, with polynomials $A_\omega,B_\omega$ of degree at most $l_*$. Since $\omega\mapsto-\omega$ preserves $\dd\omega$ and the sum of $|\psi|^2$ at these two points is $2(|A_\omega|^2+(1-t^2)|B_\omega|^2)$, the claim reduces to $\int_{|t|<2\iota}|q|^2w\dd t\le C\iota l_*\int_{-1}^1|q|^2w\dd t$ for polynomials $q$ of degree at most $l_*$ and $w=(1-t^2)^{(n-3)/2}$ or $(1-t^2)^{(n-1)/2}$. As $w$ is bounded above and below on $[-\frac12,\frac12]$, this follows from $|q(t)|^2\le Cl_*\int_{-1/2}^{1/2}|q|^2$ for $|t|\le\frac14$, which is the bound $\sum_{k\le l_*}(k+\frac12)P_k(y)^2\le Cl_*$ for $|y|\le\frac12$ on the Legendre polynomials \cite[Sect.~7.3]{Sze75}, after rescaling $[-\frac12,\frac12]$ to $[-1,1]$. Since $|\psi_\zeta|\le\iota^{-1}$ and $|\nabla_V\psi_\zeta|\le3\iota^{-2}$, the $L^2$ Bernstein inequality $\norm{\nabla_V\psi}\le Cl_*\norm\psi$ and interpolation give $\norm{\psi_\zeta\psi}_{H^s}\le\norm{\psi_\zeta\psi}^{1-s}\norm{\psi_\zeta\psi}^s_{H^1}\le Cl_*^{1+s}$. Hence $|\ipV f\psi|\le\frac12\norm f+Cl_*^{1+s}|\zeta|^{-1}\norm{(v\cdot\zeta)f}_{H^s(V)^*}$. Taking the supremum over $\psi$ bounds $\norm{\Pi_{\le l_*}f}$ by the right-hand side, and $\norm f\le\norm{\Pi_{>l_*}f}+\norm{\Pi_{\le l_*}f}$ gives the result after absorbing $\frac12\norm f$.
\end{proof}

Lemma~\ref{lem:sfa} yields the one-step estimate under (C3).

\begin{proposition}\label{prop:stepang}
Assume (C3) and $0\le\sigma_a\le\bar\sigma_a$, and let $r\le R$ with $\Sigma_0r\ge C$. This condition is void if $\Sigma_0=\infty$. Then $a_{N_1}(\Res_{U\to U'})\le e^{-1}$ with
\[
N_1\le C(R/r)^n(1+\mathsf Dr)^{n/2}\max\{1,(\mathsf Dr)^{-1}\}^{\frac{n(2+s)-1}{2s}} ,
\]
where $C$ depends on $\bar\sigma_aR$.
\end{proposition}

\begin{proof}
Let $f=\chi u$, with $\chi$ as in the proof of Lemma~\ref{lem:cacc}, and $\mathfrak D(f):=\int\operatorname{Re}\ipV{\Ll_xf}f\dd x$. Since $\ipV{\Ll_x\chi u}{\chi u}=\chi^2\ipV{\Ll_xu}u$ pointwise in $x$, the proof of the second estimate of Lemma~\ref{lem:cacc} gives $\mathfrak D(f)\le\frac2r\norm u^2$. Moreover $v\cdot\nabla f=-\Ll f+S$ with $S=(v\cdot\nabla\chi)u-\sigma_af$, so that $\norm S\le(2/r+\bar\sigma_a)\norm u$, and the sectoriality \cite[Sect.~VI.1]{Kat95} and upper bound in (C3) give $|\ipV{\Ll_xf}g|\le C(\operatorname{Re}\ipV{\Ll_xf}f)^{1/2}(\mathsf D((-\Delta_{S^{n-1}})^sg,g)_V)^{1/2}$, hence $\norm{\Ll f}^2_{L^2_x(H^s_v)^*}\le C\mathsf D\,\mathfrak D(f)$. The lower bound in (C3), with the functional calculus of $-\Delta_{S^{n-1}}$, whose eigenvalue on spherical harmonics of degree $l$ is $l(l+n-2)\ge l^2$, gives $\norm{\Pi_{>l_*}f}^2\le\mathfrak D(f)/\mu_*(l_*)$, with $\mu_*(l_*)=c_\Ll\min\{\mathsf Dl_*^{2s},\Sigma_0\}$. Since the projections $\Pi_{>l_*}$ do not depend on $x$, these bounds are not affected by the dependence of $\Ll_x$ on $x$.

Extending $f$ by zero, the equation holds in $\R^n$. We apply Lemma~\ref{lem:sfa} to $\hat f(\zeta,\cdot)$, the Fourier transform in $x$, for which $i(v\cdot\zeta)\hat f=-\widehat{\Ll f}+\hat S$, and integrate over $|\zeta|>\Xi$. By Plancherel's identity for functions with values in $H^s(V)^*$,
\[
\norm{\mathbf1_{|\zeta|>\Xi}\hat f}^2\le C\Big(\frac1{r\mu_*(l_*)}+\frac{l_*^{2+2s}(1+\mathsf Dr)}{\Xi^2r^2}\Big)\norm u^2 .
\]
We choose $l_*=\max\{1,(C/(\mathsf Dr))^{1/(2s)}\}$, so that $r\mu_*(l_*)\ge C$ by the assumption on $\Sigma_0r$, and $\Xi=Cl_*^{1+s}(1+\mathsf Dr)^{1/2}/r$. The function $\mathsf A_1u=\F^{-1}(\mathbf1_{|\zeta|\le\Xi}\hat{\cdot})\Pi_{\le l_*}f$ then satisfies $\norm{u-\mathsf A_1u}_{L^2(U'\times V)}\le\frac1{2e}\norm u$. Replacing each angular coefficient of $\mathsf A_1u$ by its averages on cubes of side $\varrho=c/\Xi$ costs at most $\frac1{2e}\norm u$, by Poincar\'e's inequality and $\norm{\nabla\mathsf A_1u}\le\Xi\norm{\mathsf A_1u}$. The resulting linear operator $\mathsf A_2$, which maps $u$ to a function on $U'\times V$ that is constant in $x$ on each cube and lies in $\mathbb Y_{\le l_*}$ in $v$, has rank at most $C(R/\varrho)^n\dim\mathbb Y_{\le l_*}\le C(R\Xi)^nl_*^{n-1}=C(R/r)^n(1+\mathsf Dr)^{n/2}l_*^{n(2+s)-1}$, and satisfies $\norm{u-\mathsf A_2u}_{L^2(U'\times V)}\le e^{-1}\norm u$. By the definition of approximation numbers in section~\ref{sec:compimpl}, and after composition with the orthogonal projection onto $S_{U'}$ as in the proof of Lemma~\ref{lem:nested}, this gives $a_{N_1}(\Res_{U\to U'})\le e^{-1}$, and the value of $l_*$ gives the stated bound on $N_1$.
\end{proof}

\subsection{Integral operators with kernels bounded below}
Assume (C1). Splitting $k=k_0+(k-k_0)$ gives $T=T_r-k_0\avg\cdot$, where $T_r$ has absorption at least $k_0$ in both senses of (C1), so that $\norm{T_r^{-1}}_{L^p\to L^p}\le\ell$. The forward solution satisfies the regeneration identity
\begin{equation}\label{eq:regen}
u=z_g+T_r^{-1}(k_0\rho),\qquad \rho=\Kk_{\rm reg}\rho+\avg{z_g},\qquad \Kk_{\rm reg}=k_0\avg{T_r^{-1}\cdot},
\end{equation}
where $z_g$ solves $T_rz_g=0$ with $z_g=g$ on $\Gamma_-$ and describes particles that have not been regenerated. Iterating $J$ times, $\rho=\sum_{i<J}\Kk_{\rm reg}^i\avg{z_g}+\Kk_{\rm reg}^J\rho$, where the $i$-th term of the sum is the density of the $i$-th regeneration events. The adjoint solution satisfies the same identity with $T_r^*$ and $\Kk^*_{\rm reg}:=k_0\avg{(T_r^*)^{-1}\cdot}$. The following two lemmas are proved in Appendix~\ref{app:regen}. The first states that contributions that have travelled a distance at least $r$ are damped by $e^{-k_0r/2}$.

\begin{lemma}\label{lem:speed}
$\norm{\mathbf1_{\{d\ge r\}}z_g}_{L^1}\le2\ell e^{-k_0r/2}\norm g_{L^1}$, and $\norm{\mathbf1_AT_r^{-1}f}_{L^1}\le2\ell e^{-k_0r/2}\norm f_{L^1}$ when $\operatorname{dist}(\operatorname{supp}f,A)\ge r$. The same bounds hold in $L^\infty$ for the adjoint problems. Similarly, for an integral operator with total rate $\Sigma\ge\Sigma_0$, the part $u_{<J_c}$ of the solution with fewer than $J_c$ collisions satisfies $\norm{\mathbf1_{\{d\ge r\}}u_{<J_c}}_{L^1}\le4\Sigma_0^{-1}e^{-\Sigma_0r/8}\norm g_{L^1}$ when $J_c\le\Sigma_0r/(8\log2)$.
\end{lemma}

\begin{lemma}\label{lem:reg}
The operators $\Kk_{\rm reg}^{n+1}$ and $\Kk_{\rm reg}^{*(n+1)}$ are bounded from $L^1(\Omega)$ to $L^2(\Omega)$ and from $L^2(\Omega)$ to $L^\infty(\Omega)$. Moreover $a_N(\Kk_{\rm reg})=a_N(\Kk^*_{\rm reg})\le\frac12$ on $L^2(\Omega)$ for $N\ge N_0$, where $N_0\le C(R/\ell)^n$. The norms and the constant $C$ depend polynomially on $R/\ell$, $k_1\ell$ and $\Sigma_1\ell$.
\end{lemma}

Iterating regenerations gives the compression estimate under (C1).

\begin{proposition}\label{prop:regen}
Under (C1), $a_N(P)+a_N(Q)\le C(2^{-N/N_0}+e^{-cd_K/\ell})$, for $P$ from $L^1(\Gamma_-)$ to $L^1(K\times V)$ and $Q$ from $L^\infty(\Gamma_+)$ to $L^\infty(K\times V)$. Here $C$ depends polynomially on $G_0$, $k_1\ell$, $\Sigma_1\ell$ and $R/\ell$.
\end{proposition}

\begin{proof}
We may assume $d_K\ge C\ell$, since the bound is otherwise trivial, and take $J=\lfloor c_0d_K/\ell\rfloor\ge n+1$ with $c_0$ small. With the weight $e^{k_0d(x)/4}$, the representation of $T_r^{-1}$ in the proof of Lemma~\ref{lem:speed} gives $\norm{e^{k_0d/4}\Kk_{\rm reg}f}_{L^1}\le\frac43\norm{e^{k_0d/4}f}_{L^1}$ and $\norm{e^{k_0d/4}\avg{z_g}}_{L^1}\le C\norm g_1$, so that the source terms contribute at most $CJ(4/3)^Je^{-k_0d_K/8}\norm g_1\le Ce^{-cd_K/\ell}\norm g_1$ on $\{d\ge d_K/2\}$. We write $\Kk^J_{\rm reg}\rho=\Kk^{J-n-1}_{\rm reg}(\Kk^{n+1}_{\rm reg}\rho)$, where $\norm{\Kk^{n+1}_{\rm reg}\rho}_{L^2}\le C\norm\rho_{L^1}\le CG_0\norm g_1$ by Lemma~\ref{lem:reg}. By the multiplicativity of approximation numbers \cite{Pie87} and $\norm{\Kk_{\rm reg}}_{L^2\to L^2}\le1$, $a_{j(N_0-1)+1}(\Kk_{\rm reg}^{J-n-1})\le2^{-j}$ on $L^2(\Omega)$ for $j\le J-n-1$, which gives approximants of $\rho$ in $L^2(\Omega)$, hence in $L^1(\{d\ge d_K/2\})$, of rank $N$ with error $C(2^{-N/N_0}+e^{-cd_K/\ell})\norm g_1$. Finally, $u$ on $K$ is recovered from $\rho$ by \eqref{eq:regen}: $z_g$ is $O(e^{-k_0d_K/2})$ on $K$, and the contribution to $T_r^{-1}(k_0\rho)$ on $K$ of $\rho$ on $\{d<d_K/2\}$ is $O(e^{-k_0d_K/4})$, both by Lemma~\ref{lem:speed}. Applying the linear map $\rho\mapsto T_r^{-1}(k_0\rho)|_K$ to the approximants of $\rho$ gives the bound on $a_N(P)$.

For $Q$, the same argument applies to the adjoint identity in $L^\infty$. The source terms are bounded pointwise by Lemma~\ref{lem:speed}, the operator $\Kk^{*(J-n-1)}_{\rm reg}$ is approximated in $L^2(\Omega)$, using $a_N(\Kk^*_{\rm reg})=a_N(\Kk_{\rm reg})$, and $\Kk^{*(n+1)}_{\rm reg}$ maps $L^2(\Omega)$ to $L^\infty(\Omega)$ by Lemma~\ref{lem:reg}.
\end{proof}

\subsection{Compression estimates}

Lemma~\ref{lem:nested}, with the one-step estimates of Propositions~\ref{prop:stepgap} and \ref{prop:stepang}, gives the compression of the interior traces under (C2) and (C3).

\begin{theorem}\label{thm:compress}
Let $P$ and $Q$ be considered as operators from $L^2$ to $L^2(K\times V)$. Under (C2),
\[
a_N(P)+a_N(Q)\le CG_{0,2}\Big(\exp\big(-c(Nd_K^n/\Theta_\Ll^n)^{\frac1{n+1}}\big)+e^{-c\lambda d_K}\Big),
\]
and the same bound holds for $P^\perp$ and $Q^\perp$ in $L^2(K;H_\Ll)$, multiplied by $C/(\lambda d_K)$. Under (C3),
\[
a_N(P)+a_N(Q)\le CG_{0,2}\big(e^{-c_{\mathsf D}N^{\beta_s}}+e^{-c\Sigma_0d_K}\big),
\]
with $\beta_s$ as in \eqref{eq:gammas} and $c_{\mathsf D}$ depending polynomially on $\mathsf D$, and the same bound holds in $L^2(K;H_\Ll)$ when $\Sigma_0=\infty$.
\end{theorem}

\begin{proof}
Apply Lemma~\ref{lem:nested} with Proposition~\ref{prop:stepgap} ($r_{\min}\simeq\lambda^{-1}$, $\mathsf a=n$), respectively with Proposition~\ref{prop:stepang} ($r_{\min}\simeq\Sigma_0^{-1}$, and $\mathsf a=n+(n(2+s)-1)/(2s)$, using $\max\{1,(\mathsf Dr)^{-1}\}\le(1+\mathsf DR)/(\mathsf Dr)$ for $r\le R$), and compose with the map from boundary data to $S_{U_0}$, of norm at most $G_{0,2}$. The same applies to $Q$, since (C2) and (C3) are invariant under $\Ll_x\mapsto\Ll_x^*$. By Lemma~\ref{lem:nested}, the approximants of the restriction to $U_*$ take values in $S_{U_*}$, so that the approximation errors are solutions in $U_*$. Applying Lemma~\ref{lem:cacc} to these errors, with $U'=K$ and gap $d_*$, gives the bounds for the non-equilibrium parts in $L^2(K;H_\Ll)$.
\end{proof}

Under (C1), Proposition~\ref{prop:regen} gives the corresponding bounds in $L^1$ and $L^\infty$.

\subsection{Transfer to \texorpdfstring{$\mathcal L(L^1,L^1)$}{L(L1,L1)}}
The compression estimates of Theorem~\ref{thm:compress} are stated in $L^2$. They transfer to the norm $\opn\cdot$ when the background has an interior smoothing property. We say that the background satisfies (S) with constants $C_\Hs$ and $\fl$ if $P=P_{\rm sing}+\Res\circ\Hs$, where $\norm{P_{\rm sing}}_{L^1\to L^1}\le\fl$, the operator $\Hs$ maps $L^1(\Gamma_-,\dd\xi)$ into $S_{U_0}$ with $\norm\Hs_{L^1\to L^2}\le C_\Hs$, and $\Res$ is the restriction from $U_0$ to $K$. Property (S) is an interior smoothing from $L^1$ to $L^2$. We verify it in Appendix~\ref{app:S} for kernels bounded below, through regenerations, for integral operators with large total rate, through collisions, and for $\Ll=\mathsf D(-\Delta_{S^{n-1}})$ with constant $\mathsf D$, through H\"ormander's hypoellipticity theorem \cite{Hor67}. We do not verify it for fractional or rough angular diffusions, for which the instability estimates are stated in $\norm\cdot_2$. We use that $\norm Q_{L^\infty\to L^\infty}\le G_{0,\infty}$.

\begin{proposition}\label{prop:transfer}
If the background satisfies (S) and (C2) or (C3), Theorem~\ref{thm:abstract} applies in $\opn\cdot$, with the $L^2$ approximation numbers of $\Res$ and of $Q$ given by Theorem~\ref{thm:compress}, with $C_P=C\max\{C_\Hs,G_{0,2}|\partial \Omega|^{1/2}\}$, and with the floor replaced by the largest of the two floors. Property (S) holds in the following cases. Under (C1), with $\fl\le Ce^{-cd_K/\ell}$ and $C_\Hs$ polynomial in $G_2/\ell$, $R/\ell$, $k_1\ell$ and $\Sigma_1\ell$. For integral operators in (C3) with total rate $c\Sigma_0\le\Sigma\le C\Sigma_0$ and kernel bounded by $k_1$, with $\fl\le Ce^{-c\Sigma_0d_K}$ and $C_\Hs$ polynomial in $\Sigma_0$, $G_2$ and $k_1/\Sigma_0$. For $\Ll=\mathsf D(-\Delta_{S^{n-1}})$ with constant $\mathsf D$ and any bounded $\sigma_a\ge0$, with $P_{\rm sing}=0$, and with $C_\Hs\le C\mathsf D^{n+1}$ when $\mathsf Dd_K\ge10$.
\end{proposition}

\begin{proof}
For $\norm g_1\le1$ and $\norm h_\infty\le1$, $\pairK{Pg}{\Nn Qh}=\pairK{P_{\rm sing}g}{\Nn Qh}+\pairK{\Res\Hs g}{\Nn Qh}$. The first term is bounded by $\fl\norm\Nn G_{0,\infty}$, and its dependence on the unknown is Lipschitz with constant $C_\Nn\fl G_{0,\infty}$. In the second term, $\Hs g$ lies in the ball of radius $C_\Hs$ of $S_{U_0}$, whose restriction to $K$ satisfies the compression estimates of Theorem~\ref{thm:compress}. Similarly, $Qh$ is the image of $h$, which lies in a ball of radius $|\partial \Omega|^{1/2}$ of $L^2(\Gamma_+,\dd\xi)$, under $Q:L^2(\Gamma_+)\to L^2(K\times V)$, which satisfies the compression estimates of Theorem~\ref{thm:compress}. Both sides of the middle form therefore satisfy compression estimates in $L^2$, and the counting argument of Theorem~\ref{thm:abstract} applies to the second term, while the first term contributes the floor $\fl$. The verification of (S) in the three cases is given in Appendix~\ref{app:S}.
\end{proof}

\section{Proofs for general collision operators}\label{sec:proofs}

\subsection{Upper bounds from the ballistic part}
The stability statements in Theorems~\ref{thm:peaked} and \ref{thm:pbstab} and in Corollary~\ref{cor:bracket}, and the comparison with \cite{LLU19} in Remark~\ref{rem:diff}, rest on the following classical observation \cite{CS99,BJ08}.

\begin{proposition}\label{prop:chord}
Let $\Ll_{x,j}$, $j=1,2$, be integral operators with bounded kernels and total rates $\Sigma_j\le\bar\Sigma$, let $\sigma_{a,j}$ be absorptions bounded by $M_a$, and let $\sigma_{t,j}:=\sigma_{a,j}+\Sigma_j$ be the total attenuations. Then, for every chord $\mathcal C$ of $\Omega$ of length $|\mathcal C|$ and direction $v$,
\[
\Big|\int_{\mathcal C}(\sigma_{t,1}-\sigma_{t,2})(x,v)\dd x\Big|\le e^{M_aR}e^{\bar\Sigma|\mathcal C|}\opn{\A_1-\A_2} .
\]
Consequently there is $\alpha_X=\alpha_X(n,m)\in(0,1)$ such that $\norm{\sigma_{t,1}-\sigma_{t,2}}_\infty\le C\big(e^{\bar\Sigma R}\opn{\A_1-\A_2}\big)^{\alpha_X}$ when $\sigma_{t,1}-\sigma_{t,2}$ is independent of $v$ and has $C^m$ norm at most $2M$.
\end{proposition}

\begin{proof}
The Schwartz kernel of $\A_j$ is the sum of a ballistic part, supported on the graph of the map that sends an incoming point and direction to the corresponding exit point, and of collided parts that do not charge this graph. Testing $\A_1-\A_2$ with incoming data concentrating at a point of $\Gamma_-$, and with outgoing test functions concentrating at the corresponding exit point, therefore bounds the difference of the ballistic weights by $\opn{\A_1-\A_2}$ \cite{BJ08}. This difference equals $e^{-\int_{\mathcal C}\sigma_{t,1}}-e^{-\int_{\mathcal C}\sigma_{t,2}}$. Since $|e^{-a}-e^{-b}|\ge e^{-\max\{a,b\}}|a-b|$ for $a,b\ge0$, its modulus is at least $e^{-\bar\Sigma|\mathcal C|}e^{-M_aR}|\int_{\mathcal C}(\sigma_{t,1}-\sigma_{t,2})|$. The X-ray transform $X$ satisfies $\norm f_{L^2}\le C\norm{Xf}_{H^{1/2}}$ for $f$ supported in $\Omega$ \cite{Nat01}. Interpolating $\norm{Xf}_{H^{1/2}}\le\norm{Xf}_{L^2}^{1/2}\norm{Xf}_{H^1}^{1/2}$ and $\norm f_\infty\le C\norm f_{L^2}^{\alpha'}\norm f_{C^m}^{1-\alpha'}$, with $\alpha'=2m/(2m+n)$, gives the final estimate with $\alpha_X=\alpha'/2$.
\end{proof}

Proposition~\ref{prop:chord} controls the absorption when the collision operator is known, and the scattering coefficient $\sigma_s$ of $\Ll_x=\sigma_s(x)\Ll^{(1)}$, with $\Ll^{(1)}$ of unit total rate, when the absorption is known.

\subsection{The diffusive regime}\label{sec:proofdiff}
We prove Theorem~\ref{thm:diff}. We apply the results of sections~\ref{sec:mechanism} and \ref{sec:compression} with $K$ replaced by $K_*$, so that the floors $e^{-cd_{K_*}/\eps}$ are bounded by $e^{-c\dmax/\eps}$. By Lemma~\ref{lem:Gbound}(i), $G_2\le C\eps^{-1}$ and $G_{0,2}\le C\eps^{-1/2}$.

For the absorption, $B=\eps b$ in \eqref{eq:fact}, so that $2G_2\norm B\le1$ for $\delta\le\delta_0$, and $C_\Nn=O(\eps)$. Theorem~\ref{thm:compress} under (C2) applies with $\lambda\simeq\eps^{-1}$ and $\Theta_\Ll=O(1)$, which gives \eqref{eq:widths} with $\beta=1/(n+1)$, $C_P=CG_{0,2}$ and $\fl=e^{-c\dmax/\eps}$. Theorem~\ref{thm:abstract} then yields \eqref{eq:diff}, with $C_\Nn C_P^2=C\eps G_{0,2}^2$, which is $O(\eps)$ when $G_{0,2}\le C$ and $O(1)$ in general.

For the scattering coefficient, $B=\eps^{-1}b\Ll_1$ satisfies the assumptions leading to \eqref{eq:factperp}, with $\Lambda_B\simeq\eps^{-1}\delta$ and $\lambda\simeq\eps^{-1}$, so that $C_\Nn=O(\eps^{-1})$. By Theorem~\ref{thm:compress}, $P^\perp$ and $Q^\perp$ satisfy \eqref{eq:widths} in $L^2(K;H_\Ll)$ with $C_P=C\eps G_{0,2}$, so that again $C_\Nn C_P^2=C\eps G_{0,2}^2$. The same argument applies to perturbations $\eps^{-1}(\Ll'_1-\Ll_1)$ of the collision kernel with vanishing marginals, with $\bar n=3n-2$ and the family of Lemma~\ref{lem:capacity}(ii). For joint unknowns, the a priori class contains pairs that differ in only one of the coefficients, so the estimate holds a fortiori.

The consequences follow from Theorem~\ref{thm:abstract}, with $\delta_\eta\ge c\eps^{1/\gamma}$ in \eqref{eq:holder}. The bound on $\varpi$ holds up to $\tau\le C_\Nn C_P^2\tau_0$. For larger $\tau$, we use that the forward map is Lipschitz: by \eqref{eq:fact} or \eqref{eq:factperp}, $\norm{\A[p_1]-\A[p_2]}\le CC_\Nn C_P^2\norm{p_1-p_2}_\infty$, so that $\varpi(CC_\Nn C_P^2\delta_0)\ge\delta_0$. Since $\varpi$ is nondecreasing, this covers $C_\Nn C_P^2\tau_0\le\tau\le\tau_0$ once $\delta_0\le\tau_0/C$.

When $\Ll_1$ belongs to (C1), the background and all the perturbed operators $T_B$ with $B$ from the families of Lemma~\ref{lem:capacity} belong to (C1) and (C2) with comparable constants, since these families consist of nonnegative perturbations (respectively of small kernel perturbations with vanishing marginals). Lemma~\ref{lem:Gbound}(i),(iii) therefore gives $G_B\le C\eps^{-C}$ in $L^1$ and $L^\infty$, uniformly over these families, and \eqref{eq:fact} applies for all the unknowns, with $\norm B\le C\eps^{-1}\delta$ and $C_\Nn\le C\eps^{-C}$. Proposition~\ref{prop:transfer} provides the compression in $\opn\cdot$, with $C_\Hs$ polynomial in $\eps^{-1}$, because the regeneration length is of order $\eps$. This gives the factor $\eps^{-p_0}$. The bound on $\Hol_\alpha$ follows from \eqref{eq:holder} as before, since polynomial factors only contribute $C\log(1/\eps)$, and the bound on $\varpi$ follows from Theorem~\ref{thm:abstract} for $\tau\le\eps^C$. For the absorption, when $G_\infty\le C\eps^{-1}$ and $G_{0,1}\le C$, we have $C_\Nn=O(\eps)$ in $L^\infty$, and the forward map is Lipschitz with constant $G_{0,1}G_{0,\infty}\cdot O(\eps)=O(\eps)$ in $\opn\cdot$. Hence $\varpi(\tau)\ge\delta_0$ for $\tau\ge C\eps\delta_0$, while for $\tau\le C\eps\delta_0$ we have $\log(\eps^{-p_0}/\tau)\le(p_0+1)\log(1/\tau)+C$, so that the bound on $\varpi$ is uniform in $\eps$ up to $\tau_0$. When $\Ll_1=-\Delta_{S^{n-1}}$ with a constant $\sigma_s$, the third case of Proposition~\ref{prop:transfer} applies with $\mathsf D=\sigma_s/\eps$, hence with $C_\Hs\le C\eps^{-n-1}$, and Lemma~\ref{lem:Gbound}(ii) gives $G_\infty\le C\eps^{-1}$ and $G_{0,1}\le C$. The argument above then applies verbatim.

\subsection{General media, angular diffusions and forward-peaked scattering}
We now prove Theorems~\ref{thm:general}, \ref{thm:angular} and \ref{thm:peaked}. For Theorem~\ref{thm:general}, the perturbations $B=b$ and $B=b\Ll_x$ are bounded on $L^1$ and $L^\infty$ with $\norm B\le C(1+\Sigma_1)\delta$, so that \eqref{eq:fact} applies for $\delta\le c/(G\Sigma_1)=c/((G/\ell)(\Sigma_1\ell))$. Proposition~\ref{prop:regen} gives \eqref{eq:widths} in $L^1$ and $L^\infty$ with $e^{-cN^\beta}$ replaced by $2^{-N/N_0}$. In the counting argument, the logarithm of the number of cells is at most $CN^2(N/N_0+\log N)\le C'N^3/N_0$ when $N\ge N_0\log N$, which holds for $\delta\le\delta_0$ with $\delta_0\ge(R/\ell)^{-C}$. As in section~\ref{sec:proofdiff}, $K$ is replaced by $K_*$, so that the floor $e^{-cd_{K_*}/\ell}$ is at most $e^{-c\dmax/\ell}$. The choice $N^3=cN_0\delta^{-n/m}$ gives the factor $\delta^{-n/(3m)}N_0^{-2/3}$ in the exponent. The bound on $\Hol_\alpha$ follows as in \eqref{eq:holder}, with $\delta_\eta\ge(R/\ell)^{-C}$.

For Theorem~\ref{thm:angular}, the operator belongs to (C2) with constants of order $\mathsf D$, so that $G_2$ and $G_{0,2}$ are bounded by Lemma~\ref{lem:Gbound}(i). Theorem~\ref{thm:compress} under (C3) with $\Sigma_0=\infty$ gives \eqref{eq:widths} without floor, and Theorem~\ref{thm:abstract} yields the estimate in $\norm\cdot_2$ for the absorption. For the collision coefficient, the perturbation $B=b(x)\Ll_1$ annihilates constants and has range orthogonal to constants, and \eqref{eq:factperp} applies with the compression in $L^2(K;H^s(V))$. For $\Ll_x=\mathsf D(-\Delta_{S^{n-1}})$ with constant $\mathsf D$, Lemma~\ref{lem:Gbound}(ii) bounds the medium constants in all norms, and Proposition~\ref{prop:transfer} gives the estimate in $\opn\cdot$. Since $P_{\rm sing}=0$, the trace $P=\Res\circ\Hs$ factors through the $L^2$ solution space $S_{U_0}$. For the collision coefficient, whose perturbation is unbounded on $L^1$ and $L^\infty$, \eqref{eq:factperp} therefore applies to $P^\perp=\Pi^\perp\Res\,\Hs$ and $Q^\perp$, and the estimate holds for both unknowns. Since the estimate holds for all $\delta\le\delta_0$ with no floor, a H\"older estimate $\delta\le\Hol_\alpha\tau^\alpha$ would require $\delta^{1-\alpha}\le C\Hol_\alpha e^{-\alpha c_{\mathsf D}\delta^{-\gamma_s}}$ for all small $\delta$, which is impossible.

For Theorem~\ref{thm:peaked}, Theorem~\ref{thm:compress} under (C3) holds with constants independent of $\Sigma_0$, and with the floor $e^{-c\Sigma_0\dmax}$. Since $G_{0,2}$ is bounded uniformly in $\Sigma_0$ by Lemma~\ref{lem:Gbound}(i), Theorem~\ref{thm:abstract} gives the statement (i) in $\norm\cdot_2$. In $\opn\cdot$, Proposition~\ref{prop:transfer} applies with $C_P\le C\Sigma_0^C$, since $k_1\le C\Sigma_0^C$ and $G_2\le C$. Since the perturbations are nonnegative, the comparison principle bounds the medium constants of the perturbed operators by those of the background, so that $C_\Nn\le C(1+G_\infty)^2\le C\Sigma_0^C$ for all $\delta\le1$. Theorem~\ref{thm:abstract} gives $\varpi(\tau)\ge c(\log(\Sigma_0^C/\tau))^{-1/\gamma_s}$, which is bounded below by $c'(\log1/\tau)^{-1/\gamma_s}$ for $\tau\le\Sigma_0^{-C}$. The statement (ii) follows from Proposition~\ref{prop:chord} with $\bar\Sigma=C\Sigma_0$: when $\tau\le e^{-2C\Sigma_0R}$, one has $(e^{C\Sigma_0R}\tau)^{\alpha_X}\le\tau^{\alpha_X/2}$. For (iii), Proposition~\ref{prop:chord} gives $\Hol_{\alpha_X}\le Ce^{C\alpha_X\Sigma_0R}$, and the interpolation inequality of section~\ref{sec:setting} gives the upper bound for $\alpha\le\alpha_X$. The lower bound follows from \eqref{eq:holder} with $\fl=e^{-c\Sigma_0\dmax}$, $C_P\le C\Sigma_0^C$ and $\delta_\eta\ge c\Sigma_0^{-1/\gamma_s}$.

\subsection{Frequency bands and band-limited data}\label{sec:proofbl}
This section proves Theorem~\ref{thm:bl}.

\emph{Real frequencies.} For real $\omega$, replacing $\sigma_a$ by $\sigma_a-i\eps\omega$ leaves the real part of the energy identity \eqref{eq:green} unchanged. Hence Lemmas~\ref{lem:cacc} and \ref{lem:necas}, Propositions~\ref{prop:stepgap} and \ref{prop:stepang}, and Theorem~\ref{thm:compress} hold for the interior traces $P^\omega,Q^\omega$ of the problem with absorption $\sigma_a-i\eps\omega$, with $\norm{\sigma_a}_\infty$ replaced by $\norm{\sigma_a}_\infty+2\eps\omega_{\rm b}$, uniformly in $|\omega|\le2\omega_{\rm b}$. The proof of Lemma~\ref{lem:Gbound}(i) also applies: Green's identity with $w=(x-x_0)\cdot v$ contains the additional term $-i\eps\omega\int uw$, bounded by $2\eps\omega_{\rm b}R|\Omega|^{1/2}\norm u$, which is absorbed when $\eps\omega_{\rm b}\le c_{\rm b}$. The same holds for the perturbed operators $T_B$ with $B$ from the families of Lemma~\ref{lem:capacity}. Proposition~\ref{prop:fact} and \eqref{eq:factperp} then provide the factorization of $\A^\omega[p]-\A^\omega[0]$, with the bounds of the stationary case.

\emph{Complex frequencies.} Non-real frequencies are not measured. They only serve to interpolate in $\omega$. Let $G_2$ be the uniform bound so obtained for real $|\omega|\le2\omega_{\rm b}$. Since $T-i\eps\omega=(T-i\eps\operatorname{Re}\omega)+\eps\operatorname{Im}\omega$, the Neumann series shows that $\omega\mapsto\A^\omega[p]$ is holomorphic on $\{|\operatorname{Re}\omega|<2\omega_{\rm b},\ |\operatorname{Im}\omega|<\omega_i\}$, with $\omega_i=(2\eps G_2)^{-1}$, and $\A^\omega[p]-\A^\omega[0]$ is bounded there by $CC_\Nn C_P^2\delta$, uniformly for $p$ in the families of Lemma~\ref{lem:capacity}, since the factorization and its bounds extend to these frequencies by the same Neumann series. In the diffusive scaling, $\omega_i$ is bounded below independently of $\eps$.

\emph{Interpolation and counting.} Let $\mathcal O_B$ be the ellipse with foci $\pm\omega_{\rm b}$ and semi-minor axis $\min\{\omega_i,\omega_{\rm b}\}/2$, which lies in this rectangle, and let $\mathsf B>1$ be its parameter, i.e., the sum of its semi-axes divided by $\omega_{\rm b}$. Let $\omega_1,\dots,\omega_J$ be the Chebyshev points of $[-\omega_{\rm b},\omega_{\rm b}]$, and let $\ell_j$ be the corresponding Lagrange polynomials, whose Lebesgue constant is at most $C\log(eJ)$ \cite[Ch.~15]{Tre13}. For $F_p(\omega)=\A^\omega[p]-\A^\omega[0]$, holomorphic and bounded on $\mathcal O_B$, Chebyshev interpolation gives \cite[Thm.~8.2]{Tre13}
\[
\sup_{|\omega|\le\omega_{\rm b}}\Big\|F_p(\omega)-\sum_{j\le J}\ell_j(\omega)F_p(\omega_j)\Big\|\le CC_\Nn C_P^2\delta\mathsf B^{-J}.
\]
At each node, the proof of Theorem~\ref{thm:abstract} represents $F_p(\omega_j)$ by $N^2$ coefficients, up to a defect $CC_\Nn C_P^2\delta(e^{-cN^\beta}+\fl)$. We take $J=\lceil c_1N^\beta\rceil$, and cover the $JN^2$ coefficients by cells as in that proof. The logarithm of the number of cells is at most $CN^{2+2\beta}$, which is less than $c\delta^{-\bar n/m}$ for $N^{2+2\beta}=c''\delta^{-\bar n/m}$. Two elements in a common cell satisfy
\[
\sup_{|\omega|\le\omega_{\rm b}}\norm{F_{p_1}(\omega)-F_{p_2}(\omega)}\le C\log(eJ)\,C_\Nn C_P^2\delta(e^{-cN^\beta}+\fl)+CC_\Nn C_P^2\delta\mathsf B^{-J}.
\]
Since $J\ge c_1N^\beta$, the last term is at most $CC_\Nn C_P^2\delta e^{-c'N^\beta}$, and $\log(eJ)\le C\log(e/\delta)$. The factor $\log(eJ)$ in front of $e^{-cN^\beta}$ is absorbed by decreasing $c$. This gives the bound on $\sup_{|\omega|\le\omega_{\rm b}}\norm{\A^\omega[p_1]-\A^\omega[p_2]}_2$, the first term in the estimate of Theorem~\ref{thm:bl}.

\emph{Band-limited data.} Integrating the energy identity in time for $\eps\partial_tu+Tu=0$ shows that $\A^{\rm td}$ is a contraction from $L^2(\R\times\Gamma_-)$ to $L^2(\R\times\Gamma_+)$, whose Fourier transform in time is $\A^\omega$ for real $\omega$. By Plancherel's identity, $\norm{\Delta\A_\varphi}_{2,{\rm td}}\le\sup|\hat\varphi|\sup_{|\omega|\le\omega_{\rm b}}\norm{\Delta\A^\omega}_2$, which bounds the second term. The consequences for $\varpi$ and $\Hol_\alpha$ follow as in the proofs of the stationary theorems. The factor $\log(e/\delta)$ only contributes $C\log(1/\eps)$ to the bounds on $\Hol_\alpha$.

\subsection{Gauge classes}
We next prove Theorem~\ref{thm:gauge}. Chord integrals of the absorption are gauge invariant. Indeed $\int_{\mathcal C} v\cdot\nabla\log\phi=\log\phi(x_1)-\log\phi(x_0)=0$ when $\phi=1$ at the endpoints $x_0$ and $x_1$ of the chord. Hence $\delta_{\mathcal G}(p_1,p_2)\ge R^{-1}|\int_{\mathcal C}(\sigma_{a,1}-\sigma_{a,2})|$ for every chord $\mathcal C$. The measurements depend only on the gauge class, so the factorization and compression arguments are unchanged. Using the family of Lemma~\ref{lem:capacity}(iii) in Theorem~\ref{thm:abstract} gives pairs with $\delta_{\mathcal G}\ge c\delta$, and the capacity exponent $(n-1)/m$ replaces $n/m$.

\subsection{Nonlinear problems}
We finally prove Theorem~\ref{thm:nonlinear}. By assumption, $\A^{\rm nl}_{p_1}(g)-\A^{\rm nl}_{p_2}(g)=(\A^{(j_0)}_{p_1}-\A^{(j_0)}_{p_2})[g^{\otimes j_0}]+\sum_{k>j_0}(\A^{(k)}_{p_1}-\A^{(k)}_{p_2})[g^{\otimes k}]$. For $\norm g\le r\le r_{\rm nl}/2$, the tail is bounded by $\sum_{k>j_0}C\delta(r/r_{\rm nl})^k\le C\delta r_{\rm nl}^{-j_0}r^{j_0}(r/r_{\rm nl})$. In the term of order $j_0$, we replace $P$ and $Q$ by approximants of rank $N$ with bases as in the proof of Theorem~\ref{thm:abstract}. This term is then determined, up to an error $C\delta r^{j_0}(e^{-cN^\beta}+\fl)$, by $N^{j_0+1}$ coefficients of the middle form. The covering argument of Theorem~\ref{thm:abstract}, with $N^{j_0+1+\beta}=c\delta^{-\bar n/m}$, gives the result.

\subsection{Stability above the beam width}\label{sec:pencil}
We prove Theorem~\ref{thm:pbstab}.
Let $\Ll=\mathsf D(-\Delta_{S^{n-1}})^s$ with constant $\mathsf D\le R^{-1}$. Let $(X_t,V_t)$ be the kinetic process with $\dd X_t=V_t\dd t$, where $V$ is the Brownian motion on $S^{n-1}$ with generator $\mathsf D\Delta_{S^{n-1}}$ when $s=1$, and the jump process on $S^{n-1}$ with generator $-\mathsf D(-\Delta_{S^{n-1}})^s$, obtained from it by subordination, when $s<1$. Let $\ex$ be the exit time from $\Omega$. By Lemma~\ref{lem:FK} in Appendix~\ref{app:FK}, the albedo operator admits the Feynman--Kac representation
\begin{equation}\label{eq:FK}
\int_{\Gamma_+}(\A g)h\dd\xi=\int_{\Gamma_-}g(x,v)\,\mathbb E_{(x,v)}\Big[h(X_{\ex},V_{\ex})\,e^{-\int_0^{\ex}\sigma_a(X_t)\dd t}\Big]\dd\xi(x,v) .
\end{equation}

The proof rests on the concentration of the process along straight lines over path lengths of order $R$.

\begin{lemma}\label{lem:conc}
For $(X_t,V_t)$ started at $(x_0,v_0)$, $r>0$ and $\mathsf Dt_1\le2$,
\[
\mathbb P\Big(\sup_{t\le t_1}|X_t-x_0-tv_0|\ge r\Big)+\mathbb P\Big(\sup_{t\le t_1}|V_t-v_0|\ge r/t_1\Big)\le\Phi_s(r/W_{t_1}),
\]
where $\Phi_s(a):=Ce^{-ca^2}$ for $s=1$ and $\Phi_s(a)=Ca^{-2s}$ for $s<1$.
\end{lemma}

\begin{proof}
Since $|X_t-x_0-tv_0|\le t\sup_{t'\le t}|V_{t'}-v_0|$, it suffices to bound $\mathbb P(\sup_{t\le t_1}|V_t-v_0|\ge a)$ with $a=r/t_1\le2$. For $s=1$, we write $V_t-v_0$, as a process in $\R^n$, as the sum of a martingale with quadratic variation at most $2\mathsf Dt_1$ and of a drift bounded by $(n-1)\mathsf Dt_1$. If $a\ge2(n-1)\mathsf Dt_1$, the drift is at most $a/2$, and the exponential martingale inequality gives the bound $Ce^{-ca^2/(\mathsf Dt_1)}=Ce^{-c(r/W_{t_1})^2}$. Otherwise $(r/W_{t_1})^2=a^2/(\mathsf Dt_1)\le4(n-1)^2\mathsf Dt_1\le8(n-1)^2$, and the bound holds trivially for $C\ge e^{8c(n-1)^2}$. For $s<1$, we split the jumps of $V$ at size $a/2$. Jumps larger than $a/2$ occur before $t_1$ with probability at most $C\mathsf Dt_1a^{-2s}$. The process of the remaining jumps is a martingale with variance at most $C\mathsf Dt_1a^{2-2s}$ plus a drift bounded by $C\mathsf Dt_1a^{2-2s}$, so Doob's and Chebyshev's inequalities give the same bound when $\mathsf Dt_1a^{-2s}\le c$, and the bound is trivial otherwise. Since $\mathsf Dt_1a^{-2s}=(W_{t_1}/r)^{2s}$, the result follows.
\end{proof}

\begin{proof}[Proof of Theorem~\ref{thm:pbstab}]
Chords that do not meet $K$ carry no information and satisfy the bound trivially. Fix a chord $\mathcal C$ of $\Omega$ meeting $K$, from $x_0$ to $x_1$, with direction $v_0$. Since $\mathcal C$ meets $K$, $|\mathcal C|\ge2d_K$, and since $\Omega$ is strongly convex, $\mathcal C$ crosses $\partial \Omega$ at angles bounded below in terms of $d_K$. Let $g$ be a nonnegative function on $\Gamma_-$ supported in $\{|x-x_0|\le r,\ |v-v_0|\le r/R\}$, with $\norm g_{L^1}=1$. Let $h$ be the indicator function of the $Cr$-neighbourhood of $x_1$ times the $(2r/R)$-neighbourhood of $v_0$. Then $|\int((\A_1-\A_2)g)h\dd\xi|\le\opn{\A_1-\A_2}$.

Let $\mathcal O$ be the event that $|X_t-X_0-tV_0|\le r$ and $|V_t-V_0|\le r/(2R)$ for all $t\le2R$. On $\mathcal O$, since $|X_0-x_0|\le r$ and $|V_0-v_0|\le r/R$, the path remains in the $3r$-tube around $\mathcal C$ and exits, at a time at most $|\mathcal C|+Cr\le2R$, in the support of $h$, for $C$ large enough. Since $\sigma_{a,j}$ has Lipschitz constant at most $2M$, it also satisfies $|\int_0^{\ex}\sigma_{a,j}(X_t)\dd t-\int_{\mathcal C}\sigma_{a,j}|\le CMr$. By Lemma~\ref{lem:conc} with $t_1=2R$, for which $\mathsf Dt_1\le2$ and $W_{2R}\le CW_{\mathsf D}$, the complement of $\mathcal O$ has probability at most $2\Phi_s(cr/W_{\mathsf D})$ uniformly over the support of $g$. Hence, by \eqref{eq:FK},
\[
\int_{\Gamma_+}((\A_1-\A_2)g)h\dd\xi=e^{-\int_{\mathcal C}\sigma_{a,2}}\big(e^{-\int_{\mathcal C}(\sigma_{a,1}-\sigma_{a,2})}-1\big)+O\big(Mr+\Phi_s(r/W_{\mathsf D})\big).
\]
Since $e^{-\int_{\mathcal C}\sigma_{a,2}}\ge e^{-CR}$ and $|\int_{\mathcal C}(\sigma_{a,1}-\sigma_{a,2})|\le C|e^{-\int_{\mathcal C}(\sigma_{a,1}-\sigma_{a,2})}-1|$ on the a priori class, the bound on chord integrals follows by taking $r=W_{\mathsf D}(C\log(R/W_{\mathsf D}))^{1/2}$ for $s=1$, and $r=R(W_{\mathsf D}/R)^{2s/(1+2s)}$ for $s<1$. In both cases, $\Phi_s(r/W_{\mathsf D})\le Cr/R$. The bound on $\norm{\sigma_{a,1}-\sigma_{a,2}}_\infty$ follows from the stability of the X-ray transform and interpolation, as in Proposition~\ref{prop:chord}.
\end{proof}

\section{Constant isotropic scattering}\label{sec:const}

In this section, we prove Theorems~\ref{thm:iso}, \ref{thm:isobl} and \ref{thm:td} and Corollaries~\ref{cor:bracket} and \ref{cor:twophoton}. The exact analysis of sections~\ref{sec:model}--\ref{sec:tdunl} is needed for data with unlimited bandwidth. The explicit rates, the compression in $L^1$ and $L^\infty$ uniformly in $\eps$, and the derivatives in the frequency are obtained along the way. Sections~\ref{sec:model}--\ref{sec:isocomp} contain the common tools, and section~\ref{sec:stat} the stationary case, including two-photon absorption. Time-resolved data are treated in sections~\ref{sec:tharm}--\ref{sec:upper}, with the space-time symbol analysis of Appendix~\ref{app:stsymbol}. Here $\Ll=\Sigma(I-\avg\cdot)$ with $\Sigma=\sigma_s/\eps$, the background absorption vanishes, and the unknown is $\sa\in\Sc_+$, or $\sigma_b$ in Corollary~\ref{cor:twophoton}. The constants $c,C,\delta_0$ depend on $n,m,M,K,\Omega,\sigma_s$, on $\kappa$, and, where present, on $\omega_{\rm b}$ and on $\varphi$, but not on $\eps$ or $\delta$. For $\kappa<\sigma_s\dmax$ (respectively $\kappa<\varsigma_n\sigma_s\dmax$) we use, instead of $K_*$, a closed ball $K_\kappa\subset\operatorname{int}K$ whose depth $d_{K_\kappa}$ is close enough to $\dmax$. This is legitimate since Lemma~\ref{lem:capacity} applies in $K_\kappa$.

\subsection{Model, factorization and uniform estimates}\label{sec:model}
This subsection introduces the time-harmonic and time-dependent problems, compares the corresponding measurements (Proposition~\ref{prop:hierarchy}), factors their differences through interior traces (Proposition~\ref{prop:factor}), and bounds the solution operators uniformly in $\eps$ (Lemmas~\ref{lem:real} and \ref{lem:complex}). For $\omega\in\C$ and $\Sigma=\sigma_s/\eps$, let $\Sigma_\omega:=\Sigma-i\eps\omega$ and
\[
T^\omega u=v\cdot\nabla u+(\Sigma_\omega+\eps\sa)u-\Sigma\avg u,\qquad T^{\omega*}w=-v\cdot\nabla w+(\Sigma_\omega+\eps\sa)w-\Sigma\avg w .
\]
The time-harmonic albedo operator is $\A^\omega[\sa]g=u|_{\Gamma_+}$, where $T^\omega u=0$ and $u|_{\Gamma_-}=g$. The time-dependent problem is $\mathbb T u=\eps\partial_tu+T^0u=0$. With $\hat g(\omega)=\int e^{i\omega t}g\dd t$, one has $\widehat{\A^{\rm td}g}(\omega)=\A^\omega\hat g(\omega)$ for $\operatorname{Im}\omega\ge-\omega_*$, with $\omega_*$ defined in \eqref{eq:omegastar} below (Lemma~\ref{lem:complex}). Green's identity \eqref{eq:green} holds for $T^\omega$ and $T^{\omega*}$ with the bilinear pairing. Well-posedness in $L^1$ and $L^\infty$ and the validity of \eqref{eq:green} by density are classical \cite{DL93,CS96,CS99,BJ08,BJ10}.

\begin{proposition}[hierarchy]\label{prop:hierarchy}
(i) If $\A_{\mathcal M}[\sa]=\mathcal M\A_\circ[\sa]\mathcal E$ with bounded $\mathcal E,\mathcal M$, where $\A_\circ$ is any of the albedo operators above, then $\norm{\Delta\A_{\mathcal M}}\le\norm{\mathcal M}\norm{\mathcal E}\,\norm{\Delta\A_\circ}$. (ii) $\norm{\Delta\A^\omega}_*\le\optd{\Delta\A^{\rm td}}$ for $\omega\in\R$, and $\opn{\Delta\A}\le|\hat\varphi(0)|^{-1}\optd{\Delta\A_\varphi}$ if $\hat\varphi(0)\ne0$.
\end{proposition}

\begin{proof}
(i) is immediate. For (ii), let $g=\psi\otimes g'$ with $0\le\psi\in L^1(\R)$ and $\int\psi=1$. Integrating in time against $e^{i\omega t}$, which is legitimate by Lemma~\ref{lem:complex}, gives $|\hat\psi(\omega)|\norm{\Delta\A^\omega g'}_{L^1}\le\norm{\Delta\A^{\rm td}g}_{L^1}$. Letting $\psi$ concentrate at $t=0$, so that $\hat\psi(\omega)\to1$, gives the first bound. Also $\int_\R\A_\varphi g\dd t=\hat\varphi(0)\A\int g\dd t$.
\end{proof}

Part (i) covers angular averaging, isotropic sources, currents, partial data, time gating, and $\A_\varphi$, with $\norm{\mathcal M}=\norm\varphi_{L^1}$.

For $|\operatorname{Im}\omega|\le\omega_*/2$, let $P^\omega g=u^\omega_g|_{K\times V}$ and $Q^\omega h=w^\omega_h|_{K\times V}$ be the interior traces of the background solutions, and
\[
\Nn^\omega_{\sa}\phi=\big(-\eps\sa\phi+\eps^2\sa(T^{\omega*})^{-1}(\sa\phi)\big)\big|_{K\times V}.
\]

\begin{proposition}\label{prop:factor}
$\int_{\Gamma_+}((\A^\omega[\sa]-\A^\omega[0])g)h\dd\xi=\pairK{P^\omega g}{\Nn^\omega_{\sa}Q^\omega h}$. With $C_\Nn'=(1+2C_{\rm vol}M)^2$,
\begin{gather*}
\norm{\Nn^\omega_{\sa}}_{L^\infty\to L^\infty}\le\eps MC_\Nn',\qquad \norm{\Nn^\omega_{\tilde\sigma_{a,1}}-\Nn^\omega_{\tilde\sigma_{a,2}}}\le\eps C_\Nn'\norm{\tilde\sigma_{a,1}-\tilde\sigma_{a,2}}_\infty,\\ \norm{P^\omega}_{L^1\to L^1}\le2C_{\rm in},\qquad \norm{Q^\omega}_{L^\infty\to L^\infty}\le C_{\rm out} .
\end{gather*}
All these maps are holomorphic in $\omega$. Consequently, for $\tilde\sigma_{a,j}\in\Sc_+$, $\norm{\A^\omega[\tilde\sigma_{a,1}]-\A^\omega[\tilde\sigma_{a,2}]}_*\le C\eps\norm{\tilde\sigma_{a,1}-\tilde\sigma_{a,2}}_\infty$.
\end{proposition}

\begin{proof}
This is Proposition~\ref{prop:fact} with $B=\eps\sa$ and $G_B=2C_{\rm vol}/\eps$, which bounds $(T^{\omega*})^{-1}$ by Lemma~\ref{lem:complex}. The bounds on $P^\omega$ and $Q^\omega$ are those of Lemma~\ref{lem:complex}.
\end{proof}

It remains to state and prove Lemma~\ref{lem:complex}, which relies on Lemma~\ref{lem:real}. These uniform bounds concern real problems with a small negative shift $\eps\omega_i$ and, by domination, complex frequencies. The shift is limited by the constant $\omega_*$ of \eqref{eq:omegastar} below, which is a decay rate in time of the time-dependent problem, uniform in $\eps$. It makes $\A^\omega$ holomorphic in a strip below the real axis, gives the Fourier relation between $\A^{\rm td}$ and $\A^\omega$, and controls the time horizons of section~\ref{sec:tdunl}. For a ball of radius $R_0$, \eqref{eq:omegastar} gives $\omega_*=1/(4(\sigma_sR_0^2+2R_0))$, of the order of the diffusive decay rate $(n\sigma_sR_0^2)^{-1}$ when $\sigma_sR_0$ is large, and of the inverse crossing time otherwise.

Let $\varphi_\Omega:=1-\mathrm j_\Omega^2$, where $\mathrm j_\Omega(x):=\inf\{t>0:\ x\in x_0+t(\Omega-x_0)\}$ is the Minkowski gauge of $\Omega$ about an interior point $x_0$. Then $\varphi_\Omega\in C^{1,1}(\overline \Omega)$, $\varphi_\Omega=0$ on $\partial \Omega$, and $-\nabla^2\varphi_\Omega\ge c_{\rm cv}I$ a.e. for some $c_{\rm cv}>0$. Set
\begin{equation}\label{eq:omegastar}
\begin{gathered}
C_{\rm vol}=\tfrac{\sigma_sR^2}2+2R,\quad C_{\rm in}=\frac{2\sup|\nabla\varphi_\Omega|}{c_{\rm cv}},\quad C_{\rm out}=1+\sup\varphi_\Omega+\frac{2\sup|\nabla\varphi_\Omega|}{\sigma_s},\\ \omega_*=\min\Big\{\frac1{\sigma_sR^2+4R},\frac{c_{\rm cv}}{2\sigma_s\sup\varphi_\Omega+4\sup|\nabla\varphi_\Omega|},\frac{c_{\rm cv}}{\sigma_sC_{\rm out}}\Big\}.
\end{gathered}
\end{equation}

\begin{lemma}[real problems with a small negative shift]\label{lem:real}
Let $\sa\ge0$, $0\le\omega_i\le\omega_*$, and $T_{\omega_i}:=T^0-\eps\omega_i$, with adjoint $T^*_{\omega_i}$. For all $\eps\in(0,1]$ these problems are uniquely solvable, positivity preserving, and satisfy (i) $\norm{T_{\omega_i}^{-1}f}_\infty\le2C_{\rm vol}\eps^{-1}\norm f_\infty$, and by duality the same bound holds on $L^1$; (ii) $\norm u_{L^1(\Omega\times V)}\le2C_{\rm in}\norm g_{L^1(\Gamma_-)}$ for $T_{\omega_i}u=0$, $u|_{\Gamma_-}=g$; (iii) $|w|\le C_{\rm out}\norm h_\infty$ for $T^*_{\omega_i}w=0$, $w|_{\Gamma_+}=h$. The same holds for the time-dependent problems, with weights $e^{\pm\omega_it}$, uniformly in time.
\end{lemma}

\begin{proof}
\emph{Supersolutions.} For a concave function $q\in C^{1,1}(\overline\Omega)$ and a constant $c_q$, let $\mathsf Y=q-\frac\eps{\sigma_s}v\cdot\nabla q+c_q$ and $\mathsf Y^*=q+\frac\eps{\sigma_s}v\cdot\nabla q+c_q$. Since $q$ and $c_q$ do not depend on $v$ and $\avg v=0$, we have $\Sigma(\mathsf Y-\avg{\mathsf Y})=-v\cdot\nabla q$, which cancels the first-order part of $v\cdot\nabla\mathsf Y$. Hence, if $\mathsf Y\ge0$ and $\mathsf Y^*\ge0$,
\[
T^0\mathsf Y\ge-\frac\eps{\sigma_s}v^\top\nabla^2q\,v,\qquad T^{0*}\mathsf Y^*\ge-\frac\eps{\sigma_s}v^\top\nabla^2q\,v ,
\]
the absorption term $\eps\sa\mathsf Y\ge0$ being dropped. If moreover $T_{\omega_i}\mathsf Y\ge|f|$ in $\Omega\times V$ and $\mathsf Y\ge0$ on $\Gamma_-$, the partial sums of the Neumann series $\sum_k(\eps\omega_i)^k(T^0)^{-k-1}|f|$ are bounded by $\mathsf Y$, by induction and the positivity of $(T^0)^{-1}$. The series therefore converges, $T_{\omega_i}$ is uniquely solvable and positivity preserving, and $|T_{\omega_i}^{-1}f|\le\mathsf Y$. The same holds for $T^*_{\omega_i}$ and $\mathsf Y^*$, with $\Gamma_+$ in place of $\Gamma_-$.

\emph{Proof of (i).} Take $q=A(R^2-|x-x_0|^2)$ and $c_q=2A\eps R/\sigma_s$, so that $\mathsf Y_1:=\mathsf Y\ge q\ge0$, $\mathsf Y_1\le A(R^2+4R/\sigma_s)$ for $\eps\le1$, and $-\frac\eps{\sigma_s}v^\top\nabla^2q\,v=2A\eps/\sigma_s$. The first condition in \eqref{eq:omegastar} gives $\eps\omega_i\mathsf Y_1\le A\eps/\sigma_s$, so that $T_{\omega_i}\mathsf Y_1\ge A\eps/\sigma_s$. With $A=\sigma_s\norm f_\infty/\eps$, this gives $|T^{-1}_{\omega_i}f|\le\mathsf Y_1\le\eps^{-1}(\sigma_sR^2+4R)\norm f_\infty=2C_{\rm vol}\eps^{-1}\norm f_\infty$. The bound on $L^1$ follows by duality.

\emph{Proof of (ii).} By Green's identity, $\int u\phi=\int_{\Gamma_-}g\,w_\phi\dd\xi$, where $T^*_{\omega_i}w_\phi=\phi$ and $w_\phi|_{\Gamma_+}=0$, so that it suffices to bound $w_\phi$ on $\Gamma_-$ by $2C_{\rm in}\norm\phi_\infty$. Take $q=\frac{\sigma_s\norm\phi_\infty}{\eps c_{\rm cv}}\varphi_\Omega$ and $c_q=\frac\eps{\sigma_s}\sup|\nabla q|$, so that $\mathsf Y_2:=\mathsf Y^*\ge q\ge0$ and $-\frac\eps{\sigma_s}v^\top\nabla^2q\,v\ge\norm\phi_\infty$. The second condition in \eqref{eq:omegastar} gives $\eps\omega_i\mathsf Y_2\le\frac12\norm\phi_\infty$, so that $T^*_{\omega_i}(2\mathsf Y_2)\ge\norm\phi_\infty\ge|\phi|$, and $|w_\phi|\le2\mathsf Y_2$. On $\partial\Omega$, $q=0$ and $\mathsf Y_2\le\frac{2\eps}{\sigma_s}\sup|\nabla q|=C_{\rm in}\norm\phi_\infty$.

\emph{Proof of (iii).} Take $q=\varphi_\Omega$ and $c_q=1+\frac\eps{\sigma_s}\sup|\nabla\varphi_\Omega|$, so that $\mathsf Y_3:=\mathsf Y^*$ satisfies $1\le\mathsf Y_3\le C_{\rm out}$ and $T^{0*}\mathsf Y_3\ge\eps c_{\rm cv}/\sigma_s$. The third condition in \eqref{eq:omegastar} gives $\eps\omega_i\mathsf Y_3\le\eps c_{\rm cv}/\sigma_s$, so that $T^*_{\omega_i}\mathsf Y_3\ge0$, and $\norm h_\infty\mathsf Y_3\ge|h|$ on $\Gamma_+$. Hence $|w|\le\norm h_\infty\mathsf Y_3\le C_{\rm out}\norm h_\infty$.

\emph{Time-dependent problems.} Since $\mathbb T(e^{-\omega_it}\mathsf Y)=e^{-\omega_it}T_{\omega_i}\mathsf Y$, the functions $e^{\mp\omega_it}\mathsf Y$ are supersolutions of the time-dependent problems with the corresponding weights, and comparison holds because these problems are of Volterra type in $t$.
\end{proof}

Lemma~\ref{lem:real} extends to complex frequencies by domination.

\begin{lemma}[domination and analyticity]\label{lem:complex}
Let $\operatorname{Im}\omega\ge-\omega_*$ and $\omega_i=\max\{0,-\operatorname{Im}\omega\}$. Solutions of $T^\omega u=f$, $u|_{\Gamma_-}=g$ satisfy $|u|\le T_{\omega_i}^{-1}(|f|,|g|)$ pointwise, and similarly for the adjoint. Hence Lemma~\ref{lem:real}(i)--(iii) hold for $T^\omega$. Moreover $\omega\mapsto\A^\omega[\sa]$ and the solution maps are holomorphic on $\{\operatorname{Im}\omega>-\omega_*\}$, and for $g\in L^1$ supported in $t\ge0$ one has $\int e^{i\omega t}\A^{\rm td}g\dd t=\A^\omega\hat g(\omega)$.
\end{lemma}

\begin{proof}
In the mild form, i.e., the integral equation obtained by integrating along characteristics, the kernels of $T^\omega$ have modulus at most those of $T_{\omega_i}$. Holomorphy follows from the locally uniformly convergent Neumann series, and the Fourier identity from the exponential decay in Lemma~\ref{lem:real}.
\end{proof}

\subsection{Interior structure and compression}\label{sec:isocomp}
This subsection proves the compression estimate for the interior traces on the deep ball $K_\kappa$, Proposition~\ref{prop:rank}, in three steps. First, the angular average $\rho^\omega_g$ of the background solution solves an integral equation whose symbol is analysed exactly: up to a kernel localized at the scale of the mean free path, its inverse is the resolvent of $-\Delta+\mathsf y$, with $\mathsf y=0$ for $\omega=0$. Second, Theorem~\ref{thm:harm} deduces that, at a given depth, $\rho^\omega_g$ coincides with a solution of $(-\Delta+\mathsf y)\phi=0$ up to an error of the size of the uncollided density at that depth. Third, the traces on $K_\kappa$ are integrals of $\rho^\omega_g$ along characteristics over depth slabs; on each slab, $\rho^\omega_g$ is replaced by such a solution, and then by Taylor or harmonic approximants (Lemmas~\ref{lem:harmw} and \ref{lem:taylorw}).

\emph{The integral equation.} Let $\rho^\omega_g:=\avg{u^\omega_g}$ for the background solution, and let $u^{(0),\omega}_g$ be the uncollided solution, $v\cdot\nabla u+\Sigma_\omega u=0$ with $u=g$ on $\Gamma_-$, with average $\rho^{(0),\omega}_g$. Averaging the mild form gives the integral equation \cite{DL93}
\begin{equation}\label{eq:peierls}
\rho^\omega_g=\mathsf k^\omega*(\mathbf1_\Omega\rho^\omega_g)+\rho^{(0),\omega}_g,\qquad \mathsf k^\omega(x)=\frac{\Sigma\,e^{-\Sigma_\omega|x|}}{|S^{n-1}||x|^{n-1}}.
\end{equation}
For $\omega_i=\max\{0,-\operatorname{Im}\omega\}$ we have $|\mathsf k^\omega|\le\mathsf k^0e^{\eps\omega_i|x|}$ and $\int_{|x|\ge r}|\mathsf k^\omega|\le2e^{-(\Sigma-\eps\omega_i)r}$ when $\eps\omega_i\le\Sigma/2$. Since $\dd x\dd v=\dd t\dd\xi$ along characteristics, $\mathsf p_g(r):=\norm{\rho^{(0),\omega}_g}_{L^1(\{d\ge r\})}\le(\Sigma-\eps\omega_i)^{-1}e^{-(\Sigma-\eps\omega_i)r}\norm g_1$. For the adjoint, $|\rho^{(0),\omega*}_h(x)|\le e^{-(\Sigma-\eps\omega_i)d(x)}\norm h_\infty$. Finally $\norm{\rho^\omega_g}_{L^1(\Omega)}\le2C_{\rm in}\norm g_1$ and $|\rho^{\omega*}_h|\le C_{\rm out}\norm h_\infty$.

\emph{Its symbol.} The Fourier transform of $\mathsf k^\omega$ is expressed in Appendix~\ref{app:stat} through the function $\mathfrak G(\mathsf z)=\int\dd\pi_1(r)/(1+\mathsf zr)$, where $\pi_1$ is the law of $v_1^2$. With $q=i\eps^2\omega/\sigma_s$, so that $\Sigma_\omega=\Sigma(1-q)$, Lemma~\ref{lem:qfactor} provides, for $|q|\le q_1$, a simple root $\mathsf z_q=nq+O(q^2)$ of the symbol, a residue $\mathsf A_q$ with $\mathsf A_0=n$, and a remainder symbol $\mathfrak R_q$. For real $\zeta$ with $\zeta\cdot\zeta+\mathsf y\ne0$,
\begin{equation}\label{eq:resolvent}
\frac1{1-\widehat{\mathsf k^\omega}(\zeta)}=1+\frac{\mathsf A_q\Sigma_\omega^2}{\zeta\cdot\zeta+\mathsf y}+\mathfrak R_q\Big(\frac{\zeta\cdot\zeta}{\Sigma_\omega^2}\Big),\qquad \mathsf y=\mathsf y(\omega):=-\Sigma_\omega^2\mathsf z_q=-in\sigma_s\omega+O(\eps^2\omega^2).
\end{equation}
For $\omega=0$, $q=0$, $\mathsf y=0$ and $\mathsf A_0=n$. The diffusion approximation is thus exact in the interior, up to a kernel localized at the scale of the mean free path. For a band $|\operatorname{Re}\omega|\le\omega_{\rm b}+\omega_*/2$, $|\operatorname{Im}\omega|\le\omega_*/2$ we have $|q|\le q_1$ and $\eps\omega_*\le\Sigma/2$ as soon as $\eps\le\eps_0(\omega_{\rm b})=\min\{(q_1\sigma_s/(\omega_{\rm b}+\omega_*))^{1/2},(\sigma_s/(2\omega_*))^{1/2},1\}$. By Lemma~\ref{lem:kernel}, the kernel $\mathfrak r^\omega_\eps(x)=\Sigma^n\mathfrak r_q(\Sigma x)$ with Fourier transform $\mathfrak R_q(\zeta\cdot\zeta/\Sigma_\omega^2)$ satisfies $|\mathfrak r_q(y)|\le C\min\{|y|^{1-n},|y|^{-n-1}\}e^{-\varsigma'|y|}$ for every $\varsigma'<1$.

\emph{Notation.} Let $\mathsf F_{\mathsf y}=\sum_{k\ge0}(-\mathsf y)^k\mathsf F_{k+1}$, where $\mathsf F_k$ are the polyharmonic fundamental solutions, normalized so that $-\Delta\mathsf F_{k+1}=\mathsf F_k$ and $\mathsf F_0=\delta_0$ \cite{ACL83}. Then $\mathsf F_{\mathsf y}$ is entire in $\mathsf y$, satisfies $(-\Delta+\mathsf y)\mathsf F_{\mathsf y}=\delta_0$, and $\sup_{|\mathsf y|\le\mathsf y_0}\norm{\mathsf F_{\mathsf y}}_{L^1(B_{2R})}<\infty$. For a compact set $F$ write $F^r:=\{\operatorname{dist}(\cdot,F)\le r\}$ and $d_F:=\min_Fd$.

\begin{theorem}[graded interior structure]\label{thm:harm}
Let $F\subset \Omega$ be compact, $r_0>0$ with $F^{2r_0}\subset \Omega$, and $\varsigma\in(0,1)$, the decay rate of the remainder kernel in units of $\Sigma$. Let $\omega$ be in the band and $\eps\le\eps_0(\omega_{\rm b})$. For $\omega=0$, any $\eps\le1$ is allowed. There are linear maps $g\mapsto\rho^{F,\omega}_g$ and $h\mapsto\rho^{F,\omega*}_h$, holomorphic in $\omega$, into solutions of $(-\Delta+\mathsf y)\phi=0$ on $\operatorname{int}F^{r_0}$ (harmonic if $\omega=0$), such that
\begin{align*}
&\norm{\rho^{F,\omega}_g}_{L^\infty(F^{r_0/2})}\le C\norm g_1, &&\norm{\rho^\omega_g-\rho^{F,\omega}_g}_{L^1(F)}\le C\eps^{-2}e^{-\varsigma\sigma_s(d_F-r_0)/\eps}\norm g_1,\\
&\norm{\rho^{F,\omega*}_h}_{L^\infty(F^{r_0/2})}\le C\norm h_\infty, &&\norm{\rho^{\omega*}_h-\rho^{F,\omega*}_h}_{L^\infty(F)}\le C\eps^{-2}e^{-\varsigma\sigma_s(d_F-r_0)/\eps}\norm h_\infty .
\end{align*}
\end{theorem}

\begin{proof}
\emph{Inversion.} Let $f=(1-\mathsf k^\omega*)(\mathbf1_\Omega\rho^\omega_g)$. By \eqref{eq:peierls}, $f=\mathbf1_\Omega\rho^{(0),\omega}_g+f_{\rm ext}$, where $f_{\rm ext}=-\mathbf1_{\Omega^c}\mathsf k^\omega*(\mathbf1_\Omega\rho^\omega_g)$ is supported outside $\Omega$ and has mass at most $4C_{\rm in}\norm g_1$. Since $(1-\widehat{\mathsf k^\omega})/(\zeta\cdot\zeta+\mathsf y)$ is bounded (Lemma~\ref{lem:qfactor}), the function
\[
\Psi:=\F^{-1}\big[\mathsf A_q\Sigma_\omega^2(\zeta\cdot\zeta+\mathsf y)^{-1}\hat f\big]
\]
is tempered and satisfies $(-\Delta+\mathsf y)\Psi=\mathsf A_q\Sigma_\omega^2f$, and \eqref{eq:resolvent} gives $\mathbf1_\Omega\rho^\omega_g=f+\Psi+\mathfrak r^\omega_\eps*f$.

\emph{Splitting.} Let $f_{\rm near}:=f\mathbf1_{F^{r_0}}=\rho^{(0),\omega}_g\mathbf1_{F^{r_0}}$, $\Psi_{\rm near}:=\mathsf A_q\Sigma_\omega^2\,\mathsf F_{\mathsf y}*f_{\rm near}$, and $\rho^{F,\omega}_g=\Psi-\Psi_{\rm near}$. The latter solves $(-\Delta+\mathsf y)\phi=0$ in $\operatorname{int}F^{r_0}$.

\emph{Error on $F$.} On $F$, $\rho^\omega_g-\rho^{F,\omega}_g=f_{\rm near}+\mathfrak r^\omega_\eps*f+\Psi_{\rm near}$. The term $f_{\rm near}$ and the term $\Psi_{\rm near}$, of size $\le C\Sigma^2\norm{f_{\rm near}}_1$, are bounded by $C\Sigma e^{-(\Sigma-\eps\omega_i)(d_F-r_0)}\norm g_1$ because $d\ge d_F-r_0$ on $F^{r_0}$. For the convolution, $|\mathfrak r^\omega_\eps(x)|\le C\Sigma r_0^{1-n}e^{-\varsigma'\Sigma|x|}$ for $|x|\ge r_0$. For $y\in F$ and $y'\notin F^{r_0}$ we have $|y-y'|\ge\max\{r_0,d(y)-d(y')\}$, with $d(y')\le0$ outside $\Omega$. Hence $e^{-\varsigma'\Sigma|y-y'|}\le e^{-\varsigma'\Sigma(d(y)-d(y'))^+}$. Summing over the depth distribution of $|\rho^{(0),\omega}_g|$ (integrating in depth against $\mathsf p_g$),
\begin{multline*}
\int e^{-\varsigma'\Sigma(d(y)-d(y'))^+}\dd|\rho^{(0),\omega}_g|(y')\le\mathsf p_g(d(y))+\int_0^{d(y)}\varsigma'\Sigma e^{-\varsigma'\Sigma(d(y)-r)}\mathsf p_g(r)\dd r\\\le C_{\varsigma'}\Sigma^{-1}e^{-\varsigma'\Sigma d(y)}\norm g_1 ,
\end{multline*}
and $f_{\rm ext}$ contributes at most $4C_{\rm in}e^{-\varsigma'\Sigma d(y)}\norm g_1$. The last integral is bounded as stated when $\varsigma'\Sigma<\Sigma-\eps\omega_i$, which holds for $\eps^2\omega_*<(1-\varsigma')\sigma_s$. For the remaining $\eps\le\eps_0$, all terms are bounded by $C\norm g_1$, and the estimate holds after enlarging $C$. The part of $f$ inside $F^{r_0}$ contributes $\norm{\mathfrak r_q}_1\norm{f_{\rm near}}_1$. Altogether the error is at most $C\Sigma^2e^{-\varsigma''\Sigma(d_F-r_0)}\norm g_1$. We rename $\varsigma''$ as $\varsigma$.

\emph{Bound on $F^{r_0/2}$.} On $F^{r_0}$, $\rho^{F,\omega}_g=\rho^\omega_g-f-\mathfrak r^\omega_\eps*f-\Psi_{\rm near}$, which is bounded in $L^1(F^{r_0})$ by $C\norm g_1$. Solutions of $(-\Delta+\mathsf y)\phi=0$ lift to harmonic functions $\phi(x)\cos(\sqrt{\mathsf y}\,x_{n+1})$ in $n+1$ variables. The mean-value property on $(n+1)$-balls of radius $r_0/2$ then gives the $L^\infty(F^{r_0/2})$ bound.

\emph{Holomorphy and the adjoint.} All ingredients ($\rho^\omega_g$, $\mathsf k^\omega$, $\mathsf A_q$, $\Sigma_\omega$, $\mathsf y$, $\mathsf F_{\mathsf y}$, $\mathfrak r_q$) are holomorphic. The adjoint statement is identical, with $L^\infty$ norms and the pointwise bound on $\rho^{(0),\omega*}_h$.
\end{proof}

\emph{Approximation of solutions of $(-\Delta+\mathsf y)\phi=0$.} The next two lemmas provide the approximants used on each slab: harmonic expansions for $\omega=0$, and Taylor expansions with bases independent of $\mathsf y$ for a band of frequencies.

\begin{lemma}[harmonic widths]\label{lem:harmw}
For a compact set $F$ and $r_0>0$ there are $c,C$ and, for each $N$, linear maps $\mathsf T_N$ of rank at most $N$ with $\norm{\phi-\mathsf T_N\phi}_{L^\infty(F)}\le Ce^{-cN^{1/(n-1)}}\norm\phi_{L^\infty(F^{r_0/2})}$ for $\phi$ harmonic on $\operatorname{int}F^{r_0}$.
\end{lemma}

\begin{proof}
Truncate zonal-harmonic Poisson expansions on balls of radius $r_0/10$ covering $F$ \cite[Ch.~5]{ABR01}, and glue with a partition of unity. On each ball, the truncation at degree $k$ is a linear map into the harmonic polynomials of degree at most $k$, a space of dimension at most $Ck^{n-1}$, with error $C4^{-k}\norm\phi_{L^\infty(F^{r_0/2})}$. With a fixed number of balls, rank $N$ gives $k\simeq N^{1/(n-1)}$.
\end{proof}

\begin{lemma}[Taylor widths, uniform in $\mathsf y$]\label{lem:taylorw}
For a compact set $F$, $r_0>0$ and $\mathsf y_0>0$ there are balls $B(y_i,r_1)$ covering $F$, a partition of unity $\{\chi_i\}$, and constants such that the following holds. Let $\mathsf b_{i\mathbf a}=\chi_i((x-y_i)/r_1)^{\mathbf a}$ for multi-indices $|\mathbf a|\le j_T$, and $\mathsf c_{i\mathbf a}(\phi)=r_1^{|\mathbf a|}\partial^{\mathbf a}\phi(y_i)/\mathbf a!$. Then for every solution of $(-\Delta+\mathsf y)\phi=0$ on $\operatorname{int}F^{r_0}$ with $|\mathsf y|\le\mathsf y_0$,
\[
|\mathsf c_{i\mathbf a}(\phi)|\le C2^{-|\mathbf a|}\norm\phi_{L^\infty(F^{r_0/2})},\qquad \Big\|\phi-\sum_{i,|\mathbf a|\le j_T}\mathsf c_{i\mathbf a}(\phi)\mathsf b_{i\mathbf a}\Big\|_{L^\infty(F)}\le C2^{-j_T}\norm\phi_{L^\infty(F^{r_0/2})}.
\]
The functions $\mathsf b_{i\mathbf a}$ are independent of $\mathsf y$, satisfy $\norm{\mathsf b_{i\mathbf a}}_\infty\le1$, and their number is $N\le Cj_T^n$.
\end{lemma}

\begin{proof}
Lift $\phi$ to the harmonic function $\phi(x)\cos(\sqrt{\mathsf y}\,x_{n+1})$ on $\operatorname{int}F^{r_0}\times(-r_0,r_0)$, which is bounded by $e^{\sqrt{\mathsf y_0}r_0}\norm\phi_\infty$. Harmonic Cauchy estimates \cite[Ch.~2]{ABR01} give $|\partial^{\mathbf a}\phi(y)|\le C\mathbf a!(C'/r_0)^{|\mathbf a|}\norm\phi_\infty$. Choose $r_1\le r_0/(4C')$, so that $|\mathsf c_{i\mathbf a}(\phi)|\le C4^{-|\mathbf a|}\norm\phi_\infty$, and use Taylor's formula: the remainder on $B(y_i,r_1)$ is at most $\sum_{|\mathbf a|>j_T}|\mathsf c_{i\mathbf a}(\phi)|\le C2^{-j_T}\norm\phi_\infty$. The number of functions $\mathsf b_{i\mathbf a}$ is at most $Cj_T^n$, since the number of balls is fixed.
\end{proof}

\emph{Slab decomposition.} Fix $0<d_0<d_{K_\kappa}$, a slab width $r_w>0$ and a gap $r_0\in(0,d_0/2)$. Let $d_j:=d_0+jr_w$, $j=0,\dots,J-1$, with $d_J\ge R$, and let $\mathcal V_j=\{d_j\le d\le d_{j+1}\}$. For $x\in K_\kappa$ the mild form gives the exact identity
\begin{equation}\label{eq:slab}
\begin{gathered}
u^\omega_g(x,v)=u^{(0),\omega}_g(x,v)+\sum_j\Upsilon^\omega_j\rho^\omega_g(x,v)+\Upsilon^\omega_<\rho^\omega_g(x,v),\\ \Upsilon^\omega_j\phi(x,v)=\int_0^{\tau_-(x,v)}\Sigma e^{-\Sigma_\omega r}\mathbf1_{\mathcal V_j}(x-rv)\phi(x-rv)\dd r,
\end{gathered}
\end{equation}
where $\tau_-(x,v)$ is the distance to $\partial \Omega$ in the direction $-v$ and $\Upsilon^\omega_<$ is the analogous integral over $\{d<d_0\}$. Since $d(x)-d(x-rv)\le r$,
\[
\norm{\Upsilon^\omega_j}_{L^p(\mathcal V_j)\to L^p(K_\kappa\times V)}\le2e^{-(\Sigma-\eps\omega_i)(d_{K_\kappa}-d_{j+1})^+}\qquad(p\in\{1,\infty\}),
\]
$\norm{\Upsilon^\omega_<\rho^\omega_g}_{L^1}\le4C_{\rm in}e^{-(\Sigma-\eps\omega_i)(d_{K_\kappa}-d_0)}\norm g_1$, and $\norm{u^{(0),\omega}_g}_{L^1(K_\kappa\times V)}\le2\Sigma^{-1}e^{-(\Sigma-\eps\omega_i)d_{K_\kappa}}\norm g_1$. The adjoint has the same structure with $x+rv$.

\begin{proposition}[rank-$N$ approximation]\label{prop:rank}
Let $\kappa<\sigma_sd_{K_\kappa}$. Choose $\varsigma,d_0,r_w,r_0$ with $\varsigma\sigma_s(d_{K_\kappa}-r_w-r_0)>\kappa$ and $\sigma_s(d_{K_\kappa}-d_0)>\kappa$, and let $\rho^{(j)}_g:=\rho^{\mathcal V_j,\omega}_g$ (Theorem~\ref{thm:harm} with $F=\mathcal V_j$). Define
\[
P^\omega_{j_T}g=\sum_j\Upsilon^\omega_j\Big(\sum_{i,\mathbf a}\mathsf c^{(j)}_{i\mathbf a}(\rho^{(j)}_g)\,\mathsf b^{(j)}_{i\mathbf a}\Big),
\]
and $Q^\omega_{j_T}$ analogously. These operators are holomorphic in $\omega$, have rank at most $N=JCj_T^n$, and their coefficient functionals are bounded by $C\norm g_1$ (respectively $C\norm h_\infty$). Moreover
\[
\norm{P^\omega-P^\omega_{j_T}}_{L^1\to L^1}+\norm{Q^\omega-Q^\omega_{j_T}}_{L^\infty\to L^\infty}\le C\big(2^{-j_T}+e^{-\kappa/\eps}\big),
\]
uniformly in the band, for $\eps\le\eps_0(\omega_{\rm b})$, and for $\eps\le1$ when $\omega=0$. For $\omega=0$ the harmonic widths of Lemma~\ref{lem:harmw} give rank $N$ with error $C(e^{-cN^{1/(n-1)}}+e^{-\kappa/\eps})$.
\end{proposition}

\begin{proof}
Insert $\rho^\omega_g=\rho^{(j)}_g+(\rho^\omega_g-\rho^{(j)}_g)$ into \eqref{eq:slab} on $\mathcal V_j$. The error from slab $j$ is at most
\[
2e^{-(\Sigma-\eps\omega_i)(d_{K_\kappa}-d_{j+1})^+}\,C\Sigma^2e^{-\varsigma\Sigma(d_j-r_0)}\norm g_1\le C\Sigma^2e^{-\varsigma\Sigma(d_{K_\kappa}-r_w-r_0)}\norm g_1 .
\]
The remaining terms of \eqref{eq:slab} are bounded above. On each slab, Lemma~\ref{lem:taylorw} with the bound of Theorem~\ref{thm:harm} on $\rho^{(j)}_g$ gives an error $C2^{-j_T}\norm g_1$ in $L^\infty(\mathcal V_j)$, which $\Upsilon^\omega_j$ maps boundedly into $L^1(K_\kappa\times V)$, with $Cj_T^n$ functions per slab and $J$ slabs, hence rank at most $JCj_T^n$ (Lemma~\ref{lem:harmw} for $\omega=0$). We absorb $\Sigma^2$ and $J$ into the exponent margin.
\end{proof}

\subsection{Stationary data}\label{sec:stat}
\begin{proof}[Proof of Theorem~\ref{thm:iso}]
By Proposition~\ref{prop:factor}, the measurements have the form \eqref{eq:fact}, with a middle form that is Lipschitz with constant $C_\Nn=C\eps$, and $C_P\le C$. By Proposition~\ref{prop:rank} at $\omega=0$, with the harmonic widths of Lemma~\ref{lem:harmw}, $P^0$ and $Q^0$ satisfy \eqref{eq:widths} in $L^1$ and $L^\infty$ with $\beta=1/(n-1)$ and $\fl=e^{-\kappa/\eps}$, for all $\eps\in(0,1]$. Theorem~\ref{thm:abstract}, with the family $\Sc_\delta$ of Lemma~\ref{lem:capacity}(i) in $K_\kappa$, gives the result, since $\frac nm\frac\beta{2+\beta}=\gamma_{\rm st}$.
\end{proof}

The compression of Proposition~\ref{prop:rank} at $\omega=0$ also gives the following application of Theorem~\ref{thm:nonlinear}.

\begin{corollary}\label{cor:twophoton}
Consider $v\cdot\nabla u+\eps^{-1}\sigma_s\Pi^\perp u+\eps\sigma_b\avg uu=0$ with constant $\sigma_s$, vanishing linear absorption, and unknown $\sigma_b\in\Sc_+$, for incoming data in $L^\infty$ and measurements in $L^1(\Gamma_+,\dd\xi)$. Then there is $r_{\rm nl}>0$ independent of $\eps$ such that Theorem~\ref{thm:nonlinear} holds with $j_0=2$, $\beta=1/(n-1)$, $\gamma_{j_0}=n/(m(3n-2))$, floor $e^{-\kappa/\eps}$ for every $\kappa<\sigma_s\dmax$, and a prefactor $C\eps$.
\end{corollary}

\begin{proof}
Since $|\avg uu-\avg ww|\le(\norm u_\infty+\norm w_\infty)\norm{u-w}_\infty$, the map $u\mapsto u_g-T^{-1}(\eps\sigma_b\avg uu)$ is a contraction on the ball of radius $2r$ of $L^\infty$ when $8G_\infty Mr\eps\le1$, since $\norm{u_g}_\infty\le\norm g_\infty\le r$. Since $G_\infty\le C\eps^{-1}$ by Lemma~\ref{lem:Gbound}(ii), this holds for $r\le r_{\rm nl}$ with $r_{\rm nl}$ independent of $\eps$. The fixed point is a convergent power series in $g$, so that $\A^{\rm nl}_{\sigma_b}$ is analytic on the ball of radius $r_{\rm nl}$, with the bounds $\norm{\A^{(k)}_{\sigma_b}}\le Cr_{\rm nl}^{-k}$ and $\norm{\A^{(k)}_{\sigma_b}-\A^{(k)}_{\sigma_b'}}\le Cr_{\rm nl}^{-k}\norm{\sigma_b-\sigma_b'}_\infty$ required by Theorem~\ref{thm:nonlinear}. The first-order term does not depend on $\sigma_b$, and the second-order term is $\int_{\Gamma_+}\A^{(2)}[g,g]h\dd\xi=-\eps\int\sigma_b\avg{Pg}(Pg)Qh$, a trilinear form in $(Pg,Pg,Qh)$ of norm $O(\eps)$ on $L^\infty$. The reflection $v\mapsto-v$ maps the adjoint problem to the forward one, so that the $L^\infty$ compression of the adjoint traces of Proposition~\ref{prop:rank} (at $\omega=0$, with harmonic widths, $\beta=1/(n-1)$) also applies to $P$ on $L^\infty$. Theorem~\ref{thm:nonlinear} then applies.
\end{proof}

\subsection{Time-harmonic and band-limited data}\label{sec:tharm}
Unlike the bases of section~\ref{sec:proofbl}, the Taylor basis of Lemma~\ref{lem:taylorw} does not depend on $\omega$, so that the $\omega$-derivatives required by Lemma~\ref{lem:bl} below are obtained without loss.

\begin{proof}[Proof of Theorem~\ref{thm:isobl}, time-harmonic part]
Let $\mathcal O_B$ be the Bernstein ellipse with foci $\pm\omega_{\rm b}$ and semi-minor axis $\omega_*/4$, so that $\overline{\mathcal O_B}$ lies in the band, and let $\mathsf B>1$ be its parameter as in section~\ref{sec:proofbl}. By Propositions~\ref{prop:factor} and \ref{prop:rank},
\[
\A^\omega[\sa]-\A^\omega[0]=\mathsf M^\omega(\sa)+\mathrm{Er}^\omega(\sa),\qquad \mathsf M^\omega(\sa)(g,h)=\sum_{I,I'}\mathsf c_I(g,\omega)\,\mathsf c^*_{I'}(h,\omega)\,\mathsf n_{II'}(\sa,\omega),
\]
where $\mathsf n_{II'}(\sa,\omega)=\pairK{\Upsilon^\omega_j\mathsf b_I}{\Nn^\omega_{\sa}\Upsilon^{\omega*}_{j'}\mathsf b_{I'}}$. All quantities are holomorphic on a neighborhood of $\overline{\mathcal O_B}$, with $|\mathsf c_I|\le C\norm g_1$, $|\mathsf c^*_{I'}|\le C\norm h_\infty$ and $|\mathsf n|\le C\eps$.

\emph{Defect.} By Cauchy estimates on discs of radius $\omega_*/8$ around points of $[-\omega_{\rm b},\omega_{\rm b}]$, on $\Sc_\delta$,
\[
\max_{k\le2}\sup_{|\omega|\le\omega_{\rm b}}\norm{\partial^k_\omega\Delta\mathrm{Er}^\omega}_*\le C\eps\delta(2^{-j_T}+e^{-\kappa/\eps}).
\]

\emph{Chebyshev compression in $\omega$.} Let $\mathrm{Ch}_{J_{\rm ch}}$ be the Chebyshev truncation of degree $J_{\rm ch}$ on $[-\omega_{\rm b},\omega_{\rm b}]$, which is linear. For a function holomorphic near $\overline{\mathcal O_B}$ and bounded there by $C_F$, the Chebyshev coefficients are bounded by $2C_F\mathsf B^{-l}$ \cite[Thm.~8.1]{Tre13}. By Markov's inequality for derivatives of polynomials \cite{BE95}, $\max_{k\le2}\sup|\partial^k(F-\mathrm{Ch}_{J_{\rm ch}}F)|\le CC_FJ_{\rm ch}^4\mathsf B^{-J_{\rm ch}}$. We write $\mathsf M^\omega=\mathsf M^\omega_{J_{\rm ch}}+(\mathsf M^\omega-\mathsf M^\omega_{J_{\rm ch}})$, where $\mathsf M^\omega_{J_{\rm ch}}$ uses $\mathrm{Ch}_{J_{\rm ch}}\mathsf n$. The differences $\Delta\mathsf n$ over $\Sc_\delta$ are bounded by $C\eps\delta$ (Proposition~\ref{prop:factor}). Hence the second part contributes at most $C\eps\delta N^2J_{\rm ch}^4\mathsf B^{-J_{\rm ch}}$ to the defect, the $\omega$-derivatives of the $\mathsf c_I$ being controlled by Cauchy estimates.

\emph{Covering.} The truncated family is parametrized by $N^2(J_{\rm ch}+1)$ coefficients in a cube of side $C\eps$. We partition it into cells of side $2\tau_c$ with $\tau_c=\tau_N/(CN^2(J_{\rm ch}+1)^5)$, where $\tau_N=\eps\delta2^{-j_T}$. Within a cell, $\max_{k\le2}\sup\norm{\partial^k\Delta\mathsf M}_*\le2\tau_N$.

\emph{Parameters.} Take $J_{\rm ch}=j_T$ and $N\simeq Jj_T^n$. The logarithm of the number of cells is at most $Cj_T^{2n+1}(j_T+\log1/\delta)$. Choosing $j_T^{2n+2}=c_1\delta^{-n/m}$ with $c_1$ small makes this smaller than $c\delta^{-n/m}$, and $2^{-j_T}=e^{-c\delta^{-\gamma_{\rm bl}}}$. Theorem~\ref{thm:abstract} gives a pair with total error at most $2\tau_N+C\eps\delta(2^{-j_T}+N^2j_T^4\mathsf B^{-j_T}+e^{-\kappa/\eps})\le C\eps\delta(e^{-c\delta^{-\gamma_{\rm bl}}}+e^{-\kappa/\eps})$.
\end{proof}

Band-limited data are controlled in $\optd\cdot$ by the time-harmonic estimates through two derivatives in the frequency.

\begin{lemma}[band-limited data]\label{lem:bl}
If $\operatorname{supp}\hat\varphi\subset[-\omega_{\rm b},\omega_{\rm b}]$, then
\[
\optd{\Delta\A_\varphi}\le C_\varphi\,\omega_{\rm b}\max_{k\le2}\sup_{|\omega|\le\omega_{\rm b}}\norm{\partial^k_\omega\Delta\A^\omega}_* .
\]
\end{lemma}

\begin{proof}
By time-translation invariance, and decomposing $g$ into pieces supported in unit time intervals, it suffices to take $g$ supported in $[0,1]$. Then $\A_\varphi g(t)=\frac1{2\pi}\int e^{-i\omega t}\hat\varphi(\omega)\A^\omega\hat g(\omega)\dd\omega$, with $|\partial^j\hat g(\omega)|\le\norm g_1$ for real $\omega$. For fixed $(x,v)\in\Gamma_+$, integrating by parts twice in $\omega$ gives $(1+t^2)|\Delta\A_\varphi g(t,x,v)|\le\frac1{2\pi}\norm{(1-\partial^2_\omega)(\hat\varphi\Delta\A^\omega\hat g)(\cdot,x,v)}_{L^1}$. Integrating in $t$ and in $(x,v)$, and using the Leibniz rule, gives the result.
\end{proof}

The band-limited part of Theorem~\ref{thm:isobl} follows from the time-harmonic part and Lemma~\ref{lem:bl}.

\subsection{Time-dependent data with unlimited bandwidth}\label{sec:tdunl}
This subsection proves Theorem~\ref{thm:td}. The difficulty is that the counting argument controls finitely many frequencies, whereas $\A^{\rm td}$ involves all of them. The key result is Theorem~\ref{thm:st}: up to exponentially small errors, interior densities are analytic in $x$ and Gevrey of order two in $t$, uniformly in $\eps$, so that their high temporal frequencies are exponentially weak. Part~(i) of Theorem~\ref{thm:td} then follows from a single oscillating pair, using the analyticity in $x$. Part~(ii) splits the measurements into a high-pass part, which is small for every pair by the Gevrey regularity in $t$ (Proposition~\ref{prop:hp}), and a low-pass part, which is band-limited and is treated as in section~\ref{sec:tharm} with a bandwidth that grows as the required accuracy increases (Proposition~\ref{prop:Bexp}).

\emph{Setting.} For an operator $\mathcal B$ that commutes with time translations, such as $\Delta\A^{\rm td}$ or its high-pass part, $\optd{\mathcal B}$ is the supremum of $\norm{\mathcal Bg}_{L^1}/\norm g_{L^1}$ over data $g$ supported in $[0,1]\times\Gamma_-$, since data in $L^1$ decompose into pieces supported in unit time intervals, with additive norms. We therefore consider such data. We assume $\eps R\le1$, so that particles cross $\Omega$ in a time at most one. The bounds of Lemma~\ref{lem:real} hold for the time-dependent problems, with weights $e^{\pm\omega_it}$, $\omega_i\le\omega_*$. The space-time factorization holds with $P^{\rm td}g=u_g|_{\R\times K\times V}$, $Q^{\rm td}h=w_h|_{\R\times K\times V}$ and the causal middle operator $\Nn^{\rm td}_{\sa}=-\eps\sa+\eps^2\sa\mathbb T_{\sa}^{-1}\sa$:
\[
\int((\A^{\rm td}[\sa]-\A^{\rm td}[0])g)h=\int_{\R\times K\times V}(\Nn^{\rm td}_{\sa}P^{\rm td}g)(Q^{\rm td}h).
\]
\emph{Representation along characteristics.} Along characteristics $r\mapsto(t-\eps r,x-rv)$, for $(t,x,v)\in\R\times K_\kappa\times V$ and $r_c<d_{K_\kappa}$,
\begin{equation}\label{eq:tdrepr}
u_g=\Upsilon\rho_g+e^{-\Sigma r_c}u_g(t-\eps r_c,x-r_cv,v),\qquad \Upsilon\phi(t,x,v)=\int_0^{r_c}\Sigma e^{-\Sigma r}\phi(t-\eps r,x-rv)\dd r,
\end{equation}
with $\rho_g=\avg{u_g}$, and symmetrically for $w_h$ with $(t+\eps r,x+rv)$. Interior solutions are thus determined, up to $e^{-\Sigma r_c}$, by the density on the $r_c$-neighbourhood of $K_\kappa$.

\emph{The space-time integral equation and its symbol.} The space-time integral operator is $\Kk f(t,x)=\int\mathsf k^0(x')f(t-\eps|x'|,x-x')\dd x'$, which has norm $1$ on $L^1(\R^{1+n})$. With $\hat f(\omega,\zeta)=\iint e^{i\omega t-i\zeta\cdot x}f$ and the scaled variables $\tilde\omega=\eps^2\omega/\sigma_s$ and $\tilde\zeta=\zeta/\Sigma$, its symbol is
\[
\widehat\Kk(\omega,\zeta)=\Kk_1(\tilde\omega,\tilde\zeta)=\Big\langle\frac1{1+i(v\cdot\tilde\zeta-\tilde\omega)}\Big\rangle .
\]
The averaged density $\rho_g=\avg{u_g}$ satisfies $\mathbf1_\Omega\rho_g=\Kk(\mathbf1_\Omega\rho_g)+\mathbf1_\Omega\rho^{(0)}_g-f_{\rm ext}$, with $f_{\rm ext}=\mathbf1_{\Omega^c}\Kk(\mathbf1_\Omega\rho_g)$. Here the uncollided density $\rho^{(0)}_g$ is supported in $t\in[0,2]$, and its mass at depth at least $r$ is at most $\Sigma^{-1}e^{-\Sigma r}\norm g_1$. The symbol $\Kk_1$ is analysed in Lemmas~\ref{lem:st-symbol} and \ref{lem:st-kernel} of Appendix~\ref{app:stsymbol}: away from $\tilde\omega=0$ it is bounded away from one in a complex tube $|\operatorname{Im}\tilde\zeta|\le\varsigma_0$, and $(1-\Kk_1)^{-1}$ splits into a diffusive pole and the Fourier transform of a finite measure $\mathfrak r_{\rm st}$ with $\iint e^{\varsigma_*|y|}\dd|\mathfrak r_{\rm st}|<\infty$, where $\varsigma_*=\varsigma_0/(2\sqrt n)$. In the original variables, the image $\mathfrak r_{{\rm st},\eps}$ of $\mathfrak r_{\rm st}$ under $(t,y)\mapsto(\eps^2t/\sigma_s,y/\Sigma)$ satisfies $\iint e^{\varsigma_*\Sigma|x|}\dd|\mathfrak r_{{\rm st},\eps}|=\iint e^{\varsigma_*|y|}\dd|\mathfrak r_{\rm st}|$. The pole term becomes $\chi_0(\eps^2\omega/\sigma_s)\mathsf A_q\Sigma_\omega^2/(\zeta\cdot\zeta+\mathsf y(\omega))$, where $\chi_0$ is the cutoff of Lemma~\ref{lem:st-kernel} and $|\mathsf y|\ge n\sigma_s|\omega|/2$ on its support. The equations $(-\Delta+\mathsf y)\phi=0$ that occur then satisfy the uniform mean-value inequality of Lemma~\ref{lem:mv}.

\emph{Gevrey classes.} A function $f$ is of Gevrey class $\mathfrak s\ge1$ if $|\partial^{\mathbf a}f|\le C^{|\mathbf a|+1}\mathbf a!^{\mathfrak s}$ for all multi-indices $\mathbf a$. Class $1$ is real analyticity, and for $\mathfrak s>1$ there are compactly supported cutoffs of class $\mathfrak s$ \cite[Sect.~1.3]{Hor03}.

\begin{theorem}[space-time interior structure]\label{thm:st}
Let $F\subset \Omega$ be compact, $r_0>0$ with $F^{2r_0}\subset \Omega$, and $t_1\ge1$. There are $c,C$, depending on $n,\Omega,\sigma_s,F,r_0$ but not on $\eps,t_1$, such that the following holds. For $g\in L^1([0,1]\times\Gamma_-)$ there is $\Psi_g$ on $\R\times F$ with
\[
\Psi_g(t,x):=\frac1{2\pi}\int e^{-i\omega t}\phi^\omega(x)\dd\omega,\qquad |\partial^{\mathbf a}_x\phi^\omega(x)|\le C^{|\mathbf a|+1}\mathbf a!\,\mathfrak l(\omega)e^{-c\sqrt{|\omega|}}\norm g_1\quad(x\in F),
\]
where $\phi^\omega=0$ for $|\omega|>q_1\sigma_s/\eps^2$, and $\mathfrak l(\omega)=1$ for $n\ge3$ and $\mathfrak l(\omega)=1+\log^+(1/|\omega|)$ for $n=2$. In particular $|\partial^k_t\partial^{\mathbf a}_x\Psi_g|\le C^{k+|\mathbf a|+1}(2k)!\,\mathbf a!\norm g_1$ on $\R\times F$, i.e., $\Psi_g$ is analytic in $x$ and Gevrey-$2$ in $t$, uniformly in $\eps$. Moreover
\[
\norm{\rho_g-\Psi_g}_{L^1([-2,t_1]\times F)}\le C\eps^{-C}\sqrt{t_1}\,e^{-\varsigma_*\sigma_s(d_F-r_0)/\eps}\norm g_1 .
\]
The same holds for $\rho^*_h=\avg{w_h}$ and $h\in L^\infty([0,t_h]\times\Gamma_+)$, with $\norm g_1$ replaced by $C(1+t_h)\norm h_\infty$. In that case also $|\rho^*_h|\le C_{\rm out}\norm h_\infty$.
\end{theorem}

\begin{proof}
In this proof, $\hat f(\omega)$ denotes the Fourier transform in time at fixed $x$, a function of $x$.

\emph{Inversion.} Let $F_\Omega:=\mathbf1_\Omega\rho_g\in L^1(\R^{1+n})$ and $f=(1-\Kk)F_\Omega=\mathbf1_\Omega\rho^{(0)}_g-f_{\rm ext}$, with $\norm f_1\le C\norm g_1$. By Lemma~\ref{lem:st-symbol}(i), $\hat F_\Omega=\hat f/(1-\widehat\Kk)$ off the origin. Lemma~\ref{lem:st-kernel} then gives
\[
F_\Omega=f+\mathfrak r_{{\rm st},\eps}*f+\Psi,\qquad \hat\Psi(\omega,\cdot)=\chi_0\mathsf A_q\Sigma_\omega^2(-\Delta+\mathsf y(\omega))^{-1}\hat f(\omega,\cdot).
\]
Here $(-\Delta+\mathsf y)^{-1}=\mathsf F^{\rm dec}_{\mathsf y}*$ for $\omega\ne0$, where $\mathsf F^{\rm dec}_{\mathsf y}$ is the decaying fundamental solution of $-\Delta+\mathsf y$, and $\hat\Psi$ is a bounded function, since $(1-\widehat\Kk)/(\zeta\cdot\zeta+\mathsf y)$ is bounded.

\emph{Splitting.} Let $f_{\rm near}=f\mathbf1_{\R\times F^{r_0}}=\rho^{(0)}_g\mathbf1_{F^{r_0}}$. Set $\phi^\omega=\chi_0\mathsf A_q\Sigma_\omega^2\mathsf F^{\rm dec}_{\mathsf y}*(\hat f(\omega)-\hat f_{\rm near}(\omega))$, which solves $(-\Delta+\mathsf y)\phi^\omega=0$ in $\operatorname{int}F^{r_0}$, define $\Psi_g$ from $\phi^\omega$ as in the statement, and let $\Psi_{\rm near}=\Psi-\Psi_g$. Thus $\Psi_g$ is the pole part generated by the sources away from $F^{r_0}$.

\emph{Slice bounds.} On $F^{r_0}$, $\phi^\omega=\hat F_\Omega(\omega)-\hat f(\omega)-(\mathfrak r_{{\rm st},\eps}*f)\hat{}(\omega)-\hat\Psi_{\rm near}(\omega)$. Each term on the right is bounded in $L^1(F^{r_0})$ by $C\mathfrak l(\omega)\norm g_1$. For $\hat\Psi_{\rm near}$, we use $|\mathsf A_q\Sigma_\omega^2|\le C\Sigma^2$, $\norm{\mathsf F^{\rm dec}_{\mathsf y}}_{L^1(B_{2R})}\le C\mathfrak l(\omega)$ and $\norm{f_{\rm near}}_1\le\Sigma^{-1}e^{-\Sigma(d_F-r_0)}\norm g_1$. The other terms are bounded by $\norm{F_\Omega}_1+\norm f_1+\norm{\mathfrak r_{\rm st}}\norm f_1$. Since $\mathsf y(\omega)$ lies in the set $\mathcal Z_{\rm Y}$ of Lemma~\ref{lem:mv} and $|\mathsf y|\ge n\sigma_s|\omega|/2$, Lemma~\ref{lem:mv} with $r=r_0/4$ gives the bound on $\partial^{\mathbf a}\phi^\omega$. Integrating in $\omega$ with the weight $|\omega|^k$ gives the Gevrey bound.

\emph{Error on $[-2,t_1]\times F$.} There $\rho_g-\Psi_g=f_{\rm near}+\mathfrak r_{{\rm st},\eps}*f+\Psi_{\rm near}$, and $\norm{f_{\rm near}}_1\le\Sigma^{-1}e^{-\Sigma(d_F-r_0)}\norm g_1$. For $\mathfrak r_{{\rm st},\eps}*f$, we split $f$ into $f_{\rm near}$ and $f-f_{\rm near}$. The first part contributes at most $\norm{\mathfrak r_{\rm st}}\norm{f_{\rm near}}_1$. The second lives at spatial distance at least $\max\{r_0,d_F-d(y')\}$ from $F$. The weighted mass of $\mathfrak r_{{\rm st},\eps}$ and a sum over the depth distribution of $\rho^{(0)}_g$ (and of $f_{\rm ext}$, at depth at most zero) give the bound $Ce^{-\varsigma_*\Sigma d_F}\norm g_1$. Finally, $\Psi_{\rm near}$ is the convolution of $f_{\rm near}$, supported in $t\in[0,2]$, with the kernel $\mathsf K(t,x)=\F^{-1}_\omega[\chi_0\mathsf A_q\Sigma_\omega^2\mathsf F^{\rm dec}_{\mathsf y(\omega)}(x)]$. By the Cauchy--Schwarz inequality in $t$ and Plancherel's identity, $\int_{-4}^{t_1}|\mathsf K(t,x)|\dd t\le C\sqrt{t_1}\,\Sigma^2\norm{\mathsf F^{\rm dec}_{\mathsf y(\cdot)}(x)}_{L^2_\omega}$. The bound $|\mathsf F^{\rm dec}_{\mathsf y}(x)|\le C|x|^{2-n}e^{-c\sqrt{|\mathsf y|}|x|}$, with a logarithm for $n=2$, gives $\norm{\mathsf F^{\rm dec}_{\mathsf y(\cdot)}(x)}_{L^2_\omega}\le C|x|^{1-n}$, with a logarithm for $n=2$, which is integrable on $B_{2R}$. Hence $\norm{\Psi_{\rm near}}_{L^1([-2,t_1]\times F)}\le C\Sigma\sqrt{t_1}\,e^{-\Sigma(d_F-r_0)}\norm g_1$.

\emph{Adjoint.} $w_h$ vanishes for $t>t_h$ and decays like $e^{\omega_*t}$ for $t<0$ (Lemma~\ref{lem:real}). So $\norm{\rho^*_h}_{L^1(\R\times \Omega)}\le C(1+t_h)\norm h_\infty$, and the proof is identical, using the pointwise bound $|\rho^{(0)*}_h|\le e^{-\Sigma d}\norm h_\infty$.
\end{proof}

\begin{proof}[Proof of Theorem~\ref{thm:td}(i)]
Let $\varsigma_n=\varsigma_*/(1+\varsigma_*)$ and $\kappa<\varsigma_n\sigma_s\dmax$. Choose $K_\kappa$ and a small $r_0$ with $\varsigma_n\sigma_s(d_{K_\kappa}-2r_0)>\kappa$, and let $r_c=\varsigma_*(d_{K_\kappa}-r_0)/(1+\varsigma_*)$ and $K_1:=K_\kappa^{r_c}$. For $r_0$ small, $r_c+2r_0<d_{K_\kappa}$, so that Theorem~\ref{thm:st} applies with $F=K_1$. The choice of $r_c$ makes the characteristic tail $e^{-\sigma_sr_c/\eps}$ in \eqref{eq:tdrepr} and the error of Theorem~\ref{thm:st} on $K_1$ decay at the same rate. Finally, let $t_h=t_1=4\kappa/(\omega_*\eps)$.

\emph{Step 1 (the pair).} Take $\tilde\sigma_{a,1}=\delta\psi$ and $\tilde\sigma_{a,2}=\delta\psi(1+\cos((x-x_0)_1/\varrho))$, with $\psi$ a Gevrey-$2$ cutoff in $K_\kappa$ with $\psi(x_0)=1=\max\psi$, $\delta=\min\{e^{-\kappa/\eps},c\varrho^m\}$, and $\varrho$ to be chosen.

\emph{Step 2 (linearization and truncation).} The second-order part of $\Nn^{\rm td}_{\tilde\sigma_{a,2}}-\Nn^{\rm td}_{\tilde\sigma_{a,1}}$ contributes $O(\eps\delta^2)$, by Lemma~\ref{lem:real}. In the first-order term $-\eps\int(\tilde\sigma_{a,2}-\tilde\sigma_{a,1})u_gw_h$, we replace $h$ by $\tilde h=h\mathbf1_{[0,t_h]}$. Data at times $t<0$ do not affect $t\ge0$, and data at times $t>t_h$ contribute at most $C\eps\delta e^{-\omega_*t_h/2}\norm g_1\norm h_\infty$, by the decay of $u_g$ and Lemma~\ref{lem:real}(iii). We also discard $t>t_1$, at cost $C\eps\delta e^{-\omega_*t_1}$.

\emph{Step 3 (reduction).} By \eqref{eq:tdrepr}, on $[0,t_1]\times K_\kappa\times V$ we have $u_g=\Upsilon\rho_g+O_{L^1}(e^{-\Sigma r_c})$ and $w_{\tilde h}=\Upsilon^*\rho^*_{\tilde h}+O_{L^\infty}(e^{-\Sigma r_c})$. By Theorem~\ref{thm:st} with $F=K_1$, applied on $[-2,t_1+1]$, $\rho_g=\Psi_g+\mathsf r_g$ and $\rho^*_{\tilde h}=\Psi^*_{\tilde h}+\mathsf r^*_h$, where $\norm{\mathsf r_g}_{L^1}$ and $\norm{\mathsf r^*_h}_{L^1}$ are at most $C\eps^{-C}e^{-\varsigma_*\sigma_s(d_{K_\kappa}-r_c-r_0)/\eps}$ times $\norm g_1$, respectively $(1+t_h)\norm h_\infty$. Moreover $\Upsilon\Psi_g$, $\Upsilon^*\rho^*_{\tilde h}$ and $\mathsf r^*_h$ are bounded in $L^\infty$. Hence
\[
\int_0^{t_1}\!\!\int_{K_\kappa\times V}(\tilde\sigma_{a,2}-\tilde\sigma_{a,1})u_gw_{\tilde h}=\delta\int\psi\cos((x-x_0)_1/\varrho)\,\mathcal I(x)\dd x+O\big(\delta\eps^{-C}e^{-\kappa'/\eps}\norm g_1\norm h_\infty\big),
\]
where $\mathcal I(x)=\int_0^{t_1}\int_V\Upsilon\Psi_g\,\Upsilon^*\Psi^*_{\tilde h}\dd v\dd t$ and $\kappa'=\min\{\sigma_sr_c,\varsigma_*\sigma_s(d_{K_\kappa}-r_c-r_0)\}=\varsigma_n\sigma_s(d_{K_\kappa}-r_0)>\kappa$.

\emph{Step 4 (analyticity).} By Theorem~\ref{thm:st}, $\mathcal I$ is real-analytic on $K_\kappa$ with $|\partial^{\mathbf a}\mathcal I|\le C^{|\mathbf a|+1}\mathbf a!\,t_1(1+t_h)\norm g_1\norm h_\infty$.

\emph{Step 5 (oscillation).} Gevrey integration by parts gives
\[
\Big|\int\psi\mathcal Ie^{\pm i(x-x_0)_1/\varrho}\Big|\le C\eps^{-2}e^{-c\varrho^{-1/2}}\norm g_1\norm h_\infty .
\]
We choose $\varrho^{-1/2}=(\kappa/\eps+3\log(1/\eps))/c$. Then $\delta=e^{-\kappa/\eps}$ for $\eps\le\eps_0$. The contributions are $O(\eps\delta^2)$, $O(\eps\delta e^{-2\kappa/\eps})$ from Step~2, $O(\eps\delta\eps^{-C}e^{-\kappa'/\eps})$ from Step~3, and $O(\eps^2\delta e^{-\kappa/\eps})$ from the oscillatory term, so that altogether $\optd{\Delta\A^{\rm td}}\le C\eps\delta e^{-\kappa/\eps}=C\eps e^{-2\kappa/\eps}$.
\end{proof}

For part~(ii), we first show that high temporal frequencies are exponentially weak for every pair.

\begin{proposition}[high temporal frequencies are exponentially weak]\label{prop:hp}
Let $\varphi\in\mathcal S(\R)$ with $\hat\varphi=1$ on $[-\frac12,\frac12]$ and $\operatorname{supp}\hat\varphi\subset[-1,1]$, let $\varphi_{\omega_{\rm b}}(t):=\omega_{\rm b}\varphi(\omega_{\rm b} t)$, and let $\mathrm{HP}:=I-\varphi_{\omega_{\rm b}}*_t$. For $\kappa<\varsigma_n\sigma_sd_{K_\kappa}$ there are $c,C$ such that for all $\tilde\sigma_{a,1},\tilde\sigma_{a,2}\in\Sc_+$ supported in $K_\kappa$, $\omega_{\rm b}\ge1$ and $\eps\in(0,1]$,
\[
\optd{\mathrm{HP}(\A^{\rm td}[\tilde\sigma_{a,1}]-\A^{\rm td}[\tilde\sigma_{a,2}])}\le C\eps\norm{\tilde\sigma_{a,1}-\tilde\sigma_{a,2}}_\infty\,\omega_{\rm b}^C\big(e^{-c\sqrt\omega_{\rm b}}+e^{-\kappa/\eps}\big).
\]
\end{proposition}

\begin{proof}
The operator $\mathrm{HP}$ commutes with $P^{\rm td}$ and $\Nn^{\rm td}_{\sa}$, which are time-translation invariant. Hence, by the space-time factorization and Lemma~\ref{lem:real},
\[
\int(\mathrm{HP}\,\Delta\A^{\rm td}g)h=\int(\Delta\Nn^{\rm td}\,\mathrm{HP}P^{\rm td}g)(Q^{\rm td}h),\quad \Big|\int(\mathrm{HP}\,\Delta\A^{\rm td}g)h\Big|\le C\eps\norm{\Delta\sa}_\infty\norm{\mathrm{HP}P^{\rm td}g}_1\norm h_\infty .
\]
Let $t_1=C_1\sqrt\omega_{\rm b}$ and let $\chi_{t_1}$ be a Gevrey-$2$ window equal to $1$ on $[-\frac12,t_1]$ and supported in $[-1,t_1+1]$. Then $P^{\rm td}g=\chi_{t_1}\Upsilon\Psi_g+\chi_{t_1}(\Upsilon\mathsf r_g+\text{tail})+(1-\chi_{t_1})P^{\rm td}g$. The last term is $O_{L^1}(e^{-\omega_*t_1})$, since $P^{\rm td}g=0$ for $t<0$. The middle term is $O_{L^1}(\eps^{-C}\sqrt{t_1}e^{-\kappa'/\eps})=O_{L^1}(\sqrt{t_1}e^{-\kappa/\eps})$, with $\kappa'>\kappa$ as in the proof of Theorem~\ref{thm:td}(i), by Theorem~\ref{thm:st} with $F=K_1$. The function $\chi_{t_1}\Upsilon\Psi_g$ is Gevrey-$2$ in $t$ with support of length $t_1+2$, so its time Fourier transform is bounded by $Ct_1e^{-c\sqrt{|\omega|}}$. Its image $\mathsf u=\mathrm{HP}(\chi_{t_1}\Upsilon\Psi_g)$ has Fourier transform $\hat{\mathsf u}=(1-\hat\varphi(\omega/\omega_{\rm b}))\widehat{\chi_{t_1}\Upsilon\Psi_g}$, supported in $|\omega|\ge\omega_{\rm b}/2$. Let $t_c$ be the centre of the support of $\chi_{t_1}$. Multiplication by $t-t_c$ costs a factor $t_1+1$, so that the first two $\omega$-derivatives of $e^{-i\omega t_c}\hat{\mathsf u}$ are bounded by $Ct_1^3e^{-c\sqrt{|\omega|}}$. As in the proof of Lemma~\ref{lem:bl}, $\norm{\mathsf u}_{L^1}\le\pi\norm{(1+(t-t_c)^2)\mathsf u}_{L^\infty}\le C\int_{|\omega|\ge\omega_{\rm b}/2}(|\hat{\mathsf u}|+|\partial_\omega^2(e^{-i\omega t_c}\hat{\mathsf u})|)\dd\omega\le Ct_1^3\omega_{\rm b}e^{-c\sqrt{\omega_{\rm b}/2}}$. The operator $\mathrm{HP}$ has norm at most $1+\norm\varphi_1$ on $L^1$.
\end{proof}

The low-pass part is then treated by the argument of section~\ref{sec:tharm}, with an explicit dependence on the bandwidth.

\begin{proposition}[Theorem~\ref{thm:isobl} with explicit bandwidth]\label{prop:Bexp}
The time-harmonic part of Theorem~\ref{thm:isobl} holds for bands $|\omega|\le\omega_{\rm b}$ with $\omega_{\rm b}+\omega_*\le q_1\sigma_s/\eps^2$, with the following modifications: the constants are multiplied by $(1+\omega_{\rm b})^C$, the logarithm of the number of cells is multiplied by $(1+\omega_{\rm b}/\omega_*)$, and $c$ is independent of $\omega_{\rm b}$. The same then holds for $\A_{\varphi_{\omega_{\rm b}}}$.
\end{proposition}

\begin{proof}
Three ingredients of the proof of Theorem~\ref{thm:isobl} depend on the band. First, in Lemma~\ref{lem:taylorw}, the bounds came from Cauchy estimates for $|\mathsf y|\le\mathsf y_0$. We replace them by Lemma~\ref{lem:mv}, applied to the slices $\rho^{\mathcal V_j,\omega}_g$, which are bounded in $L^1(\mathcal V_j^{r_0})$ uniformly in $\omega$ (proof of Theorem~\ref{thm:harm}). For complex $\omega$ in the band, $\mathsf y(\omega)\in\mathcal Z_{\rm Y}$ after enlarging $\mathsf y_s$ to $C\omega_*$ and shrinking $r_s$. This makes the coefficient bounds and the radius $r_1$ uniform in $\omega_{\rm b}$. Second, in Theorem~\ref{thm:harm}, $\norm{\mathsf F_{\mathsf y}}_{L^1(B_{2R})}\le e^{C\sqrt{|\mathsf y|}R}$ multiplies $\norm{f_{\rm near}}_1\le\Sigma^{-1}e^{-\Sigma(d_F-r_0)}$. Since $\sqrt{|\mathsf y|}\le\sqrt{2n\sigma_s\omega_{\rm b}}\le\sqrt{2nq_1}\,\Sigma$, choosing $q_1$ small, depending on $R$ and the depths, keeps the product $O(e^{-\Sigma(d_F-r_0)/2})$. The rate is then halved, which is harmless since $\kappa<\varsigma_n\sigma_s\dmax$ with $\varsigma_n<\frac12$. Third, the Bernstein ellipse with foci $\pm\omega_{\rm b}$ and semi-minor axis $\omega_*/4$ has $\mathsf B-1\simeq\omega_*/\omega_{\rm b}$, so that $J_{\rm ch}\simeq(\omega_{\rm b}/\omega_*)j_T$, and Lemma~\ref{lem:bl} costs a factor $\omega_{\rm b}$.
\end{proof}

\begin{proof}[Proof of Theorem~\ref{thm:td}(ii)]
Let $\omega_{\rm b}=c'\delta^{-2\gamma_{\rm td}}$. The condition $\delta\ge C'\eps^{1/\gamma_{\rm td}}$ ensures $\omega_{\rm b}+\omega_*\le q_1\sigma_s/\eps^2$, so that the whole band lies in the region where the diffusive pole describes the symbol. We write $\Delta\A^{\rm td}=\varphi_{\omega_{\rm b}}*\Delta\A^{\rm td}+\mathrm{HP}\,\Delta\A^{\rm td}$. By Proposition~\ref{prop:hp}, the high-pass part is at most $C\eps\delta\omega_{\rm b}^C(e^{-c\sqrt{c'}\delta^{-\gamma_{\rm td}}}+e^{-\kappa/\eps})$ for every pair. For the low-pass part, we apply Proposition~\ref{prop:Bexp} with $j_T=c''\delta^{-\gamma_{\rm td}}$. The logarithm of the number of cells is at most $C(1+\omega_{\rm b})j_T^{2n+1}(j_T+\log1/\delta)\le C(c')(c'')^{2n+2}\delta^{-n/m}$, which is less than $c\delta^{-n/m}$ for small $c',c''$. The resulting pair satisfies the bound $C\omega_{\rm b}^C\eps\delta(2^{-j_T}+e^{-\kappa/\eps})$. Absorbing $\omega_{\rm b}^C=O(\delta^{-C})$ into the exponentials proves (ii). The bound on $\varpi$ follows as in the proof of Theorem~\ref{thm:abstract}. The logarithmic regime starts at the data level $e^{-c(C'\eps^{1/\gamma_{\rm td}})^{-\gamma_{\rm td}}}=e^{-C''/\eps}$ because of the restriction $\delta\ge C'\eps^{1/\gamma_{\rm td}}$.
\end{proof}

\subsection{Ballistic upper bounds and H\"older constants}\label{sec:upper}

The ballistic bound of Proposition~\ref{prop:chord} extends to time-resolved data.

\begin{proposition}[ballistic upper bounds]\label{prop:upper}
For $\tilde\sigma_{a,1},\tilde\sigma_{a,2}\in\Sc_+$, every chord $\mathcal C$ of $\Omega$, every $\omega\in\R$, and $\eps\in(0,1]$,
\[
\Big|\int_{\mathcal C}(\tilde\sigma_{a,1}-\tilde\sigma_{a,2})\Big|\le\eps^{-1}e^{MR}e^{\sigma_s|\mathcal C|/\eps}\min\Big\{\opn{\Delta\A},\ \|\Delta\A^\omega\|_*,\ \optd{\Delta\A^{\rm td}}\Big\}.
\]
Consequently $\norm{\tilde\sigma_{a,1}-\tilde\sigma_{a,2}}_\infty\le C(\eps^{-1}e^{\sigma_sR/\eps}\norm{\Delta\A_\circ})^{\alpha_X}$ for each of these albedo operators $\A_\circ$.
\end{proposition}

\begin{proof}
As in Proposition~\ref{prop:chord}, the $\mathcal L(L^1,L^1)$ norm of an albedo difference dominates the supremum over chords of the difference of the ballistic weights \cite[Sect.~3]{BJ08}. This applies verbatim to $\A^\omega$, whose ballistic weight $e^{-\Sigma_\omega|\mathcal C|}e^{-\eps\int_{\mathcal C}\sa}$ has modulus $e^{-\sigma_s|\mathcal C|/\eps}e^{-\eps\int_{\mathcal C}\sa}$, and to $\A^{\rm td}$ by Proposition~\ref{prop:hierarchy}(ii). Using $|e^{-a}-e^{-b}|\ge e^{-\max(a,b)}|a-b|$ for $0\le a,b\le\eps MR$, we get $\eps e^{-MR}e^{-\sigma_s|\mathcal C|/\eps}|\int_{\mathcal C}\Delta\sa|\le\norm{\Delta\A_\circ}$. The H\"older bound follows as in Proposition~\ref{prop:chord}.
\end{proof}

\begin{proof}[Proof of Corollary~\ref{cor:bracket}]
For the upper bound, Proposition~\ref{prop:upper} gives $\Hol_{\alpha_X}(\A_\star)\le C(\eps^{-1}e^{\sigma_sR/\eps})^{\alpha_X}$ for $\A_\star\in\{\A,\A^\omega,\A^{\rm td}\}$, and Proposition~\ref{prop:hierarchy}(ii) gives the same bound, up to the factor $|\hat\varphi(0)|^{-\alpha_X}$, for $\A_\varphi$. The interpolation inequality of section~\ref{sec:setting} then gives $\log\Hol_\alpha\le\alpha(\sigma_sR/\eps+\log(1/\eps))+C$ for $\alpha\le\alpha_X$. For the lower bound, Theorems~\ref{thm:iso} and \ref{thm:isobl} provide pairs with $\norm{\Delta\sa}_\infty=\delta$ and $\norm{\Delta\A_\star}\le2C\eps\delta e^{-\kappa/\eps}$ for $\delta=\delta_\eta\ge c\eps^{1/\gamma}$, with $\gamma=\gamma_{\rm st}$ or $\gamma_{\rm bl}$, hence $\Hol_\alpha\ge\delta^{1-\alpha}(2C\eps e^{-\kappa/\eps})^{-\alpha}$. For $\A^{\rm td}$, Theorem~\ref{thm:td}(ii) with $\delta=C'\eps^{1/\gamma_{\rm td}}$ gives the same bound with $\kappa$ replaced by $\kappa_\star=\min\{\kappa,c(C')^{-\gamma_{\rm td}}\}$.
\end{proof}

\section{Isotropic sources and angularly averaged measurements}\label{sec:av}
We prove Theorem~\ref{thm:av}. Compression comes from the Gevrey regularity of the averaged interior traces. Let $\sigma_t>\sigma_{s,0}\ge0$ be as there, $T_0:=v\cdot\nabla+\sigma_t-\sigma_{s,0}\avg\cdot$ the background operator, and $T_p:=T_0-p\avg\cdot$. The averaged traces are $P_{\rm av}f:=\avg{u_{\mathcal Ef}}|_K$ and $Q_{\rm av}\psi:=\avg{w_{\mathcal M^*\psi}}|_K$, where $u$ and $w$ solve the forward and adjoint background problems and $\mathcal M^*\psi(x,v)=\psi(x)$ on $\Gamma_+$, since $\int_{\partial\Omega}(\mathcal Mu)\psi\dd S=\int_{\Gamma_+}u\psi\dd\xi$.

\begin{lemma}[factorization]\label{lem:avfact}
For $0\le p\le\delta_0$ supported in $K$,
\[
\int_{\partial\Omega}\big((\A_{\rm av}[\sigma_{s,0}+p]-\A_{\rm av}[\sigma_{s,0}])f\big)\psi\dd S=\int_K(P_{\rm av}f)\,p\,\big(Q_{\rm av}\psi+\mathcal G_p(pQ_{\rm av}\psi)\big)\dd x,\quad \mathcal G_p\phi=\avg{(T_p^*)^{-1}\phi}|_K .
\]
The right-hand side is a bilinear form on $L^\infty(K)\times L^\infty(K)$, bounded and Lipschitz in $p$ with constants depending only on $\sigma_t-\sigma_{s,0}-\delta_0$ and $|K|$.
\end{lemma}

\begin{proof}
This is Proposition~\ref{prop:fact} with $B=B^\top=-p\avg\cdot$, for which $\Nn_B\phi=p\big(\avg\phi+\avg{(T_p^*)^{-1}(p\avg\phi)}\big)$ is a function of $x$ only, so that $\pairK{P\mathcal Ef}{\Nn_BQ\mathcal M^*\psi}$ only involves the angular averages of the traces. The absorption of $T_p$ and $T_p^*$ is at least $a_0=\sigma_t-\sigma_{s,0}-\delta_0>0$, so that the constant $1/a_0$ is a supersolution and $G_{B}\le1/a_0$ in $L^\infty$, and in $L^1$ by duality. The bounds follow from \eqref{eq:Nlip}.
\end{proof}

Let $\mathsf k_t(y)=\sigma_{s,0}e^{-\sigma_t|y|}/(|S^{n-1}||y|^{n-1})$, so that $\norm{\mathsf k_t}_{L^1}=\sigma_{s,0}/\sigma_t<1$, and let $\mathfrak r_t=\sum_{j\ge1}\mathsf k_t^{*j}$, which converges in $L^1(\R^n)$. By Lemma~\ref{lem:avkernel}, $\mathfrak r_t$ is real-analytic away from the origin, with $|\partial^{\mathbf a}\mathfrak r_t(y)|\le C^{|\mathbf a|+1}\mathbf a!\,|y|^{-|\mathbf a|-n}$. Let $r_0=d_K/4$.

In the next proposition, $P_{\rm av}f$ and $Q_{\rm av}\psi$ denote the same angular averages, on $K^{r_0}$ instead of $K$.

\begin{proposition}[Gevrey regularity of averaged traces]\label{prop:avgevrey}
For every $\mathfrak s>1$ there is $C$ such that, on $K^{r_0}$, $|\partial^{\mathbf a}P_{\rm av}f|\le C^{|\mathbf a|+1}\mathbf a!^{\mathfrak s}\norm f_{L^1(\partial\Omega)}$ and $|\partial^{\mathbf a}Q_{\rm av}\psi|\le C^{|\mathbf a|+1}\mathbf a!^{\mathfrak s}\norm\psi_{L^\infty(\partial\Omega)}$ for all multi-indices $\mathbf a$.
\end{proposition}

\begin{proof}
Let $\rho=\avg{u_{\mathcal Ef}}$. The mild form gives the integral equation $\rho=\mathsf k_t*(\mathbf1_\Omega\rho)+\rho^{(0)}$ in $\Omega$, where the uncollided density is, after the change of variables from directions to boundary points,
\[
\rho^{(0)}(x)=\int_{\partial\Omega}f(y)\,\mathsf J(x,y)\dd S(y),\qquad \mathsf J(x,y)=\frac{e^{-\sigma_t|x-y|}\,\nu(y)\cdot(y-x)}{|S^{n-1}||x-y|^n} .
\]
Since $|x-y|\ge r_0$ for $x\in K^{3r_0}$ and $y\in\partial\Omega$, $\mathsf J(\cdot,y)$ extends holomorphically to $\{|\operatorname{Im}x|<r_0/2\}$ with a uniform bound, so that $|\partial^{\mathbf a}\rho^{(0)}|\le C^{|\mathbf a|+1}\mathbf a!\norm f_1$ on $K^{3r_0}$. Multiplying this equation by $\mathbf1_\Omega$ gives $(I-\mathsf k_t*)(\mathbf1_\Omega\rho)=F$ with $F=\mathbf1_\Omega\rho^{(0)}-\mathbf1_{\R^n\setminus\Omega}\mathsf k_t*(\mathbf1_\Omega\rho)$, and the Neumann series gives $\mathbf1_\Omega\rho=F+\mathfrak r_t*F$, with $\norm F_1\le C\norm f_1$ since $\norm\rho_{L^1(\Omega)}\le C\norm f_1$.

Let $\chi$ be a cutoff of Gevrey class $\mathfrak s$, equal to $1$ on $K^{2r_0}$ and supported in $K^{3r_0}$, and split $F=F_1+F_2$ with $F_1=\chi\rho^{(0)}$. Then $|\partial^{\mathbf a}F_1|\le C^{|\mathbf a|+1}\mathbf a!^{\mathfrak s}\norm f_1$, so that $|\hat F_1(\zeta)|\le C\norm f_1e^{-c|\zeta|^{1/\mathfrak s}}$. The function $G_1=F_1+\mathfrak r_t*F_1$ has Fourier transform $\hat F_1/(1-\hat{\mathsf k}_t)$, and $|\hat{\mathsf k}_t|\le\sigma_{s,0}/\sigma_t$ on $\R^n$, so that $|\hat G_1(\zeta)|\le C\norm f_1e^{-c|\zeta|^{1/\mathfrak s}}$, and hence $|\partial^{\mathbf a}G_1|\le C^{|\mathbf a|+1}\mathbf a!^{\mathfrak s}\norm f_1$ on $\R^n$. The remainder $F_2=(1-\chi)\mathbf1_\Omega\rho^{(0)}-\mathbf1_{\R^n\setminus\Omega}\mathsf k_t*(\mathbf1_\Omega\rho)$ is supported in $\{\operatorname{dist}(\cdot,K)\ge2r_0\}$, so that, by Lemma~\ref{lem:avkernel}, $|\partial^{\mathbf a}(\mathfrak r_t*F_2)|\le C^{|\mathbf a|+1}\mathbf a!\,r_0^{-|\mathbf a|-n}\norm{F_2}_1$ on $K^{r_0}$. On $K^{r_0}$, we have $F=\rho^{(0)}=F_1$ and $F_2=0$, hence $\rho=F+\mathfrak r_t*F=G_1+\mathfrak r_t*F_2$, which gives the bound on $P_{\rm av}f$. The reflection $v\mapsto-v$ maps the adjoint problem with data $\mathcal M^*\psi$ to the forward problem with isotropic data $\psi$, and $\norm\psi_{L^1(\partial\Omega)}\le|\partial\Omega|\norm\psi_\infty$.
\end{proof}

Gevrey regularity gives compression through the following widths estimate.

\begin{lemma}[Gevrey widths]\label{lem:gevreyw}
For $\mathfrak s>1$ and $C_0>0$ there are $c,C$ and, for each $N$, linear maps $\mathsf T_N$ of rank at most $N$ such that $\norm{\phi-\mathsf T_N\phi}_{L^\infty(K)}\le Ce^{-cN^{1/(n\mathfrak s)}}M_\phi$ for every $\phi$ with $|\partial^{\mathbf a}\phi|\le M_\phi C_0^{|\mathbf a|}\mathbf a!^{\mathfrak s}$ on $K^{r_0}$.
\end{lemma}

\begin{proof}
For $j\ge1$, partition a neighbourhood of $K$ into cubes of side $\varrho_j=c_1j^{1-\mathfrak s}\le r_0/\sqrt n$ meeting $K$, which lie in $K^{r_0}$, and replace $\phi$ on each cube by its Taylor polynomial of degree $j$ at the centre, which is linear in $\phi$. By Taylor's formula, the error is at most $\sum_{|\mathbf a|=j+1}M_\phi C_0^{j+1}\mathbf a!^{\mathfrak s-1}(\sqrt n\varrho_j)^{j+1}\le M_\phi(Cc_1j^{1-\mathfrak s}j^{\mathfrak s-1})^{j+1}\le M_\phi2^{-j}$ for $c_1$ small. The rank is at most $C\varrho_j^{-n}j^n\le Cj^{n\mathfrak s}$.
\end{proof}

\begin{proof}[Proof of Theorem~\ref{thm:av}]
By Proposition~\ref{prop:avgevrey} and Lemma~\ref{lem:gevreyw}, $a_N(P_{\rm av})+a_N(Q_{\rm av})\le Ce^{-cN^{1/(n\mathfrak s)}}$, for $P_{\rm av}$ from $L^1(\partial\Omega)$ and $Q_{\rm av}$ from $L^\infty(\partial\Omega)$ into $L^\infty(K)$. The proof of Theorem~\ref{thm:abstract} uses only the bilinear structure of the measurements and the compression of the two traces, and therefore applies verbatim to Lemma~\ref{lem:avfact}, with $\beta=1/(n\mathfrak s)$, no floor, and the family of Lemma~\ref{lem:capacity}(i), whose elements are nonnegative. Given $\gamma<n/(m(2n+1))$, we choose $\mathfrak s>1$ such that $\frac nm\frac\beta{2+\beta}\ge\gamma$. Since there is no floor, the bound on $\varpi$ holds for all $\tau\le\tau_0$, and $\Hol_\alpha=\infty$ as in the proof of Theorem~\ref{thm:angular}.

For real $\omega$, the total attenuation becomes $\sigma_t-i\omega$, and $|e^{-(\sigma_t-i\omega)|y|}|=e^{-\sigma_t|y|}$. Lemma~\ref{lem:avfact} holds with the same constants, since the solution operators are dominated by those for $\omega=0$. Proposition~\ref{prop:avgevrey} holds uniformly in $|\omega|\le\omega_{\rm b}$: the kernel $\mathsf J$ acquires the factor $e^{i\omega|x-y|}$, which is analytic with the same bounds, and in Lemma~\ref{lem:avkernel} the symbol becomes $\avg{\sigma_{s,0}/(\sigma_t-i\omega+iv\cdot\zeta)}$, which has modulus at most $\sigma_{s,0}/\sigma_t$ on $\R^n$ and extends holomorphically to $\Gamma_c$ with the same bounds for $c$ small depending on $\omega_{\rm b}$. For $|\operatorname{Im}\omega|<a_0/2$, with $a_0=\sigma_t-\sigma_{s,0}-\delta_0$, the absorption remains bounded below by $a_0/2$, so that $\omega\mapsto\A^\omega_{\rm av}$ is holomorphic and bounded in a neighbourhood of $[-\omega_{\rm b},\omega_{\rm b}]$. The interpolation and counting argument of the proof of Theorem~\ref{thm:bl} then applies, with $\beta=1/(n\mathfrak s)$ and no floor, and gives the exponent $\frac nm\frac\beta{2+2\beta}$.
\end{proof}

\appendix

\section{Collision operators, solution operators and interior smoothing}\label{app:routine}

\subsection{Examples of collision operators}\label{app:examples}
We prove Lemma~\ref{lem:examples}.

\emph{Proof of (i).} Write $u=\rho+f$ with $\rho=\avg u$. Since $\Kk_k1=\Kk_k^*1=1$, we have $\int_Vu(I-\Kk_k)u\dd v=\int_Vf(I-\Kk_k)f\dd v$. The symmetric part of $\Kk_k-k_0\,1\otimes1$ has a nonnegative kernel with row and column integrals $1-k_0$, so that its norm on $L^2(V)$ is at most $1-k_0$ by Schur's test. Since $\avg f=0$, this gives $\int f\Kk_kf\le(1-k_0)\norm f^2$, hence $\lambda=k_0$. The bounds $\Lambda\le2$ and $\Lambda_v\le4$ follow from $\norm{\Kk_k}\le1$. For Henyey--Greenstein kernels, the minimum of $(1-\mathsf g^2)/|v-\mathsf gv'|^n$, attained at $v'=-v$, is $(1-\mathsf g)/(1+\mathsf g)^{n-1}$.

\emph{Proof of (ii).} For the anisotropic diffusions, $\ipV{\Ll_xf}f=\int A\nabla_vf\cdot\nabla_vf$ lies between $c\mathsf D$ and $C\mathsf D$ times $\norm{\nabla_vf}^2$, the operator is self-adjoint, and $\Ll_xv_j=-\nabla_v\cdot(A\nabla_vv_j)$ is bounded by $C\mathsf D$ since $A$ is Lipschitz in $v$. Poincar\'e's inequality on the sphere gives (C2) with $H_\Ll=H^1(V)$. For $\mathsf D(x)(-\Delta_{S^{n-1}})^s$, the same statements follow from the spectral theorem, since the coordinate functions $v_j$ are spherical harmonics of degree one.

\emph{Proof of (iii).} The form $\frac12\iint k|f(v)-f(v')|^2$ is symmetric, nonnegative and vanishes on constants. When $k$ is integrable, it is the form of the integral operator with total rate $\Sigma=\int k\dd v'$. The vector $\Ll_xv_j$ is the limit as $\eta\to0$ of $-\int_{\phi>\eta}k(x,v',v)(v'-v)_j\dd v'$, which is bounded by $C\mathsf D$ by the assumption on truncated first moments. By the bounds on $k$, it remains to compare the forms of the rotation-invariant kernels $\mathsf D\phi^{-(n-1)-2s}\mathbf1_{\phi>\phi_0}$ and $\mathsf D\phi^{-(n-1)-2s}$ with that of $\min\{\mathsf D(-\Delta_{S^{n-1}})^s,\Sigma_0\}$, $\Sigma_0=\mathsf D\phi_0^{-2s}$. These forms are diagonal on spherical harmonics, and it suffices to show that their eigenvalues satisfy
\begin{equation}\label{eq:mul}
\mu_l\simeq\mathsf D\min\{l^{2s},\phi_0^{-2s}\},\qquad \mu_l=c_n\mathsf D\int_{\phi_0}^\pi\phi^{-(n-1)-2s}\big(1-\mathcal P_l(\cos\phi)\big)\sin^{n-2}\phi\dd\phi ,
\end{equation}
where the formula for $\mu_l$ is the Funk--Hecke formula and $\mathcal P_l$ is the Gegenbauer polynomial normalized by $\mathcal P_l(1)=1$. We use two standard properties of $\mathcal P_l$ \cite{Sze75}. First, $0\le1-\mathcal P_l(\cos\phi)\le\min\{2,Cl^2\phi^2\}$, with $1-\mathcal P_l(\cos\phi)\ge cl^2\phi^2$ for $l\phi\le c_0$. Second, for $l\phi_0\ge c_0/2$, the average of $1-\mathcal P_l(\cos\phi)$ over $[\phi_0,2\phi_0]$ is at least $c$, by the decay of $\mathcal P_l(\cos\phi)$ for large $l\phi$ and the Mehler--Heine asymptotics. The first property gives the upper bound $\mu_l\le C\mathsf D\int_0^\infty\phi^{-1-2s}\min\{1,l^2\phi^2\}\dd\phi=C\mathsf Dl^{2s}$, and the lower bound $\mu_l\ge c\mathsf Dl^{2s}$ when $l\phi_0\le c_0/2$, by integration over $[\phi_0,c_0/l]$. The second property gives $\mu_l\ge c\mathsf D\phi_0^{-2s}$ when $l\phi_0\ge c_0/2$. This proves \eqref{eq:mul}, also when $\phi_0=0$. For the kernels $\Sigma\phi_0^{1-n}\phi_{\rm pr}(\phi/\phi_0)$, the same two properties give $\mu_l\simeq\Sigma\min\{l^2\phi_0^2,1\}$. For a perturbation $k=bk_{\rm r}$ of a rotation-invariant kernel $k_{\rm r}$, with $b$ symmetric, bounded above and below and Lipschitz in $v'$, the truncated first moments are bounded by $C\mathsf D$: those of $k_{\rm r}$ equal $-v\int_{\phi>\eta}k_{\rm r}(1-\cos\phi)\dd v'$, and the variation of $b$ contributes at most $C\mathsf D\int_0^\pi\phi^{1-2s}\dd\phi$.

\emph{Henyey--Greenstein kernels.} The kernel $(1-\mathsf g^2)/|v-\mathsf gv'|^n$ is the Poisson kernel of the unit ball at radius $\mathsf g$, so that its eigenvalue on spherical harmonics of degree $l$ is $\mathsf g^l$. Hence $\mu_l=\sigma_s(1-\mathsf g^l)=\mathsf D\sum_{j<l}\mathsf g^j\le\mathsf Dl$ with $\mathsf D=\sigma_s(1-\mathsf g)$. If $l(1-\mathsf g)\le1$, then $1-\mathsf g^l\ge(1-e^{-1})l(1-\mathsf g)$, and otherwise $1-\mathsf g^l\ge1-e^{-1}$. This gives (C3) with $s=\frac12$ and $\Sigma_0=\sigma_s$.

\subsection{Bounds on the medium constants}\label{app:Gbound}
We prove Lemma~\ref{lem:Gbound}.

\emph{Proof of (i).} Let $Tu=f$ with $u=0$ on $\Gamma_-$, $u^\perp=\Pi^\perp u$ and $\rho=\avg u$. The energy identity in \eqref{eq:green} and (C2) give
\begin{equation}\label{eq:energyG}
\tfrac12\norm u^2_{L^2(\Gamma_+)}+\int\sigma_au^2+\lambda\norm{u^\perp}^2_{L^2(\Omega;H_\Ll)}\le\norm f\norm u .
\end{equation}
It remains to bound $\rho$. The moment equation \eqref{eq:moment}, with the additional source $\avg{vf}$, and the Ne\v{c}as inequality on $\Omega$ give $\norm{\rho-\bar\rho}_{L^2(\Omega)}\le C_\Omega((1+\Lambda_v+\norm{\sigma_a}_\infty)\norm{u^\perp}+\norm f)$, where $\bar\rho$ is the average of $\rho$ over $\Omega$. For the average $\bar\rho$, we apply Green's identity \eqref{eq:green} with $w=(x-x_0)\cdot v$, $x_0\in \Omega$, for which $T^*w=-1+\sigma_aw+(x-x_0)\cdot\Ll^*v$. Since $\avg{\Ll^*v}=0$, this gives
\[
\int_\Omega\rho\dd x=\int_{\Gamma_+}uw\dd\xi-\int fw+\int\sigma_auw+\int u^\perp(x-x_0)\cdot\Ll^*v ,
\]
hence $|\Omega|^{1/2}|\bar\rho|\le C_\Omega(\norm u_{L^2(\Gamma_+)}+\norm f+\norm{\sigma_a}_\infty^{1/2}(\int\sigma_au^2)^{1/2}+\Lambda_v\norm{u^\perp})$. Combining these bounds with \eqref{eq:energyG}, we obtain $\norm u\le C_\Omega(A_0(\norm f\norm u)^{1/2}+\norm f)$ with $A_0=1+\norm{\sigma_a}_\infty^{1/2}+(1+\Lambda_v+\norm{\sigma_a}_\infty)\lambda^{-1/2}$, whence $\norm u\le C_\Omega(1+A_0^2)\norm f$. The adjoint problem is identical. For boundary data, the same argument with $f=0$, with $\frac12\norm g^2_{L^2(\Gamma_-)}$ on the right of \eqref{eq:energyG}, and with the additional term $-\int_{\Gamma_-}gw\dd\xi$ in Green's identity, gives $\norm u\le C_\Omega(1+A_0)\norm g$. Finally, $G_{0,\infty}\le1$ by the maximum principle, since $T1=\sigma_a\ge0$.

\emph{Proof of (ii).} As in Lemma~\ref{lem:real}, we use supersolutions. Let $\psi(x)=\frac{\mu_1}2(R^2-|x-x_0|^2)$ for some $x_0\in \Omega$, and $\mathsf Y=\psi-\mu_1^{-1}v\cdot\nabla\psi+R$, which is nonnegative. Since $\Ll\psi=0$, $\Ll(v\cdot\nabla\psi)=\mu_1v\cdot\nabla\psi$, $\sigma_a\mathsf Y\ge0$ and $\nabla^2\psi=-\mu_1I$, we have, pointwise in $(x,v)$,
\[
T\mathsf Y\ge v\cdot\nabla\psi-\mu_1^{-1}v^{\otimes2}:\nabla^2\psi-v\cdot\nabla\psi=1 .
\]
The comparison principle gives $\norm{T^{-1}f}_\infty\le\norm{\mathsf Y}_\infty\norm f_\infty\le(\mu_1R^2/2+2R)\norm f_\infty$, and the same holds for $T^*$. Duality gives the $L^1$ bound, and interpolation the $L^2$ bound. For boundary data, the maximum principle gives the $L^\infty$ bound $1$, and the $L^2$ bound follows by interpolation from the $L^1$ bound. For the latter, we replace $\psi$ by $c_{\rm cv}^{-1}\mu_1\varphi_\Omega$, where $\varphi_\Omega$ is a concave defining function of $\Omega$ with $-\nabla^2\varphi_\Omega\ge c_{\rm cv}I$. The resulting supersolution $\mathsf Y'$ of the adjoint problem with $T^*\mathsf Y'\ge1$ is bounded on $\Gamma_-$ by a constant independent of $\mu_1$, because $\varphi_\Omega=0$ on $\partial \Omega$. Green's identity then gives $\norm{u_g}_{L^1}\le\sup_{\Gamma_-}\mathsf Y'\norm g_{L^1}$.

\emph{Proof of (iii).} Let $f\in L^\infty$ with $\norm f_\infty\le1$, $u=T^{-1}f$ and $\rho=\avg u$. With the splitting of section~\ref{sec:compression}, $u=T_r^{-1}(f+k_0\rho)$ and $\rho=\Kk_{\rm reg}\rho+\avg{T_r^{-1}f}$. Iterating $n+1$ times,
\[
\rho=\sum_{i\le n}\Kk^i_{\rm reg}\avg{T_r^{-1}f}+\Kk^{n+1}_{\rm reg}\rho .
\]
Since $\norm{T_r^{-1}}_{L^\infty\to L^\infty}\le\ell$ and $\norm{\Kk_{\rm reg}}_{L^\infty\to L^\infty}\le k_0\ell=1$, the sum is bounded by $(n+1)\ell$. By Lemma~\ref{lem:reg}, $\norm{\Kk^{n+1}_{\rm reg}\rho}_\infty\le C_\ell\norm\rho_{L^2}\le C_\ell G_2|\Omega|^{1/2}$. Hence $\norm u_\infty\le\ell(1+k_0\norm\rho_\infty)\le C_\ell(\ell+G_2)$. The adjoint problem has the same structure, with $\Kk^*_{\rm reg}$, which gives the bound on $G_\infty$, and the bound on $G_1$ follows by duality. Finally, for $g\ge0$ and $\phi\ge0$, Green's identity gives $\int u_g\phi=\int_{\Gamma_-}g\,(T^*)^{-1}\phi\dd\xi$, so that $G_{0,1}\le G_\infty$.

\subsection{Regeneration estimates}\label{app:regen}
\emph{Proof of Lemma~\ref{lem:speed}.} Write $T_r^{-1}=\int_0^\infty e^{-k_0t}\tilde{\mathsf S}(t)\dd t$, where $\tilde{\mathsf S}$ is the evolution with unit speed generated by $-(T_r-k_0)$. This evolution has nonnegative absorption and finite propagation speed. Contributions that have travelled a distance $r$ correspond to $t\ge r$, where $e^{-k_0t}\le e^{-k_0r/2}e^{-k_0t/2}$. The operator $\int_0^\infty e^{-k_0t/2}\tilde{\mathsf S}(t)\dd t$ has $L^1$ norm at most $2\ell$ by mass balance. This gives the first two statements of Lemma~\ref{lem:speed}, and the $L^\infty$ statements follow by duality.

For the third, let $u^{(\mathsf a)}:=\sum_j\mathsf a^ju_j$ for $g\ge0$, where $u_j$ is the part of the solution with exactly $j$ collisions. Then $u^{(\mathsf a)}$ solves the equation with the scattering kernel multiplied by $\mathsf a\in(0,1)$. The resulting operator is the sum of an operator with nonnegative absorption and of the scalar absorption $(1-\mathsf a)\Sigma\ge(1-\mathsf a)\Sigma_0$. The previous argument gives $\norm{\mathbf1_{\{d\ge r\}}u^{(\mathsf a)}}_{L^1}\le\frac2{(1-\mathsf a)\Sigma_0}e^{-(1-\mathsf a)\Sigma_0r/2}\norm g_{L^1}$, and the bound follows from $\sum_{j<J_c}u_j\le\mathsf a^{-J_c}u^{(\mathsf a)}$ with $\mathsf a=\frac12$.

\emph{Proof of Lemma~\ref{lem:reg}.} Write $T_r^{-1}f=\mathsf S_rf+\mathsf S_r\Kk_rT_r^{-1}f$, where $\mathsf S_r$ is free transport with attenuation at least $k_0$ and $\Kk_r$ is the scattering operator with kernel $k-k_0\le k_1$. Since $|\Kk_rF|\le k_1\avg{|F|}$ and $\avg{\mathsf S_rF}\le\mathcal I_{k_0}F$ for nonnegative functions $F$ of $x$ only, the function $\rho_f=\avg{|T_r^{-1}f|}$ satisfies $|\Kk_{\rm reg}f|\le k_0\rho_f$ and $\rho_f\le\mathcal I_{k_0}|f|+k_1\mathcal I_{k_0}\rho_f$. Here $\mathcal I_{k_0}$ has kernel $e^{-k_0|x-y|}/(|S^{n-1}||x-y|^{n-1})$. By the Hardy--Littlewood--Sobolev and Young inequalities, $\mathcal I_{k_0}$ maps $L^p$ into $L^{p'}$ for $1/p'>1/p-1/n$. Since $\norm{\rho_f}_p\le\ell\norm f_p$, the inequality $\rho_f\le\mathcal I_{k_0}|f|+k_1\mathcal I_{k_0}\rho_f$ shows that $\Kk_{\rm reg}$ maps $L^p$ into $L^{p'}$, with norm polynomial in $R/\ell$ and $k_1\ell$. Each application decreases $1/p$ by almost $1/n$, and $\mathcal I_{k_0}$ maps $L^p$ into $L^\infty$ for $p>n$. Hence $n+1$ applications map $L^1$ into $L^2$ and $L^2$ into $L^\infty$. The adjoint $\Kk^*_{\rm reg}=k_0\avg{(T_r^*)^{-1}\cdot}$ has the same structure. For the approximation numbers, let $f\in L^2(\Omega)$ and $u=T_r^{-1}f$, extended by zero outside $\Omega$. Then $v\cdot\nabla u$ is the sum of a function in $L^2$ and of a measure on $\partial \Omega\times V$ with density in $L^2(\dd\xi)$, by the $L^2$ accretivity of $T_r$. This measure belongs to $L^2(V;H^{-s''}(\R^n))$ for every $s''>\frac12$. The averaging lemma with sources of negative order \cite{DLM91,GLPS88} gives $\avg u\in H^{s_a}$ for every $s_a<\frac14$, with norm bounded by $C\norm f_{L^2}$. The approximation numbers of the embedding of $H^{s_a}$ functions supported in $\Omega$ into $L^2$ are $O(N^{-s_a/n})$ \cite{ET96}. After the scaling $x\mapsto x/\ell$, which makes the constants independent of $\ell$ on a domain of diameter $R/\ell$, this gives $a_N(\Kk_{\rm reg})\le C(R/\ell)^{s_a}N^{-s_a/n}$, which is at most $\frac12$ for $N\ge N_0=C(R/\ell)^n$. Finally $a_N(\Kk^*_{\rm reg})=a_N(\Kk_{\rm reg})$ on the Hilbert space $L^2(\Omega)$.

\subsection{Interior smoothing}\label{app:S}
We verify (S) in the three cases of Proposition~\ref{prop:transfer}. In the first two, the singular part consists of particles with few regenerations or collisions; in the third, there is none.

\emph{First case.} Under (C1), let $\rho_i:=\Kk_{\rm reg}^i\avg{z_g}$ be the density of the $i$-th regeneration events, so that $\rho=\sum_{i<J}\rho_i+\Kk_{\rm reg}^J\rho$, and let $u_{\le J}:=z_g+T_r^{-1}(k_0\sum_{i<J}\rho_i)$ be the part of the solution regenerated fewer than $J$ times. Since $T(T_r^{-1}k_0\rho_i)=k_0\rho_i-k_0\rho_{i+1}$ and $Tz_g=-k_0\rho_0$, we have $Tu_{\le J}=-k_0\rho_J$, and hence $Tu_{>J}=k_0\rho_J$ for $u_{>J}=u-u_{\le J}=T_r^{-1}(k_0\Kk_{\rm reg}^J\rho)$. We take $J=2n+2$. As in the proof of Proposition~\ref{prop:regen}, Lemma~\ref{lem:speed} gives $\norm{e^{k_0d/4}\rho_i}_{L^1}\le C(4/3)^i\norm g_1$ and $\norm{e^{k_0d/4}T_r^{-1}(k_0\rho_i)}_{L^1}\le C(4/3)^{i+1}\norm g_1$. Since $d\ge d_K/5$ on $U_0$, this gives $\norm{u_{\le J}}_{L^1(U_0\times V)}+\norm{\rho_J}_{L^1(U_0)}\le Ce^{-cd_K/\ell}\norm g_1$. Since $\norm{\rho_0}_{L^1}\le\norm{z_g}_{L^1}\le\ell\norm g_1$ and $J\ge n+2$, Lemma~\ref{lem:reg} and the mapping properties in its proof show that $\rho_J$ is bounded in $L^{p'}(\Omega)$ for some $p'>2$ by $C\norm g_1$, so that, by interpolation, $\norm{\rho_J}_{L^2(U_0)}\le Ce^{-cd_K/\ell}\norm g_1$. Let $c_g:=T^{-1}(\mathbf1_{U_0}k_0\rho_J)$, with vanishing incoming data, so that $\norm{c_g}_{L^2}\le CG_2\ell^{-1}e^{-cd_K/\ell}\norm g_1$. Then $\Hs g=(u_{>J}-c_g)|_{U_0}$ satisfies $T\Hs g=k_0\rho_J(1-\mathbf1_{U_0})=0$ in $U_0$, so that $\Hs g\in S_{U_0}$, and $\norm{\Hs g}_{L^2(U_0)}\le C\norm g_1$ by Lemma~\ref{lem:reg} and $\norm\rho_{L^1}\le G_{0,1}\norm g_1$, where $G_{0,1}\le C_\ell(\ell+G_2)$ by Lemma~\ref{lem:Gbound}(iii). The remainder $P_{\rm sing}g=(u_{\le J}+c_g)|_{K\times V}$ satisfies $\norm{P_{\rm sing}g}_{L^1}\le Ce^{-cd_K/\ell}\norm g_1$.

\emph{Second case.} The argument is identical, with collisions in place of regenerations and $J_c=c\Sigma_0d_K$ in place of $J$: with $T_c=v\cdot\nabla+\sigma_a+\Sigma$ and $\Kk_k$ the integral part of $\Ll$, the terms $u_0:=T_c^{-1}g$ and $u_{j+1}:=T_c^{-1}\Kk_ku_j$ satisfy $T\sum_{j<J_c}u_j=-\Kk_ku_{J_c-1}$, and $\Kk_ku_{J_c-1}$, the density of the $J_c$-th collisions, plays the role of $k_0\rho_J$. Since $\Sigma\ge c\Sigma_0$, Lemma~\ref{lem:speed} applies with $\Sigma_0$ replaced by $c\Sigma_0$. The part with fewer than $J_c$ collisions and the density of the $J_c$-th collisions are $O(e^{-c\Sigma_0d_K})$ in $L^1(U_0)$, by Lemma~\ref{lem:speed}. The $L^{p'}$ bounds follow from the argument of Lemma~\ref{lem:reg}, with the kernel bound $k_1$ in place of $k_0$ and with the attenuation $c\Sigma_0$, which gives constants polynomial in $\Sigma_0$ and $k_1/\Sigma_0$. Since $J_c\ge2n+2$, enough collisions are available.

\emph{Third case.} Let $\mathfrak p_t$ be the transition density of the kinetic process $(X_t,V_t)$ in $\R^n\times S^{n-1}$ generated by $v\cdot\nabla_x+\mathsf D\Delta_{S^{n-1}}$. The vector fields $v\cdot\nabla_x$ and $v_i\partial_{v_j}-v_j\partial_{v_i}$, together with their commutators $v_i\partial_{x_j}-v_j\partial_{x_i}$, span the tangent space at every point. By H\"ormander's theorem \cite{Hor67}, $\mathfrak p_t$ is smooth for $t>0$. Since $\mathfrak p_{t_0}$ is smooth, invariant under translations and rotations, and vanishes for $|x'-x|>t_0$, it is bounded, and the semigroup property gives $\sup_{t\ge t_0}\norm{\mathfrak p_t}_\infty\le\norm{\mathfrak p_{t_0}}_\infty$. The density of the process killed at the exit of $\Omega$ and with absorption $\sigma_a\ge0$ is bounded by $\mathfrak p_t$. Particles started on $\partial \Omega$ need a time at least $d_K/5$ to reach $U_0$. Writing $\mathfrak p^\Omega_t$ for the density of the killed process and using the semigroup property with $t_0=d_K/10$, $\mathfrak p^\Omega_t(z,z')\le\norm{\mathfrak p_{t_0}}_\infty\mathbb P_z(\ex>t-t_0)$. Integrating over $t\ge d_K/5=2t_0$ shows that the Green's function from $\Gamma_-$ to $U_0\times V$ is bounded by $\norm{\mathfrak p_{t_0}}_\infty\sup\mathbb E\ex$, where $\mathbb E\ex$ is the mean exit time without absorption, bounded by $C(R+\mathsf DR^2)$ by Lemma~\ref{lem:Gbound}(ii). The scaling $X_t\mapsto\mathsf DX_{t/\mathsf D}$, $V_t\mapsto V_{t/\mathsf D}$ maps the process to the one with $\mathsf D=1$, so that $\norm{\mathfrak p_{t_0}}_\infty\le\mathsf D^n\sup_{t\ge1}\norm{\mathfrak p^{(1)}_t}_\infty$ when $\mathsf Dt_0\ge1$, where $\mathfrak p^{(1)}$ is the density for $\mathsf D=1$. Hence the solution map is bounded from $L^1(\Gamma_-)$ to $L^\infty(U_0\times V)$, which gives (S) with $P_{\rm sing}=0$ and $\Hs g=u_g|_{U_0}$.

\subsection{The Feynman--Kac representation}\label{app:FK}

\begin{lemma}\label{lem:FK}
Let $\Ll=\mathsf D(-\Delta_{S^{n-1}})^s$ with $\mathsf D>0$ constant and $s\in(0,1]$, and let $\sigma_a\ge0$ be bounded. Then \eqref{eq:FK} holds for $g\in L^1(\Gamma_-,\dd\xi)$ and $h\in L^\infty(\Gamma_+)$.
\end{lemma}

\begin{proof}
By density and monotone convergence it suffices to take $h$ continuous with compact support in $\Gamma_+$ and $g\in L^1(\Gamma_-)$. Let $H$ be a bounded continuous extension of $h$ to $(\R^n\setminus \Omega)\times V$, with $\norm H_\infty=\norm h_\infty$, and for $k\ge1$ let $\sigma_k:=\sigma_a\mathbf1_\Omega+k\mathbf1_{\R^n\setminus \Omega}$. Consider the process on $\R^n\times V$ and
\[
w_k(x,v):=\mathbb E_{(x,v)}\Big[\int_0^\infty k\mathbf1_{\R^n\setminus \Omega}(X_t)H(X_t,V_t)e^{-\int_0^t\sigma_k(X_{t'})\dd t'}\dd t\Big].
\]
Since $k\mathbf1_{\R^n\setminus \Omega}\le\sigma_k$, we have $|w_k|\le\norm h_\infty$. The process is a Feller process with generator $v\cdot\nabla_x-\Ll$, and $\sigma_k$ and the source $k\mathbf1_{\R^n\setminus \Omega}H$ are bounded, so that the Feynman--Kac formula for bounded perturbations of the generator \cite{EK86} shows that $w_k$ is a bounded distributional solution of $-v\cdot\nabla w_k+\sigma_kw_k+\Ll w_k=k\mathbf1_{\R^n\setminus \Omega}H$. In particular, $w_k$ solves the adjoint equation in $\Omega$, and its restriction to $\Omega$ is the solution of the adjoint inflow problem with its own trace $h_k=w_k|_{\Gamma_+}$ as outgoing data. The trace theory used here is that of kinetic equations with diffusion in velocity \cite{Mis10} when $s=1$, and, when $s<1$, traces are defined along the characteristics of the transport part since $w_k$ is bounded. Green's identity then gives
\begin{equation}\label{eq:FKk}
\int_{\Gamma_-}g\,w_k\dd\xi=\int_{\Gamma_+}(\A g)h_k\dd\xi .
\end{equation}
We let $k\to\infty$. Since $\Omega$ is strongly convex, the position is continuous and $V_t$ has a density for $t>0$, the process exits $\Omega$ with $\nu\cdot V_{\ex}>0$ almost surely, and $V$ is almost surely continuous at $\ex$. It then spends a positive time outside $\Omega$ before any return. On the time interval following $\ex$, the weight $k\mathbf1_{\R^n\setminus \Omega}e^{-\int\sigma_k}$ concentrates at $\ex$ and produces $H(X_{\ex},V_{\ex})e^{-\int_0^{\ex}\sigma_a}$ in the limit, while later excursions outside $\Omega$ carry the factor $e^{-k\theta}$, where $\theta>0$ is the duration of the first one. Hence $w_k\to\mathbb E[h(X_{\ex},V_{\ex})e^{-\int_0^{\ex}\sigma_a}]$ boundedly and pointwise on $\overline \Omega\times V$. For points of $\Gamma_+$, the exit is immediate, so that $h_k\to h$ boundedly and pointwise. Since $\A g\in L^1(\Gamma_+)$, dominated convergence in both sides of \eqref{eq:FKk} gives \eqref{eq:FK}.
\end{proof}

\section{Symbol analysis for constant isotropic scattering}\label{app:symbol}

We use the notation of section~\ref{sec:const}. Since $v\cdot\zeta$ has the law of $|\zeta|v_1$ and $v\mapsto-v$ is a symmetry, the Fourier transform of the kernel of \eqref{eq:peierls} is
\[
\widehat{\mathsf k^\omega}(\zeta)=\Big\langle\frac\Sigma{\Sigma_\omega+iv\cdot\zeta}\Big\rangle=\frac\Sigma{\Sigma_\omega}\mathfrak G\Big(\frac{\zeta\cdot\zeta}{\Sigma_\omega^2}\Big),\qquad \mathfrak G(\mathsf z)=\int_0^1\frac{\dd\pi_1(r)}{1+\mathsf zr},
\]
where $\pi_1$ is the law of $v_1^2$, with density $c_nr^{-1/2}(1-r)^{(n-3)/2}$ on $(0,1)$. Let $\mathfrak h(\mathsf z)=\int_0^1r\dd\pi_1(r)/(1+\mathsf zr)$, so that $1-\mathfrak G=\mathsf z\mathfrak h$, and $\mathcal Z=\C\setminus(-\infty,-1]$.

\subsection{Stationary and time-harmonic symbols}\label{app:stat}

\begin{lemma}\label{lem:symbol}
$\mathfrak h$ is holomorphic and zero-free on $\mathcal Z$, and $\mathfrak h(0)=1/n$. For each $\varsigma\in(0,1)$ there are a closed set $\mathcal Z_\varsigma\subset\mathcal Z$, an angle $\phi_\varsigma>0$ and constants $c_\varsigma,C$ such that (a) $\{\zeta\cdot\zeta:\zeta\in\C^n,\ |\operatorname{Im}\zeta|\le\varsigma\}\subset\mathcal Z_\varsigma$; (b) $\mathcal Z_\varsigma\cap\{|\mathsf z|\ge1\}\subset\{|\arg\mathsf z|\le\pi-\phi_\varsigma\}$; (c) $|\mathsf z\mathfrak h(\mathsf z)|\ge c_\varsigma\min\{1,|\mathsf z|\}$ on a closed neighborhood $\tilde{\mathcal Z}_\varsigma\subset\mathcal Z$ of $\mathcal Z_\varsigma$; and (d) $|\mathfrak G(\mathsf z)|\le C|\mathsf z|^{-1/2}$ on $\tilde{\mathcal Z}_\varsigma\cap\{|\mathsf z|\ge1\}$.
\end{lemma}

\begin{proof}
If $\operatorname{Im}\mathsf z\ne0$, then $\operatorname{Im}\mathfrak h(\mathsf z)=-\operatorname{Im}\mathsf z\int\frac{r^2\dd\pi_1}{|1+\mathsf zr|^2}\ne0$. If $\mathsf z>-1$ is real, then $\mathfrak h(\mathsf z)>0$. If $\zeta=\zeta_r+i\zeta_i$, then $\operatorname{Re}\zeta\cdot\zeta=|\zeta_r|^2-|\zeta_i|^2\ge-\varsigma^2$. We take $\mathcal Z_\varsigma=\{\operatorname{Re}\mathsf z\ge-\varsigma^2\}$. For $|\mathsf z|\ge1$, these points lie in a sector, and we take $\tilde{\mathcal Z}_\varsigma=\{\operatorname{Re}\mathsf z\ge-\varsigma_1^2\}$ with $\varsigma_1\in(\varsigma,1)$. On sectors, $|1+\mathsf zr|\ge c(1+|\mathsf z|r)$, which gives the bound on $\mathfrak G$, hence $|1-\mathfrak G|\ge\frac12$ for large $|\mathsf z|$. Compactness and zero-freeness give the bound on compact pieces, and $\mathsf z\mathfrak h\sim\mathsf z/n$ near $0$.
\end{proof}

\begin{lemma}[factorization at complex frequency]\label{lem:qfactor}
For $\varsigma\in(0,1)$ there is $q_1>0$ such that for $|q|\le q_1$: (i) the equation $\mathsf z\mathfrak h(\mathsf z)=q$ has exactly one solution $\mathsf z_q$ in $(1-q)^{-2}\tilde{\mathcal Z}_\varsigma$, which is simple, holomorphic in $q$, and satisfies $\mathsf z_q=nq+O(q^2)$; (ii) with $\mathsf A_q=(1-q)/(\mathsf z\mathfrak h)'(\mathsf z_q)$, the function
\[
\mathfrak R_q(\mathsf z)=\frac{\mathfrak G(\mathsf z)}{\mathsf z\mathfrak h(\mathsf z)-q}-\frac{\mathsf A_q}{\mathsf z-\mathsf z_q}
\]
is holomorphic on $(1-q)^{-2}\tilde{\mathcal Z}_\varsigma$, holomorphic in $q$, and satisfies $|\mathfrak R_q^{(k)}(\mathsf z)|\le C_k|\mathsf z|^{-1/2-k}$ for $|\mathsf z|\ge1$, uniformly in $|q|\le q_1$. Moreover $1/(1-\widehat{\mathsf k^\omega})=(1-q)/(\mathsf z\mathfrak h-q)=1+\mathsf A_q/(\mathsf z-\mathsf z_q)+\mathfrak R_q(\mathsf z)$ at $\mathsf z=\zeta\cdot\zeta/\Sigma_\omega^2$, which is \eqref{eq:resolvent}.
\end{lemma}

\begin{proof}
For small $q_1$, $(1-q)^{-2}\tilde{\mathcal Z}_\varsigma$ stays inside a fixed closed subset of $\mathcal Z$ with the same sectorial structure, and the lower bound of Lemma~\ref{lem:symbol} persists with $c_\varsigma/2$. Choose $r_1$ with $|\mathsf z\mathfrak h-\mathsf z/n|\le|\mathsf z|/(2n)$ on $|\mathsf z|\le r_1$, and $q_1<c_\varsigma r_1/4$. Rouch\'e's theorem on $|\mathsf z|=r_1$ gives exactly one root inside, and outside $|\mathsf z\mathfrak h-q|\ge c_\varsigma\min\{1,|\mathsf z|\}/4$. The residue of $\mathfrak G/(\mathsf z\mathfrak h-q)$ at $\mathsf z_q$ is $\mathfrak G(\mathsf z_q)/(\mathsf z\mathfrak h)'(\mathsf z_q)=(1-q)/(\mathsf z\mathfrak h)'(\mathsf z_q)$, since $\mathfrak G(\mathsf z_q)=1-\mathsf z_q\mathfrak h(\mathsf z_q)=1-q$. The bounds on $\mathfrak R_q$ follow from those on $\mathfrak G$ and from Cauchy estimates on discs of radius $c|\mathsf z|$ inside the sector. The last identity follows from $\widehat{\mathsf k^\omega}=\mathfrak G/(1-q)$ and $1-\mathfrak G=\mathsf z\mathfrak h$.
\end{proof}

\begin{lemma}[remainder kernel]\label{lem:kernel}
Let $\mathfrak r_q=\F^{-1}_\zeta[\mathfrak R_q(\zeta\cdot\zeta/(1-q)^2)]$. For $\varsigma'<\varsigma$,
\[
|\mathfrak r_q(y)|\le C\min\{|y|^{1-n},|y|^{-n-1}\}e^{-\varsigma'|y|},
\]
uniformly in $|q|\le q_1$, and $q\mapsto\mathfrak r_q\in L^1(e^{\varsigma'|y|}\dd y)$ is holomorphic. The scaled kernel $\mathfrak r^\omega_\eps(x)=\Sigma^n\mathfrak r_q(\Sigma x)$ has Fourier transform $\mathfrak R_q(\zeta\cdot\zeta/\Sigma_\omega^2)$.
\end{lemma}

\begin{proof}
By Lemma~\ref{lem:qfactor} and the chain rule, $\zeta\mapsto\mathfrak R_q((\zeta+i\zeta_i)\cdot(\zeta+i\zeta_i)/(1-q)^2)$ is bounded in the symbol class $S^{-1}$, uniformly for $|\zeta_i|\le\varsigma$. The Paley--Wiener--Schwartz theorem \cite[Sect.~7.4]{Hor03} identifies $e^{\zeta_i\cdot y}\mathfrak r_q$ with the inverse Fourier transform of this symbol. Kernel bounds for $S^{-1}$ symbols \cite[Ch.~VI]{Ste93} with $\zeta_i=\varsigma'y/|y|$ conclude.
\end{proof}

\subsection{Space-time symbols}\label{app:stsymbol}

\begin{lemma}[space-time symbol bounds]\label{lem:st-symbol}
(i) For real $(\tilde\omega,\tilde\zeta)$, $\operatorname{Re}(1-\Kk_1)=\big\langle\frac{\mathsf t_v^2}{1+\mathsf t_v^2}\big\rangle$ with $\mathsf t_v=v\cdot\tilde\zeta-\tilde\omega$. Hence $1-\Kk_1\ne0$ for $(\tilde\omega,\tilde\zeta)\ne0$. (ii) For every $\tilde\omega_0>0$ there are $\varsigma_0\in(0,\frac12]$ and $c_0>0$ such that $|1-\Kk_1(\tilde\omega,\tilde\zeta_r+i\tilde\zeta_i)|\ge c_0$ whenever $|\tilde\omega|\ge\tilde\omega_0$ and $|\tilde\zeta_i|\le\varsigma_0$. (iii) On $|\operatorname{Im}\tilde\zeta|\le\frac12$, $|\partial^{\mathbf a}_{\tilde\omega,\tilde\zeta}\Kk_1|\le C_{\mathbf a}\langle(\tilde\omega,\tilde\zeta)\rangle^{-1/2}\log(2+|(\tilde\omega,\tilde\zeta)|)$, where $\langle\cdot\rangle=(1+|\cdot|^2)^{1/2}$.
\end{lemma}

\begin{proof}
(i) follows from $\operatorname{Re}(1+i\mathsf t)^{-1}=(1+\mathsf t^2)^{-1}$.

(ii) First take $\tilde\zeta$ real. If $|\tilde\zeta|\le\tilde\omega_0/2$, then $|\mathsf t_v|\ge\tilde\omega_0/2$ for all $v$. If $|\tilde\zeta|\ge\mathsf R_0$, the set of $v$ with $|\mathsf t_v|<\tilde\omega_0/2$ has measure at most $C(\tilde\omega_0/\mathsf R_0)^{1/2}\le\frac12$ for $\mathsf R_0$ large. The square root accounts for the density of $v_1$ when $n=2$. If $|\tilde\zeta|\le\mathsf R_0$ and $|\tilde\omega|\ge2\mathsf R_0$, then $|\mathsf t_v|\ge\mathsf R_0$ for all $v$. The remaining region is compact, and there the bound follows from (i) and continuity. This gives $\operatorname{Re}(1-\Kk_1)\ge2c_0$. For $|\tilde\zeta_i|\le\varsigma$, the real part of $1+i(v\cdot\tilde\zeta-\tilde\omega)$ is $1-v\cdot\tilde\zeta_i\ge1-\varsigma$, so that $|\Kk_1(\tilde\omega,\tilde\zeta_r+i\tilde\zeta_i)-\Kk_1(\tilde\omega,\tilde\zeta_r)|\le\varsigma/(1-\varsigma)^2$. We take $\varsigma_0\le c_0/4$.

(iii) In the tube, $|1+i\mathsf t_v|\ge c(1+|\operatorname{Re}\mathsf t_v|)$. For $|\tilde\zeta|\ge1$, integrating against the law of $v_1$ gives a bound $C|\tilde\zeta|^{-1/2}\log(2+|\tilde\zeta|)$, the worst case being $n=2$ with $\tilde\omega\approx\pm|\tilde\zeta|$. For $|\tilde\zeta|\le1$ the bound is $C\langle\tilde\omega\rangle^{-1}$. Derivatives only raise the power of $(1+i\mathsf t_v)^{-1}$.
\end{proof}

We fix $q_1$ as in Lemma~\ref{lem:qfactor} with $\varsigma=\frac12$, take $\tilde\omega_0=q_1/2$ and the corresponding $\varsigma_0$ in Lemma~\ref{lem:st-symbol}(ii), and let $\chi_0\in C^\infty_c(-q_1,q_1)$ with $\chi_0=1$ on $[-\frac{q_1}2,\frac{q_1}2]$. The diffusive pole is used where $\chi_0\ne0$, and the bound of Lemma~\ref{lem:st-symbol}(ii) where $\chi_0\ne1$.

\begin{lemma}[space-time remainder kernel]\label{lem:st-kernel}
For real $(\tilde\omega,\tilde\zeta)\ne0$, with $\mathsf z=\tilde\zeta\cdot\tilde\zeta/(1-i\tilde\omega)^2$,
\[
\frac1{1-\Kk_1}=1+\chi_0(\tilde\omega)\frac{\mathsf A_{i\tilde\omega}}{\mathsf z-\mathsf z_{i\tilde\omega}}+\mathfrak R_{\rm st}(\tilde\omega,\tilde\zeta),\qquad \mathfrak R_{\rm st}=\chi_0(\tilde\omega)\,\mathfrak R_{i\tilde\omega}(\mathsf z)+(1-\chi_0(\tilde\omega))\frac{\Kk_1}{1-\Kk_1}.
\]
Moreover $\mathfrak R_{\rm st}=\widehat{\mathfrak r_{\rm st}}$ for a finite Borel measure $\mathfrak r_{\rm st}$ on $\R_t\times\R^n_y$ with $\iint e^{\varsigma_*|y|}\dd|\mathfrak r_{\rm st}|<\infty$, where $\varsigma_*=\varsigma_0/(2\sqrt n)$.
\end{lemma}

\begin{proof}
On $\operatorname{supp}\chi_0$, Lemma~\ref{lem:qfactor} gives $(1-\Kk_1)^{-1}-1=\mathsf A_q/(\mathsf z-\mathsf z_q)+\mathfrak R_q$ with $q=i\tilde\omega$, which yields the identity. There are three pieces.

\emph{(a) The term $\chi_0\mathfrak R_{i\tilde\omega}$.} By Lemma~\ref{lem:kernel}, $\mathfrak r_q$ is holomorphic in $q$, with $|\partial^k_q\mathfrak r_q(y)|$ bounded by $C\min\{|y|^{1-n},|y|^{-n-1}\}e^{-|y|/4}$. Integrating by parts twice in $\tilde\omega$ gives
\[
\int|\F^{-1}_{\tilde\omega}[\chi_0\mathfrak r_{i\tilde\omega}(y)](t)|\dd t\le C\sup_{\tilde\omega}\sum_{k\le2}|\partial^k_{\tilde\omega}(\chi_0\mathfrak r_{i\tilde\omega}(y))|,
\]
which is integrable against $e^{\varsigma_*|y|}\dd y$.

\emph{(b) The terms $(1-\chi_0)\Kk_1^j$, $1\le j<J_{\rm st}$, with $J_{\rm st}=2n+4$.} $\Kk_1$ is the Fourier transform of the light-cone measure $\mathfrak K(\dd t,\dd y)=\mathsf k^0_1(y)\delta(t-|y|)\dd y$, where $\mathsf k^0_1$ is the kernel of \eqref{eq:peierls} with $\Sigma=1$, and $\int e^{\varsigma|y|}\dd\mathfrak K=(1-\varsigma)^{-1}$. Hence $(1-\chi_0)\Kk_1^j=\F[(\delta_0-\check\chi_0)*_t\mathfrak K^{*j}]$ is the transform of a finite measure with weight $e^{\varsigma|y|}$, by subadditivity of $|y|$.

\emph{(c) The term $\mathcal W=(1-\chi_0)\Kk_1^{J_{\rm st}}/(1-\Kk_1)$.} By Lemma~\ref{lem:st-symbol}(ii),(iii), $\mathcal W$ is smooth, holomorphic in $\tilde\zeta$ on $|\operatorname{Im}\tilde\zeta|\le\varsigma_0$, and satisfies $|\partial^{\mathbf a}\mathcal W(\tilde\omega,\tilde\zeta_r+i\tilde\zeta_i)|\le C_{\mathbf a}(\langle(\tilde\omega,\tilde\zeta_r)\rangle^{-1/2}\log(2+|(\tilde\omega,\tilde\zeta_r)|))^{J_{\rm st}}$. So $\mathcal W(\cdot,\cdot+i\tilde\zeta_i)\in H^{s_W}(\R^{1+n})$ with $s_W>\frac{n+1}2$, uniformly in $|\tilde\zeta_i|\le\varsigma_0$. Its inverse Fourier transform $\mathsf w_W$ satisfies $e^{\tilde\zeta_i\cdot y}\mathsf w_W=\F^{-1}[\mathcal W(\cdot,\cdot+i\tilde\zeta_i)]\in L^1$, by the Paley--Wiener theorem for $L^2$ functions in tubes and the Cauchy--Schwarz inequality with the weight $(1+t^2+|y|^2)^{s_W/2}$. We use $\tilde\zeta_i=\pm\varsigma_0\mathsf e_j$ and $e^{\varsigma_0|y|/\sqrt n}\le\sum_{j,\pm}e^{\pm\varsigma_0y_j}$.
\end{proof}

\begin{lemma}[uniform mean-value inequality]\label{lem:mv}
Let $\mathcal Z_{\rm Y}=\{|\arg\mathsf y\pm\frac\pi2|\le\frac\pi8\}\cup\{|\mathsf y|\le\mathsf y_s\}$ and $r\le r_s(\mathsf y_s)$. There are $c,C>0$ such that every solution of $(-\Delta+\mathsf y)\phi=0$ on $B(x,2r)$ with $\mathsf y\in\mathcal Z_{\rm Y}$ satisfies
\[
|\partial^{\mathbf a}\phi(x)|\le C^{|\mathbf a|+1}\mathbf a!\,r^{-|\mathbf a|-n}e^{-cr\sqrt{|\mathsf y|}}\norm\phi_{L^1(B(x,2r))}.
\]
\end{lemma}

\begin{proof}
\emph{Spherical means.} These satisfy $\fint_{\partial B(y,r')}\phi=\phi(y)I_{\mathsf y}(r')$, where $I_{\mathsf y}(r')=\avg{e^{r'\sqrt{\mathsf y}v_1}}=\Gamma(\frac n2)(\frac{r'\sqrt{\mathsf y}}2)^{1-\frac n2}\mathrm I_{\frac n2-1}(r'\sqrt{\mathsf y})$, with $\mathrm I_{\frac n2-1}$ the modified Bessel function. The zeros of $\mathrm I_{\frac n2-1}$ are purely imaginary, and $\mathrm I_{\frac n2-1}(z)\sim e^z(2\pi z)^{-1/2}$ uniformly for $|\arg z|\le\frac\pi2-\frac\pi{16}$ \cite{Wat44}. Hence, for $\mathsf y$ in the sector, $|I_{\mathsf y}(r')|\ge c(1+r'|\mathsf y|^{1/2})^{-\frac{n-1}2}e^{c'r'|\mathsf y|^{1/2}}$. For $|\mathsf y|\le\mathsf y_s$ and $r'\le r_s$, $|I_{\mathsf y}-1|\le\frac12$.

\emph{Pointwise bound.} Averaging $|\phi(y)|\le|I_{\mathsf y}(r')|^{-1}\fint_{\partial B(y,r')}|\phi|$ over $r'\in[r/2,r]$ gives $|\phi(y)|\le Cr^{-n}e^{-c''r\sqrt{|\mathsf y|}}\norm\phi_{L^1(B(y,r))}$.

\emph{Derivatives.} We lift to the harmonic function $\phi(y)\cos(\sqrt{\mathsf y}\,x_{n+1})$ and apply Cauchy estimates on $B(x,r'')$ with $r''=c''r/2$. The lift costs $e^{r''\sqrt{|\mathsf y|}}$, which is absorbed by the pointwise bound.
\end{proof}

\subsection{Subcritical scattering}

\begin{lemma}[subcritical remainder kernel]\label{lem:avkernel}
Let $0\le\sigma_{s,0}<\sigma_t$ and let $\mathsf k_t$, $\mathfrak r_t$ be as in section~\ref{sec:av}. Then $\mathfrak r_t$ is real-analytic on $\R^n\setminus\{0\}$, and $|\partial^{\mathbf a}\mathfrak r_t(y)|\le C^{|\mathbf a|+1}\mathbf a!\,|y|^{-|\mathbf a|-n}$ for $y\ne0$ and all multi-indices $\mathbf a$.
\end{lemma}

\begin{proof}
As for \eqref{eq:peierls}, $\hat{\mathsf k}_t(\zeta)=\avg{\sigma_{s,0}/(\sigma_t+iv\cdot\zeta)}=(\sigma_{s,0}/\sigma_t)\mathfrak G(\zeta\cdot\zeta/\sigma_t^2)$, and $\hat{\mathfrak r}_t=a:=\hat{\mathsf k}_t/(1-\hat{\mathsf k}_t)$, since $|\hat{\mathsf k}_t|\le\sigma_{s,0}/\sigma_t$ on $\R^n$. Let $\Gamma_c=\{\zeta\in\C^n:|\operatorname{Im}\zeta|<c(1+|\operatorname{Re}\zeta|)\}$. For $\zeta\in\Gamma_c$, $\operatorname{Re}\zeta\cdot\zeta\ge-2c^2$, and $\zeta\cdot\zeta$ lies in a sector of half-angle $Cc$ around the positive axis when $|\operatorname{Re}\zeta|\ge1$. Hence $\operatorname{Re}(1+\mathsf zr)\ge1-2c^2/\sigma_t^2$ for $\mathsf z=\zeta\cdot\zeta/\sigma_t^2$ and $r\in(0,1)$, so that $|\mathfrak G(\mathsf z)|\le(1-2c^2/\sigma_t^2)^{-1}$, and $|\mathfrak G(\mathsf z)|\le C|\mathsf z|^{-1/2}$ for $|\mathsf z|\ge1$ by Lemma~\ref{lem:symbol}(d). For $c$ small, $a$ is therefore holomorphic on $\Gamma_c$, with $|a(\zeta)|\le C\langle\operatorname{Re}\zeta\rangle^{-1}$. For real $\zeta$, the polydisc of radius $c'\langle\zeta\rangle$ about $\zeta$ lies in $\Gamma_c$ for $c'$ small, and Cauchy's estimates give $|\partial^{\mathbf b}(\zeta^{\mathbf a}a)(\zeta)|\le C^{|\mathbf a|+1}\mathbf b!(c'\langle\zeta\rangle)^{-|\mathbf b|}\langle\zeta\rangle^{|\mathbf a|-1}$. With $|\mathbf b|=|\mathbf a|+n$, the right-hand side is integrable, and $y^{\mathbf b}\partial^{\mathbf a}\mathfrak r_t=\F^{-1}[(i\partial_\zeta)^{\mathbf b}((i\zeta)^{\mathbf a}a)]$ gives $|y^{\mathbf b}\partial^{\mathbf a}\mathfrak r_t(y)|\le C^{|\mathbf a|+1}(|\mathbf a|+n)!\,c'^{-|\mathbf a|-n}$. Choosing $\mathbf b$ along a coordinate with $|y_j|\ge|y|/\sqrt n$, and using $(|\mathbf a|+n)!\le C^{|\mathbf a|+1}\mathbf a!$ up to a factor depending on $n$, gives the result.
\end{proof}

\section{Notation}\label{app:notation}

Indices ($i,j,k,l$), integration variables, the auxiliary functions $\varphi,\psi,\chi$ (cutoffs), and the generic constants $c,C$ are local. The letter $r$ always denotes a length (gap, radius, path length).

{\small
\begin{longtable}{@{}p{0.27\textwidth}p{0.69\textwidth}@{}}
\toprule
Symbol & Meaning\\
\midrule
\endhead
\multicolumn2{@{}l}{\emph{Geometry and kinetics}}\\
$n$, $\Omega$, $R$, $d(x)$ & dimension, domain, $\operatorname{diam}\Omega$, depth $\operatorname{dist}(x,\partial \Omega)$\\
$\nu$, $V$, $\dd v$ & outward normal, $S^{n-1}$, normalized measure\\
$\avg\cdot$, $\Pi^\perp$, $\ipV\cdot\cdot$, $\pairK\cdot\cdot$ & angular average, $I-\avg\cdot$, inner product on $L^2(V)$, bilinear pairing on $K\times V$\\
$\Gamma_\pm$, $\dd\xi$ & incoming/outgoing boundaries, measure $|\nu\cdot v|\dd S\dd v$\\
$T,T^*$, $\sigma_a$, $\Ll_x$ & transport operator and adjoint, absorption, collision operator\\
$\A$, $\A^\omega$, $\A^{\rm td}$, $\A_\varphi$, $\A^{\rm nl}$ & albedo operator; time-harmonic, time-dependent, band-limited, nonlinear\\
$u_g$, $w_h$, $u^\perp$, $\rho$ & forward and adjoint solutions, $\Pi^\perp u$, $\avg u$\\
$G$, $G_0$, $G_p$, $G_{0,p}$ & medium constants (volume sources, boundary data)\\
$\opn\cdot$, $\norm\cdot_2$, $\norm\cdot_W$, $\optd\cdot$, $\norm\cdot_{2,{\rm td}}$ & norms of $\mathcal L(L^1,L^1)$, $\mathcal L(L^2,L^2)$, Kantorovich--Rubinstein, time-dependent $\mathcal L(L^1,L^1)$ and $\mathcal L(L^2,L^2)$\\
\multicolumn2{@{}l}{\emph{Collision classes}}\\
$k$, $\Kk_k$, $k_0$, $k_1$, $\Sigma$, $\Sigma_1$, $\ell$ & (C1): kernel and its integral operator, its bounds, total rate and its bound, regeneration length\\
$H_\Ll$, $\lambda$, $\Lambda$, $\Lambda_v$, $\Theta_\Ll$ & (C2): form domain, constants, ratio $(\Lambda_v+\norm{\sigma_a}_\infty)/\lambda$\\
$s$, $\mathsf D$, $c_\Ll,C_\Ll$, $\Sigma_0$ & (C3): order, angular diffusion coefficient, ellipticity constants, cutoff\\
$\eps$, $\sigma_s$, $\sa$, $\Ll_1$ & mean free path, scattering, rescaled absorption, unit collision operator\\
$\mathsf g$, $\phi_0$ & Henyey--Greenstein anisotropy factor, power-law truncation angle\\
\multicolumn2{@{}l}{\emph{Unknowns and stability}}\\
$K$, $K_*$, $K_\kappa$, $d_K$, $\dmax$ & support of unknowns, balls in $K$, minimal and maximal depth\\
$B$, $b$, $\Lambda_B$ & perturbation of $T$, perturbation coefficient, bound of the form of $B$\\
$\Sc$, $\Sc_+$, $\Sc_\delta$, $m$, $M$, $\bar n$ & a priori class, nonnegative part, packing, regularity, bound, variables\\
$\delta$, $\delta_{\mathcal G}$, $\tau$ & distance between coefficients, gauge distance, level of measurement error\\
$\sigma_b$, $\A^{(k)}_p$, $r_{\rm nl}$, $j_0$, $\gamma_{j_0}$ & two-photon coefficient, terms of $\A^{\rm nl}_p$, radius, lowest order, exponent\\
$\omega$, $\omega_{\rm b}$, $\varphi$ & temporal frequency, half-width of the band, filter of $\A_\varphi$\\
$\varpi$, $\Hol_\alpha$, $\alpha$, $\alpha_X$ & stability modulus, optimal H\"older constant, its exponent, X-ray exponent\\
$\gamma$, $\gamma_s$, $\gamma_{\rm st},\gamma_{\rm bl},\gamma_{\rm td}$, $\beta$, $\beta_s$ & instability exponents, compression exponents\\
$\fl$, $\kappa$, $\kappa_\star$, $\varsigma_n$ & floor, its rate, rate in Corollary~\ref{cor:bracket}, fraction for unlimited bandwidth\\
\multicolumn2{@{}l}{\emph{Factorization and compression}}\\
$P,Q$, $P^\perp,Q^\perp$, $\Nn_B$, $C_\Nn$ & interior traces, non-equilibrium parts, middle operator, Lipschitz constant\\
$a_N$, $C_P$, $N$, $N_0$, $N_1$ & approximation numbers, compression constant, rank, rank thresholds\\
$\mathsf b_i,\mathsf c_i,\mathsf n_{ij}$, $\mathrm{Er}_N$ & basis elements, coefficient functionals, middle coefficients, defect\\
$\mathcal E,\mathcal M$, $C_E$, $s_E$ & pre- and postprocessing operators, compression constant and exponent\\
$S_U$, $\Res$, $U_0,U_*$, $d_*$, $r_{\min}$ & solution spaces, restrictions, nested domains, $\frac25d_K$, smallest gap\\
$\mathbb Y_{\le l_*}$, $\Pi_{\le l_*}$, $l_*$, $\Xi$, $\iota$ & harmonics of degree $\le l_*$, projection, angular and spatial cutoffs, width\\
$T_r$, $z_g$, $\Kk_{\rm reg}$, $J_c$ & regeneration splitting and operator, non-regenerated part, collisions\\
(S), $P_{\rm sing}$, $\Hs$, $C_\Hs$ & smoothing property, singular part, smoothing operator and its constant\\
\multicolumn2{@{}l}{\emph{Constant isotropic scattering and time-dependent data}}\\
$\Sigma_\omega$, $\omega_*$ & complex total rate $\Sigma-i\eps\omega$, width of the strip of analyticity\\
$\mathsf k^\omega$, $\rho^{(0),\omega}_g$, $u^{(0),\omega}_g$ & kernel of \eqref{eq:peierls}, uncollided density and solution\\
$q$, $\mathsf z_q$, $\mathsf A_q$, $\mathfrak R_q$, $\mathfrak r_q$, $\mathsf y$ & $i\eps^2\omega/\sigma_s$, diffusive root, residue, remainders, parameter of $-\Delta+\mathsf y$\\
$\mathfrak G$, $\mathfrak h$, $\pi_1$, $\mathcal Z$, $\mathcal Z_\varsigma$, $\varsigma$ & symbol functions, law of $v_1^2$, holomorphy domain, subdomains, fractions\\
$\mathsf F_k$, $\mathsf F_{\mathsf y}$, $\mathsf F^{\rm dec}_{\mathsf y}$ & fundamental solutions of $(-\Delta)^k$ and of $-\Delta+\mathsf y$\\
$F$, $F^r$, $\mathcal V_j$, $\Upsilon^\omega_j$, $d_j$, $r_w$ & compact sets, neighbourhoods, slabs, slab operators, depths, width\\
$\mathsf b_{i\mathbf a}$, $\mathsf c_{i\mathbf a}$, $j_T$, $J_{\rm ch}$, $\mathsf B$ & Taylor basis, coefficients, degree, Chebyshev degree, ellipse parameter\\
$\mathsf T_N$ & rank-$N$ approximation maps of Lemmas~\ref{lem:harmw} and \ref{lem:gevreyw}\\
$P^{\rm td},Q^{\rm td},\Nn^{\rm td}$, $\Kk$, $\Kk_1$, $\tilde\omega,\tilde\zeta$ & space-time traces, middle and integral operators, symbol, scaled variables\\
$\mathfrak R_{\rm st}$, $\mathfrak r_{\rm st}$, $\chi_0$, $\varsigma_0,\varsigma_*$ & space-time remainder symbol and measure, cutoff, tube widths\\
$\Psi_g$, $t_1,t_h$, $\mathrm{HP}$ & Gevrey part of the density, time horizons, high-pass filter\\
$C_{\rm vol},C_{\rm in},C_{\rm out}$, $\varphi_\Omega$, $c_{\rm cv}$ & constants of Lemma~\ref{lem:real}, defining function of $\Omega$, its convexity\\
\multicolumn2{@{}l}{\emph{Averaged measurements}}\\
$\sigma_t$, $\sigma_{s,0}$, $\A_{\rm av}$, $P_{\rm av},Q_{\rm av}$ & total attenuation, background scattering, averaged data and traces\\
$\mathsf k_t$, $\mathfrak r_t$, $\mathsf J$, $\mathfrak s$ & integral and remainder kernels, uncollided kernels, Gevrey order\\
\multicolumn2{@{}l}{\emph{Pencil beams}}\\
$(X_t,V_t)$, $\ex$, $\Phi_s$ & kinetic process, exit time, tail function\\
$W_t$, $W_{\mathsf D}$, $W_{\rm res}$ & beam width, beam width at path length $R$, resolution\\
\bottomrule
\end{longtable}
}

\section*{Use of Generative-AI tools declaration}
Generative AI (Claude Opus 5.5) was used in the preparation of this work: to help draft and revise the text and the proofs; to audit the manuscript for internal consistency and gaps in its arguments and proofs; and to help with bibliographical data. All such output was checked by the author, who is alone accountable for the correctness of all statements and proofs.

\section*{Acknowledgments}
This work was supported in part by NSF grant DMS-2606421 and ONR grant N00014-26-1-2017. The author has no competing interests to declare. No data or code were generated in this work.

\end{document}